\documentclass[reqno]{amsart}
\usepackage{graphicx} %
\usepackage{xcolor} %
\usepackage{tikz}

\usepackage{amsmath,amssymb,amsthm}
\usepackage[margin=1.1in]{geometry}

\theoremstyle{plain} 
\newtheorem{theorem}{Theorem}[section]
\newtheorem{proposition}[theorem]{Proposition}
\newtheorem{lemma}[theorem]{Lemma}
\newtheorem{corollary}[theorem]{Corollary} 

\theoremstyle{remark}
\newtheorem{remark}[theorem]{Remark}

\theoremstyle{definition}
\newtheorem{definition}[theorem]{Definition}

\DeclareMathOperator{\Gal}{Gal} 
\DeclareMathOperator{\Aut}{Aut}
\DeclareMathOperator{\sgn}{sgn}
\DeclareMathOperator{\Res}{Res}

\DeclareMathOperator{\dlog}{dlog}
\DeclareMathOperator{\dist}{dist}
\DeclareMathOperator{\Stab}{Stab}

\newcommand{\bQ} { {\mathbb Q}}
\newcommand{\bF} { {\mathbb F}}
\newcommand{\Garith}{G^{\mathrm{arith}}}
\newcommand{\Ggeom}{G^{\mathrm{geom}}}
\newcommand{\Harith}{H^{\mathrm{arith}}}
\newcommand{\Hgeom}{H^{\mathrm{geom}}}
\newcommand{\Varith}{V^{\mathrm{arith}}}
\newcommand{\Vgeom}{V^{\mathrm{geom}}}
\newcommand{\cS}{\mathcal S}

\usepackage[colorlinks=true,linkcolor=blue,citecolor=blue,urlcolor=blue]{hyperref}

\title{Rational Functions with Large Iterated Monodromy Groups}
\author{Jamie Juul}
\address{Department of Mathematics, Colorado State University}
\email{jamie.juul@colostate.edu}
\date{}

\begin{document}
\begin{abstract}
    Let $f$ be a rational function of degree $d\geq3$ over a field $k$. Its arboreal Galois group $G^{\mathrm{arith}}\leq\Aut(T)$ over $k(t)$ acts on the $d$-ary tree $T$ of preimages of a transcendental $t$ under the iterates of $f$, and $G^{\mathrm{geom}}$ is the subgroup coming from $\bar k(t)$. We give sign conditions on a fractal group $G\leq\Aut(T)$ with $G_1\cong S_d$ that determine the order of every level $G_n$, with $G=\Aut(T)$ exactly when the conditions hold at every level. When they hold for $G^{\mathrm{geom}}$ up to a level $\ell<\infty$, we show that $G^{\mathrm{geom}}$ is one of $2^{\ell-1}$ explicit groups, up to conjugacy, defined by matching parities of the action on the descendants of each node. We also show that $G^{\mathrm{geom}}$ has index at most $2$ in $G^{\mathrm{arith}}$, with index $2$ exactly when a discriminant condition holds. For tamely ramified $f$, the conditions can be checked by a finite computation from the critical orbit data. We carry this out for polynomials of every degree $d\geq3$ whose critical points collide at a single level and for dynamical Belyi maps, which extends results of Benedetto, DeGroot, Ni, Seid, Wei and Winton \cite{BDNSWW24} and of Bouw, Ejder, and Karemaker \cite{BEK21}.
\end{abstract}


\maketitle

\section{Introduction}\label{sec:setup}

Let $k$ be a field, $f\in k(x)$ a rational function of degree $d\geq3$, and $t$ a transcendental. The preimages of $t$ under the iterates of $f$ form a rooted $d$-ary tree $T$ on which the absolute Galois group of $k(t)$ acts. The image of this action in $\Aut(T)$ is the \emph{arithmetic arboreal Galois group} $\Garith$ of $f$ over $k(t)$; since $t$ is transcendental over $k$, it is also called the \emph{profinite iterated monodromy group} of $f$ over $k$ (over $\mathbb C$ it is the closure of Nekrashevych's iterated monodromy group \cite{Nek05}). The same construction over $\bar k(t)$ gives the \emph{geometric} group $\Ggeom\leq \Garith$. These groups bound the arboreal Galois groups of $(f, x_0)$ over $k$ at the points $x_0\in k$. Throughout, the field extensions involved are assumed to be separable (see \S\ref{sec:arboreal_groups}). We assume tame ramification only where we use inertia groups, in \S\ref{sec:inertia} and \S\ref{sec:examples}.

A basic question is when these groups are as large as possible. For a generic rational function, and for a generic polynomial with $(\operatorname{char}k,d)\neq(2,2)$, the arboreal Galois group is all of $\Aut(T)$ \cite{Odo85,Juu19}. For specific $f$, for example if $f$ is postcritically finite, the groups may be forced to be proper subgroups, and one asks for their exact structure. For $d=2$ this has been studied extensively; for example, see \cite{Pin13a,Pin13b,BGJT-periodic,BGJT-preperiodic,EKO24} and the survey \cite{Jon13}. For $d\geq3$ much less is known. The main examples are unicritical polynomials studied by Adams and Hyde \cite{AH25}, postcritically infinite cubic polynomials with colliding critical points studied by Benedetto, DeGroot, Ni, Seid, Wei and Winton \cite{BDNSWW24}, and the dynamical Belyi maps studied by Bouw, Ejder and Karemaker \cite{BEK21}; the degree-$3$ case with all critical points fixed was studied earlier in \cite{BFHJY17}. Hlushchanka, Lukina and Wardell \cite{HLW25} also treat postcritically finite cubic polynomials whose critical portraits satisfy a certain condition, showing that a set of model generators generates the group, though the group structure is not fully described.

In this paper, we study $\Ggeom$ and $\Garith$ when $\Gal(\bar{k}(f^{-1}(t))/\bar{k}(t))\cong S_d$ under the assumption that the level stabilizers satisfy certain parity conditions. We first prove a purely group theoretic result about fractal subgroups of $\Aut(T)$ (Definition~\ref{def:fractal}). Write $G_n$ for the image of a group $G\leq\Aut(T)$ in $\Aut(T_n)$, $H_n:=\ker(G_n\to G_{n-1})$, and $\sgn_m(\sigma,y)$ for the sign of the permutation of the descendants of $y$ at depth $m$ induced by $\sigma$.

\begin{theorem}\label{thm:main_group}
Let $G\leq\Aut(T)$ be fractal, $d\geq3$, and $\ell\in\{2,3,\dots\}\cup\{\infty\}$. Assume:
\begin{enumerate}
\item $G_1\cong S_d$ (equivalently, $G_1=\Aut(T_1)$);
\item for every $n$ with $2\leq n\leq\ell$ there are $\sigma\in H_n$ and $a,b\in\{1,\dots,d\}$ (the children of the root) with
  $\sgn_{n-1}(\sigma,a)=1$ and $\sgn_{n-1}(\sigma,b)=-1$;
\item $H_n\not\subseteq A_{d^n}$ for $2\leq n<\ell$, and $H_\ell\subseteq A_{d^\ell}$ if $\ell<\infty$.
\end{enumerate}
Then $G_n=\Aut(T_n)$ for all $n<\ell$, and for $n\geq\ell$ (when $\ell<\infty$)
\[|H_n|=\frac{(d!)^{d^{n-1}}}{2^{d^{n-\ell}}},\qquad
[\Aut(T_n):G_n]=2^{\,1+d+\cdots+d^{n-\ell}}.\]
\end{theorem}

The idea is that for the first level $\ell$ at which $G_n$ fails to be all of $\Aut(T_n)$, the parity restriction realized at level $\ell$ propagates to all higher levels. For every $n\geq\ell$ and every node $w$ at level $n-\ell$, each element of $H_n$ must act by an even permutation on the descendants of $w$ at level $n$, and under our hypotheses, this is the only obstruction. Theorem~\ref{thm:main_group} gives the exact order of every level, and in particular, if $\ell<\infty$, $G$ has Hausdorff dimension $1-\log2/(d^{\ell-1}\log(d!))$ in $\Aut(T)$ (Corollary~\ref{cor:hdim}). Hypothesis (1) holds for generic $f$ of degree $d$, and the hypotheses are conditions on parities that do not depend on the labeling of the tree. Hypothesis (2) says that at each level $n\leq\ell$ some element of $H_n$ has different parities below two children of the root, so the parities below different children are not forced to agree. Hypothesis (3) only says that $\ell$ is the first level at which $H_n$ lies in the alternating group, and hypothesis (2) cannot be dropped, as the Chebyshev polynomial $T_3$ shows (Remark~\ref{rem:chebyshev}).

\begin{remark}[Hypothesis (2) cannot be dropped]\label{rem:chebyshev}
Let $f=T_3$ be the Chebyshev polynomial of degree $3$ over $\mathbb C$. Its geometric group is the closure of the iterated monodromy group of $T_3$, which is the infinite dihedral group \cite[Prop.~6.12.6]{Nek05}; so $G_n$ is dihedral of order $2\cdot3^n$ and $|H_n|=3$ for $n\geq2$. Then $G_1\cong S_3$, so hypothesis~(1) holds, and $H_2$ has odd order, so every element of $H_2$ has only even local permutations. Thus hypothesis~(3) holds with $\ell=2$, but hypothesis~(2) fails for $n=2$. The conclusion of Theorem~\ref{thm:main_group} fails as well, since it would give $|H_2|=(3!)^3/2=108$.
\end{remark}

Theorem~\ref{thm:main_group} determines the order of each $G_n$, and the stronger Theorem~\ref{thm:main_group_V} in \S\ref{sec:sign_conditions} also describes the kernel $H_n$ of each level, but neither determines $G$ itself as a subgroup of $\Aut(T)$. To describe the groups themselves, we define subgroups $B^I_{\ell,\infty}\subseteq M^I_{\ell,\infty}$ of $\Aut(T)$ by \emph{parity matching}. Let $\ell<\infty$ and let $I\subseteq\{1,\dots,\ell\}$ with $\ell\in I$. For $\sigma\in\Aut(T)$ and a node $y$, put $\xi^I_\sigma(y)=\prod_{i\in I}\sgn_i(\sigma,y)$, the product of the signs of the permutations of the descendants of $y$ at the depths $i\in I$. Then $M^I_{\ell,\infty}$ is the group of $\sigma$ for which $\xi^I_\sigma(y)$ is independent of the node $y$, and $B^I_{\ell,\infty}$ is the subgroup of index $2$ on which this constant is $1$ (Definition~\ref{def:MI}); the subscript $\infty$ indicates that the condition is imposed at every node of $T$. 
This construction generalizes the groups $Q_{\ell,\infty}\subseteq\widetilde Q_{\ell,\infty}$ \cite{BDNSWW24} and the groups $E_n$ of \cite{BEK21} (the case $\ell=2$). Similar groups appear for postcritically finite quadratic polynomials \cite{BGJT-periodic,BGJT-preperiodic}, where the conditions are more subtle. 
The groups $B^I_{\ell,\infty}$ have the same orders and indices in $\Aut(T_n)$ for every $I$ and $n$, but they are not conjugate in $\Aut(T)$ for different $I$ (see Remark~\ref{rem:E_Q_not_conjugate}).

\begin{theorem}\label{thm:intro_classification}
Let $d\geq3$ and $\ell\in\{2,3,\dots\}$, and let $G\leq\Aut(T)$ be fractal and satisfy hypotheses (1)--(3) of Theorem~\ref{thm:main_group} with this $\ell$. Then there is a unique $I\subseteq\{1,\dots,\ell\}$ with $\ell\in I$ such that the closure of $G$ in $\Aut(T)$ is $B^{I}_{\ell,\infty}$. In particular, if $G$ is closed then $G=B^{I}_{\ell,\infty}$, and $G$ is regular branch.
\end{theorem}

The next theorem describes $\Ggeom$ and $\Garith$ themselves. Here $T$ is labeled so that both groups are fractal (\S\ref{sec:arboreal_groups}), $k_\infty$ is the algebraic closure of $k$ in the field generated over $k(t)$ by all preimages of $t$ under the iterates of $f$, and $D_n$ is the discriminant, as a polynomial in $x$, of the numerator of $f^n(x)-t$.

\begin{theorem}\label{thm:intro_arboreal}
Let $f\in k(x)$ have degree $d\geq3$, and let $\ell\in\{2,3,\dots\}$. Suppose that $\Ggeom$ satisfies hypotheses (1)--(3) of Theorem~\ref{thm:main_group} with this $\ell$. Then there is a unique $I\subseteq\{1,\dots,\ell\}$ with $\ell\in I$ such that $\Ggeom=B^I_{\ell,\infty}$, and the following hold.
\begin{enumerate}
\item $[\Garith:\Ggeom]=[k_\infty:k]\leq2$. If $k_\infty=k$ then $\Garith=B^I_{\ell,\infty}$, and if $[k_\infty:k]=2$ then $\Garith=M^I_{\ell,\infty}$. The index is $2$ if and only if $\Harith_\ell\not\subseteq A_{d^\ell}$, where $\Harith_\ell = \ker(\Garith_\ell \to \Garith_{\ell-1})$.
\item $\Ggeom$ and $\Garith$ are regular branch groups.
\item If $\operatorname{char}k\neq2$, then $I$ is the unique subset $I'\ni\ell$ of $\{1,\dots,\ell\}$ for which $\prod_{i\in I'}D_i$ is a square in $\bar k(t)$. There is a constant $\mu\in k^\times$ with $\prod_{i\in I}D_i\in\mu\,(k(t)^\times)^2$, and $k_\infty=k(\sqrt\mu)$. So $\Garith=M^I_{\ell,\infty}$ if $\mu\notin(k^\times)^2$, and $\Garith=B^I_{\ell,\infty}$ if $\mu\in(k^\times)^2$.
\end{enumerate}
\end{theorem}

These are Theorems~\ref{thm:comparison} and~\ref{thm:arboreal_MI} and Corollary~\ref{cor:arboreal_branch}. In particular there are only $2^{\ell-1}$ possible geometric groups up to conjugacy for given $d$ and $\ell$.

The hypotheses of Theorems~\ref{thm:main_group} and~\ref{thm:intro_arboreal} concern only $\Ggeom$, so the theorems apply to every separable $f$ whose geometric group satisfies them. For tamely ramified $f$, the group $\Ggeom$ is topologically generated by inertia generators, whose cycle types on each level are given by the ramification indices of the iterates $f^n$ (Proposition~\ref{prop:inertia}). So the hypotheses can be checked by a finite computation from the critical orbit data and the monodromy of $f$. When they hold, the set $I$ is also found by a finite computation from the critical orbit data: it is the unique nonempty $J\subseteq\{1,\dots,\ell\}$ such that, for every inertia generator, the signs of its permutations of the levels $i\in J$ multiply to $1$ (Remark~\ref{rem:inertia_use}).

We illustrate this with two families, one postcritically infinite and one postcritically finite (\S\ref{sec:examples}). Let $f\in k[x]$ be a polynomial of degree $d\geq3$ with $\operatorname{char}k\neq2$ and $d-1$ distinct simple critical points that are postcritically infinite and collide exactly at level $\ell\geq2$ (Definition~\ref{def:portrait}). If $d$ is even, then $G^{\rm arith}=G^{\rm geom}=\Aut(T)$, so the collision imposes no restriction on the group. If $d$ is odd, then $G^{\rm geom}=B^I_{\ell,\infty}$ with $I=\{\ell-1,\ell\}$, and $G^{\rm arith}=M^I_{\ell,\infty}$ if $d^*:=(-1)^{(d-1)/2}d$ is not a square in $k$, and $B^I_{\ell,\infty}$ if it is (Theorem~\ref{thm:parity}). For $d=3$ this recovers the computation of the iterated monodromy groups in \cite{BDNSWW24}, and extends it to all odd $d$. For the second family, the dynamical Belyi maps of type $(d;e_1,e_2,e_3)$ with some $e_j$ even (and not of type $(6;4,4,5)$), $G^{\rm geom}$ satisfies hypotheses (1)--(3) with $\ell=2$ for every $d\geq3$, which recovers the structure of the groups in \cite{BEK21} for these types (Proposition~\ref{prop:belyi}, Theorem~\ref{thm:belyi}).

Initial work on this project used results of K\"onig, Neftin and Rosenberg \cite{KNR24}, which show that if $f\in\bQ[x]$ has degree $d\geq5$ and monodromy group $A_d$ or $S_d$, then $\Garith_n$ contains a subgroup isomorphic to $[A_d]^n$ for every $n$. The proof of Theorem~\ref{thm:main_group} instead uses the weaker condition that $H_n$ contain $A_d^{d^{n-1}}$ (Remark~\ref{rem:conj_implies_A}); this holds under the other hypotheses of the theorem, and the same argument covers $d=3,4$. The word \emph{large} in the title echoes the largeness defined in \cite{KNR24}.

After this work was completed, Zhu \cite{Zhu26} proved that for a tamely ramified polynomial over an algebraically closed field all of whose finite critical points wander, $G^{\rm geom}$ is of finite type, hence a regular branch group, and that its level orders and Hausdorff dimension are determined by its pattern depth; he does not compute the pattern group in general. For polynomials with colliding critical points and $d$ odd, $G^{\rm geom}=B^I_{\ell,\infty}$ has pattern group $B^I_{\ell,\ell}$ with $I = \{\ell-1, \ell\}$ and pattern depth $\ell$, which is one more than the critical depth $\ell-1$ of \cite{Zhu26}, and his Example 5.3 is the case $d=3$, $\ell=2$. These results establish the branch structure of the groups without describing them; ours identify the groups themselves, including $\Garith$ and the explicit branching subgroup (Proposition~\ref{prop:branch}), for every $f$ whose geometric group satisfies hypotheses (1)--(3) of Theorem~\ref{thm:main_group} with $\ell<\infty$ (Theorem~\ref{thm:intro_arboreal}), and Corollary~\ref{cor:hdim} gives the Hausdorff dimension directly from the level orders. Fari\~na-Asategui \cite[Thm.~2]{FA26} shows that $\Garith$ is branch if and only if $\Ggeom$ is, and then $k_\infty/k$ is finite. For the groups here we determine $k_\infty$ explicitly: $[k_\infty:k]\leq2$, and $k_\infty=k(\sqrt\mu)$ if $\operatorname{char}k\neq2$.

The paper is organized as follows. Section~\ref{sec:preliminaries} collects the notation and basic facts on tree automorphisms, signs and parity vectors. Section~\ref{sec:sign_conditions} proves Theorem~\ref{thm:main_group}. Section~\ref{sec:parity_groups} defines the parity-matching groups and Theorem~\ref{thm:intro_classification}. Section~\ref{sec:img} sets up the labeling and shows that $G^{\rm geom}$ and $G^{\rm arith}$ are fractal, proves that they are parity-matching groups (Theorem~\ref{thm:comparison}), identifies the set $I$ and the constant field using discriminants (Theorem~\ref{thm:arboreal_MI}), and describes the inertia generators. Section~\ref{sec:examples} treats the two families of examples and Section~\ref{sec:questions} lists some open questions.

\section{Preliminaries}\label{sec:preliminaries}

In this section we establish definitions and preliminary results used in later sections.
We first describe standard terminology of the theory of self-similar groups (rooted trees and their automorphisms, sections, self-similar and
fractal groups) developed by Nekrashevych~\cite{Nek05}, together with the rigid elements used in Section~\ref{sec:sign_conditions}. We then introduce the concepts of arboreal double transitivity and the $m$-th sign map, following the work of Benedetto et al.~\cite{BDNSWW24}. Finally we define the sign vector $\chi_n$ as in \cite{BEK21}, which records at which nodes of level $n-1$ an element of the level $n-1$ stabilizer acts by an odd permutation of the children, and relate it to the sign maps.

\subsection{Tree automorphisms and fractal groups}\label{sec:fractalgroups}
Fix $d\geq 2$ and let $X:=\{1,2,\dots,d\}$. Let
\[T=T_\infty:=\bigcup_{m=0}^\infty X^m\]
be the set of all finite words in the alphabet $X$, including the empty word $\varnothing$. The elements of $T$ are the nodes or vertices of the complete, regular, $d$-ary rooted tree graph: the root is $\varnothing$,
and each node $w$ is joined by an edge to each of its $d$ \emph{children} $wa$, $a\in X$ and these
are all the edges. If $w'=wu$ for a word $u$ (possibly empty), we say $w$ is an \emph{ancestor} of
$w'$ and $w'$ is a \emph{descendant} of $w$. 

\begin{figure}[ht]
\centering
\begin{tikzpicture}[node/.style={circle,draw,inner sep=1pt,minimum size=7mm,font=\small},lab/.style={font=\small,gray}]
  \node[node] (r) at (0,0) {$\varnothing$};
  \foreach \g/\gx in {1/-4,2/0,3/4}{
    \node[node] (a\g) at (\gx,1.6) {$\g$};
    \draw (r) -- (a\g);
    \foreach \j/\dx in {1/-1.3,2/0,3/1.3}{
      \pgfmathsetmacro{\lx}{\gx+\dx}
      \node[node] (b\g\j) at (\lx,3.2) {$\g\j$};
      \draw (a\g) -- (b\g\j);
    }
  }
  \node[lab,anchor=west] at (6.4,0) {$L_0$};
  \node[lab,anchor=west] at (6.4,1.6) {$L_1=X$};
  \node[lab,anchor=west] at (6.4,3.2) {$L_2=X^2$};
\end{tikzpicture}
\caption{The tree $T_2$ for $d=3$ and $X=\{1,2,3\}$. Each node is a word in $X$, and the children of $w$ are $w1$, $w2$, $w3$.}
\label{fig:tree}
\end{figure}
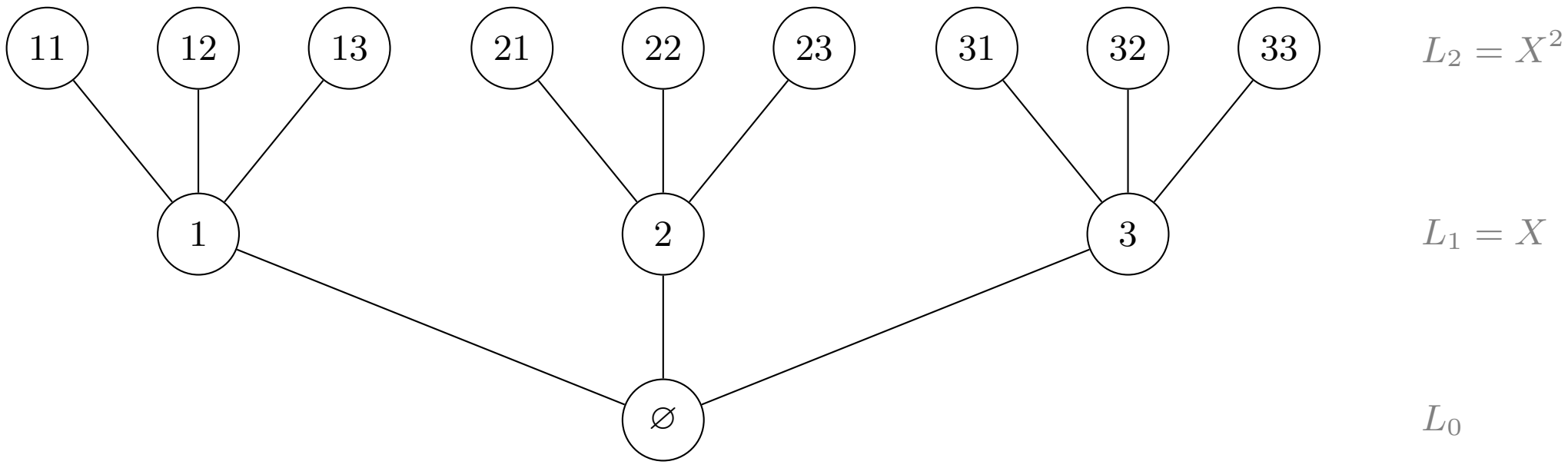

For $w\in T$, the \emph{length} $|w|$ is its number of letters.
We let $L_n:=X^n$ denote the words of length $n$, i.e. the set of nodes at \emph{level} $n$; in particular $L_1=X$.
For $0\leq n\leq\infty$, let
\[T_n:=\{w\in T:|w|\leq n\}=\bigcup_{m=0}^n L_m\]
be the tree truncated at level $n$. Figure~\ref{fig:tree} shows $T_2$ for $d=3$.

The labels in $X$ of the children of each node are part of the structure of $T$. If $T'$ is any rooted tree in which every node has $d$ children, a \emph{labeling} of $T'$ is an isomorphism of rooted trees $T'\to T$, that is, a choice of bijection from $X$ to the children of each node of $T'$. Two labelings differ by an element of $\Aut(T)$. We use labelings in \S\ref{sec:img}, where $T'$ is the tree of preimages of $t$.

For a node $w$ and $m\geq0$, let 
\[L_m(w):=\{wu:u\in L_m\} \qquad \text{and} \qquad T_m(w):=\{wu:u\in T_m\}\]
denote the set of descendants of $w$ that are
$m$ levels from $w$ and  the subtree of descendants of $w$ within $m$
levels of $w$, respectively. Thus $L_m=L_m(\varnothing)$ and $T_m=T_m(\varnothing)$, and $L_1(w)$ is the set of
children of $w$.

For $0\leq n\leq\infty$, an \emph{automorphism} of $T_n$ is a bijection $\sigma:T_n\to T_n$ with
$\sigma(\varnothing)=\varnothing$ such that for every $w\in T_n$ with $|w|<n$ and every $a\in X$ there
is $b\in X$ with $\sigma(wa)=\sigma(w)b$. Let $\Aut(T_n)$ be the group of automorphisms under
composition, where $\sigma\tau$ denotes applying $\tau$ first and then $\sigma$.

For $0\leq n\leq\infty$, $\sigma\in\Aut(T_n)$, and a node $w\in T_n$, there is a unique
$\sigma|_w\in\Aut(T_{n-|w|})$, called the \emph{section} of $\sigma$ at $w$, such that
\[\sigma(wu)=\sigma(w)\,\sigma|_w(u)\qquad\text{for all words } u \text{ with } |wu|\leq n.\]
One checks that
\begin{align}
(\sigma\tau)|_w &= \sigma|_{\tau(w)}\,\tau|_w, \label{eqn:section_mult}\\
\sigma|_{wu} &= (\sigma|_w)|_u, \label{eqn:section_iter}
\end{align}
for all words $u$ with $|wu|\leq n$.

For a node $w$ and $m\geq1$ with $|w|+m\leq n$, the section $\sigma|_w$ induces a permutation $\pi^{(m)}_{\sigma,w}$ of $X^m=L_m$, determined by
\begin{equation}\label{eqn:pi_def}
\sigma(wu)=\sigma(w)\,\pi^{(m)}_{\sigma,w}(u)\qquad(u\in X^m).
\end{equation}
For $m=1$ this is the \emph{local permutation} of $\sigma$ at $w$, which describes how $\sigma$ permutes the children of $w$, and we write $\pi_{\sigma,w}:=\pi^{(1)}_{\sigma,w}\in S_d=\mathrm{Sym}(X)$. It is defined using the labels in $X$, so it is a permutation of $X$ even when $\sigma(w)\neq w$. By Equation~\eqref{eqn:section_mult},
\begin{equation}\label{eqn:pi_mult}
\pi^{(m)}_{\sigma\tau,w}=\pi^{(m)}_{\sigma,\tau(w)}\circ\pi^{(m)}_{\tau,w},\qquad\text{in particular}\qquad\pi_{\sigma\tau,w}=\pi_{\sigma,\tau(w)}\,\pi_{\tau,w}.
\end{equation}

\begin{definition}\label{def:self-similar}
    A subgroup $G\leq\Aut(T)$ is \emph{self-similar} if $\sigma|_a\in G$ for every $\sigma\in G$
    and every $a\in X$. By~\eqref{eqn:section_iter}, $\sigma|_w\in G$ for every node $w$.
\end{definition}

Let $G\leq\Aut(T)$ be self-similar and let $w\in T$. The \emph{stabilizer} of $w$ in $G$ is
$\Stab_G(w)=\{\sigma\in G:\sigma(w)=w\}$. It has finite index in $G$, since the $G$-orbit of $w$ lies in the
finite set $L_{|w|}$. The map
\[\phi_w:\Stab_G(w)\to G,\qquad \phi_w(\sigma)=\sigma|_w,\]
is a homomorphism by~\eqref{eqn:section_mult} for $\sigma,\tau\in\Stab_G(w)$; it is the
\emph{virtual endomorphism} of $G$ associated to $w$.

\begin{definition}\label{def:fractal}
    A self-similar group $G\leq\Aut(T)$ is \emph{fractal} (or \emph{self-replicating}) if $G$ acts transitively on $X=L_1$ and $\phi_w:\Stab_G(w)\to G$ is
    surjective for every $w\in T$.
\end{definition}

\begin{remark}\label{rem:fractal_basics}
Let $G\leq\Aut(T)$ be fractal and $w\in T$. Since $\phi_w:\Stab_G(w)\to G$ is onto, the local permutations $\pi_{\sigma,w}$ of elements $\sigma\in\Stab_G(w)$ are exactly the root permutations of elements of $G$, that is, the elements of $G_1$. The local permutation at $w$ depends only on the action of $\sigma$ on $T_{|w|+1}$, so for $n>|w|$ the same holds for the elements of $\Stab_{G_n}(w)$, which are the truncations of the elements of $\Stab_G(w)$.
\end{remark}

For $0\leq m\leq n\leq\infty$, let \[\Res_{n,m}:\Aut(T_n)\to\Aut(T_m)\] be the homomorphism that
restricts an automorphism to $T_m$. For a subgroup $G\leq\Aut(T)$ and $n\geq0$, let
$G_n:=\Res_{\infty,n}(G)$, so $G_\infty=G$ and $G_0=1$. Then $\Res_{n,n-1}$ maps $G_n$ onto
$G_{n-1}$, and for $n\geq1$ we let
\[H_n:=\ker\big(\Res_{n,n-1}|_{G_n}\big)=\{\theta\in G_n:\theta\text{ is the identity on }T_{n-1}\}.\]
Thus $H_n$ is normal in $G_n$ and $G_n/H_n\cong G_{n-1}$. The \emph{level $n-1$ stabilizer} of $G$ is $\ker(\Res_{\infty,n-1}|_G)$, the set of elements of $G$ fixing every node of $T_{n-1}$; its image in $G_n$ is $H_n$. The corresponding subgroup of $\Aut(T_n)$ is $\cS_n:=\ker(\Aut(T_n)\to\Aut(T_{n-1}))$. Then $H_n=G_n\cap\cS_n$, so $H_n$ embeds in $S_d^{L_{n-1}}$. An element $s\in\cS_n$ fixes every node of $L_{n-1}$ and permutes the $d$ children of each, and $s\mapsto(\pi_{s,z})_{z\in L_{n-1}}$ is an isomorphism $\cS_n\cong S_d^{L_{n-1}}\cong S_d^{d^{n-1}}$. Let \[p_z:\cS_n\to S_d, \qquad s\mapsto\pi_{s,z}\] for the projection onto the $z$-coordinate. 

The next two definitions are specific to this paper. They describe elements of $G_n$ supported in the subtree of a node $w$ and acting as a $3$-cycle on the children of $w$. In \S\ref{sec:sign_conditions} we use commutators with such elements to move odd local permutations from one node to another.

\begin{definition}\label{def:rigid3}
Let $w\in T_n$ with $|w|\leq n-1$. We say that $g\in\Aut(T_n)$ is \emph{supported in the subtree of $w$} if $g$ fixes every node of $T_n$ that is not a proper descendant of $w$. We say that $g$ is a \emph{rigid $3$-cycle at $w$} if $g$ is supported in the subtree of $w$ and $\pi_{g,w}$ is a $3$-cycle.
\end{definition}

\begin{definition}\label{def:rtc}
For $n\geq1$ we say $G_n$ \emph{satisfies $(\mathrm{R}_n)$} if for every node $w\in T_n$ with $1\leq|w|\leq n-1$ the group $G_n$ contains a rigid $3$-cycle at $w$ of odd order. For $n=1$ the condition is empty.
\end{definition}

\subsection{Arboreal Double Transitivity}

\begin{definition}\label{def:tree_distance}
For nodes $x,y\in L_n$, let $w$ be their last common ancestor (their longest common prefix). The
\emph{tree distance} is $\dist_T(x,y):=n-|w|$, the number of edges on the path from $x$ to $w$
(equivalently, the graph distance from $y$ to $w$).
\end{definition}
The tree distance is preserved by automorphisms of $T_n$ (it is half the graph distance).

\begin{definition}\label{def:arb_doub_trans}
  We say $G\leq\Aut(T_n)$ is \emph{arboreally doubly transitive at level $n$} if, for every
  $0\leq m\leq n$, $G$ acts transitively on the set of ordered pairs of nodes in $L_n$ at tree
  distance $m$. The case $m=0$ says that $G$ is transitive on $L_n$.
\end{definition}

\begin{lemma}\label{lem:aut_adt}
Let $d\geq2$ and $n\geq1$. If $(z_0,z_1)$ and $(x_0,x_1)$ are ordered pairs of nodes at level $n$
with $\dist_T(z_0,z_1)=\dist_T(x_0,x_1)$, then there is $\sigma\in\Aut(T_n)$ with $\sigma(z_0)=x_0$
and $\sigma(z_1)=x_1$. That is, $\Aut(T_n)$ is arboreally doubly transitive.
\end{lemma}

\begin{proof}
The case $m=0$ is the transitivity of $\Aut(T_n)$ on $L_n$, so let $m\geq1$. Let $w,w'$ be the last common ancestors of $(z_0,z_1)$ and of $(x_0,x_1)$, both at level $n-m$, and let $y_i,y_i'$ be the children of $w,w'$ that are ancestors of $z_i,x_i$. Choose $\sigma\in\Aut(T_n)$ with $\sigma(w)=w'$. Since $S_d$ is $2$-transitive, we can compose $\sigma$ with an automorphism that only permutes the subtrees at the children of $w'$, so that $\sigma(y_i)=y_i'$. Finally, the automorphisms of $T_n$ supported on the subtree at $y_i'$ act transitively on its nodes at level $n$, so we can correct $\sigma$ separately on each of the two subtrees to get $\sigma(z_i)=x_i$.
\end{proof}

\subsection{The $m$-th sign map}\label{ssec:signmap}
\begin{definition}[The $m$-th sign map]\label{def:sign_map}
  Let $1\leq m\leq n\leq \infty$, $w\in T_n$ with $|w|\leq n-m$, and $\sigma\in\Aut(T_n)$. Let $\sgn_m(\sigma,w)\in\{\pm1\}$ be the sign of the permutation $\pi^{(m)}_{\sigma,w}$ of $L_m$ defined in Equation~\eqref{eqn:pi_def}.
\end{definition}

If $\sigma(w)=w$, then $\sgn_m(\sigma,w)$ is the sign of the permutation that $\sigma$ induces on the descendants of $w$ in $L_{|w|+m}$ (identifying $wu$ with $u$). If $\sigma(w)\neq w$, the sign depends on the labeling (see Remark~\ref{rem:labeling}).

By Equation~\eqref{eqn:pi_mult},
\begin{equation}\label{eqn:sign_mult_property}
\sgn_m(\sigma\tau, w) = \sgn_m(\sigma,\tau(w))\cdot \sgn_m(\tau, w).
\end{equation}

\begin{lemma}\label{lem:sign_rules}
Let $\sigma,\tau\in\Aut(T_n)$, let $1\leq m\leq n$, and let $w\in T_n$ with $|w|=n-m$.
\begin{enumerate}
\item \emph{(Product.)} If $\tau(w)=w$, then
  $\sgn_m(\sigma\tau,w)=\sgn_m(\sigma,w)\,\sgn_m(\tau,w)$. In particular, $\sgn_m(\cdot\,,w)$ is a
  homomorphism $\Stab_{\Aut(T_n)}(w)\to\{\pm1\}$, and $\sgn_m(\sigma^{-1},w)=\sgn_m(\sigma,w)$ for
  $\sigma\in\Stab_{\Aut(T_n)}(w)$.
\item \emph{(Conjugation.)} If $\sigma$ fixes $\tau^{-1}(w)$, then $\tau\sigma\tau^{-1}$ fixes
  $w$ and
  \[\sgn_m(\tau\sigma\tau^{-1},w)=\sgn_m(\sigma,\tau^{-1}(w)).\]
\end{enumerate}
\end{lemma}

\begin{proof}
Part (1) is Equation~\eqref{eqn:sign_mult_property} with $\tau(w)=w$. For part (2), put $u=\tau^{-1}(w)$, so $\sigma(u)=u$. Then $\tau\sigma\tau^{-1}(w)=\tau\sigma(u)=\tau(u)=w$, and
applying Equation~\eqref{eqn:sign_mult_property} twice (using $\sigma\tau^{-1}(w)=u$),
\[\sgn_m(\tau\sigma\tau^{-1},w)=\sgn_m(\tau,u)\,\sgn_m(\sigma,u)\,\sgn_m(\tau^{-1},w).\]
Since $\sgn_m(\tau,u)\sgn_m(\tau^{-1},w)=\sgn_m(\tau\tau^{-1},w)=1$, this equals $\sgn_m(\sigma,u)$.
\end{proof}

Now let $\theta\in H_n$, $1\leq m\leq n$, and $w\in L_{n-m}$.
Since $\theta$ fixes every node of $L_{n-1}$, it fixes $wu'$ for every $u'\in X^{m-1}$. Hence
\[
\pi^{(m)}_{\theta,w}(u'c)=u'\,\pi_{\theta,wu'}(c)\qquad(u'\in X^{m-1},\ c\in X),
\]
so $\pi^{(m)}_{\theta,w}$ permutes each block $\{u'c: c\in X\}$ within itself, acting as the local permutation of $\theta$ at $wu'$. Therefore
\begin{equation}\label{eqn:sign_product}
\sgn_m(\theta,w)=\prod_{z\in L_{m-1}(w)}\sgn_1(\theta,z),
\end{equation}
where $L_{m-1}(w)$ is the set of descendants of $w$ in $L_{n-1}$.

\subsection{Local parities and the map $\chi_n$}\label{ssec:chi}
Following \cite{BEK21}, we record the local parities of elements of $H_n$ in a vector. For $\theta\in H_n$ and $z\in L_{n-1}$, $\sgn_1(\theta,z)$ is the sign of the permutation of the
$d$ children of $z$ induced by $\theta$. We say $\theta$ is \emph{odd at $z$} if this sign is $-1$.
Let $\dlog:\{\pm1\}\to\bF_2$ be the isomorphism with $1\mapsto0$ and $-1\mapsto1$, and for $n\geq1$
define
\[\chi_n:H_n\to\bF_2^{L_{n-1}},\qquad \chi_n(\theta)_z=\dlog\sgn_1(\theta,z).\]
Thus $\chi_n(\theta)$ is the indicator vector of the set of nodes at which $\theta$ is odd; for
example, $\chi_n(\theta)=\mathbf e_{z_0}+\mathbf e_{z_1}$ means that $\theta$ is odd exactly at $z_0$
and $z_1$. Since $H_n$ fixes $L_{n-1}$ pointwise, Lemma~\ref{lem:sign_rules}(1) with $m=1$ shows that $\chi_n$ is a homomorphism,
and we write $V_n:=\chi_n(H_n)\subseteq\bF_2^{L_{n-1}}$.

For $s\in\cS_n$ (see \S\ref{sec:fractalgroups}), we extend $\chi_n$ to $\cS_n$ by letting $\chi_n(s)_z$ be the parity of $p_z(s)$. Then $\ker(\chi_n:\cS_n\to\bF_2^{L_{n-1}})=A_d^{L_{n-1}}$, and $\ker(\chi_n|_{H_n})=H_n\cap A_d^{L_{n-1}}$.

\begin{lemma}\label{lem:coord_conj}
Let $g\in\Aut(T_n)$, $s\in\cS_n$ and $z\in L_{n-1}$. Then $gsg^{-1}\in\cS_n$ and
\[p_{g(z)}(gsg^{-1})=\pi_{g,z}\;p_z(s)\;\pi_{g,z}^{-1}.\]
In particular $\chi_n(gsg^{-1})_{g(z)}=\chi_n(s)_z$, and the subgroups $\cS_n$ and $A_d^{L_{n-1}}$ are normal in $\Aut(T_n)$.
\end{lemma}
\begin{proof}
$\cS_n$ is a kernel, hence normal. Since $s$ fixes $z$ and $g^{-1}(g(z))=z$, the product formula gives
$\pi_{gsg^{-1},g(z)}=\pi_{g,s g^{-1}(g(z))}\,\pi_{s,g^{-1}(g(z))}\,\pi_{g^{-1},g(z)}=\pi_{g,z}\,\pi_{s,z}\,\pi_{g,z}^{-1}$, using $\pi_{g^{-1},g(z)}=\pi_{g,z}^{-1}$. Conjugate permutations have the same sign, which gives the formula for $\chi_n$. In particular, if all $p_z(s)$ are even then so are all $p_{g(z)}(gsg^{-1})$, so $A_d^{L_{n-1}}$ is normal in $\Aut(T_n)$.
\end{proof}

For $1\leq m\leq n$, let $\Sigma_m:\bF_2^{L_{n-1}}\to\bF_2^{L_{n-m}}$ be the map that sums over
descendants,
\[(\Sigma_m\mathbf v)_w=\sum_{z\in L_{m-1}(w)}\mathbf v_z\qquad(w\in L_{n-m});\]
the level $n$ is suppressed from the notation, and $\Sigma_1$ is the identity. By
Equation~\eqref{eqn:sign_product},
\begin{equation}\label{eqn:sigma_chi}
\dlog\sgn_m(\theta,w)=\big(\Sigma_m\chi_n(\theta)\big)_w\qquad(\theta\in H_n,\ w\in L_{n-m}).
\end{equation}

The group $G_n$ acts on $\bF_2^{L_r}$ for each $r\leq n$ by permuting coordinates according to its
action on the nodes of $L_r$, $(\tau\cdot\mathbf v)_z=\mathbf v_{\tau^{-1}(z)}$. In particular,
$\tau\cdot\mathbf e_z = \mathbf e_{\tau(z)}$. Since $H_n$ fixes $L_{n-1}$ pointwise, the action on
$\bF_2^{L_{n-1}}$ factors through $G_n/H_n\cong G_{n-1}$. Since $H_n$ is normal in $G_n$,
conjugation by $\tau\in G_n$ preserves $H_n$, and Lemma~\ref{lem:sign_rules}(2) with $m=1$ and $w=z\in L_{n-1}$
(note that $\theta$ fixes $\tau^{-1}(z)\in L_{n-1}$) shows that $\chi_n$ is equivariant:
\begin{equation}\label{eqn:chi_equivariance}
\chi_n(\tau\theta\tau^{-1})=\tau\cdot\chi_n(\theta)\qquad\text{for all }\tau\in G_n,\ \theta\in H_n.
\end{equation}
In particular, $V_n$ is a $G_{n-1}$-invariant subgroup of $\bF_2^{L_{n-1}}$. The maps $\Sigma_m$ are
also equivariant, $\Sigma_m(\tau\cdot\mathbf v)=\tau\cdot\Sigma_m(\mathbf v)$, because $\tau^{-1}$ maps
$L_{m-1}(w)$ bijectively onto $L_{m-1}(\tau^{-1}(w))$.

For $1\leq\ell\leq n$ put
\[\mathcal V_{\ell,n}:=\ker\big(\Sigma_\ell:\bF_2^{L_{n-1}}\to\bF_2^{L_{n-\ell}}\big)
=\Big\{\mathbf v:\ \textstyle\sum_{z\in L_{\ell-1}(w)}\mathbf v_z=0\ \text{ for every } w\in L_{n-\ell}\Big\},\]
the intersection of $d^{n-\ell}$ hyperplanes. In particular, $\mathcal V_{n,n}$ is the set of vectors of even
weight, and $\mathcal V_{2,n}\subseteq\mathcal V_{\ell,n}$ for $2\leq\ell\leq n$.

Let $A_{d^n}$ denote the group of even permutations of $L_n$. We write $H_n\subseteq A_{d^n}$ if every
element of $H_n$ induces an even permutation of $L_n$.

\begin{lemma}\label{lem:parity}
For $\theta\in H_n$, the permutation of $L_n$ induced by $\theta$ is even if and only if $\chi_n(\theta)$ has
even weight. Hence $H_n\subseteq A_{d^n}$ if and only if $V_n\subseteq\mathcal V_{n,n}$.
\end{lemma}
\begin{proof}
Apply Equation~\eqref{eqn:sigma_chi} with $m=n$ and $w$ the root: $\dlog\sgn_n(\theta,\varnothing)=\sum_z\chi_n(\theta)_z$.
\end{proof}

\begin{lemma}\label{lem:pairs_span}
$\mathcal V_{\ell,n}$ is spanned by the vectors $\mathbf e_x+\mathbf e_{x'}$ with $x\neq x'\in L_{n-1}$ and
$\dist_T(x,x')\leq\ell-1$.
\end{lemma}
\begin{proof}
Two nodes of $L_{n-1}$ have $\dist_T\leq\ell-1$ if and only if they lie in the same set $L_{\ell-1}(w)$ for some
$w\in L_{n-\ell}$. The sets $L_{\ell-1}(w)$ partition $L_{n-1}$, and on each block the kernel of the
coordinate sum is spanned by the vectors $\mathbf e_x+\mathbf e_{x'}$ with $x,x'$ in the block.
\end{proof}

\begin{lemma}\label{lem:unionofhyperplanes}
Suppose $G$ is self-similar and $H_\ell\subseteq A_{d^\ell}$ for some $\ell\geq1$. Then $V_n\subseteq\mathcal V_{\ell,n}$ for all $n\geq\ell$.
\end{lemma}
\begin{proof}
Let $\theta\in H_n$ and $w\in L_{n-\ell}$. Choose $\theta'\in G$ restricting to $\theta$ on $T_n$. Since $\theta$
is trivial on $T_{n-1}$, $\theta'(w)=w$, so $\theta'|_w\in G$ because $G$ is self-similar. Its truncation to
$T_\ell$ is the section $\theta|_w$, which is therefore in $G_\ell$ and trivial on $T_{\ell-1}$, since
$wu\in T_{n-1}$ for $|u|\leq\ell-1$. Thus $\theta|_w\in H_\ell\subseteq A_{d^\ell}$. As $\pi^{(\ell)}_{\theta,w}$ is the
permutation of $L_\ell$ induced by $\theta|_w$, we get $\sgn_\ell(\theta,w)=1$, that is
$(\Sigma_\ell\chi_n(\theta))_w=0$ by Equation~\eqref{eqn:sigma_chi}.
\end{proof}

\begin{remark}[Dependence on the labeling]\label{rem:labeling}
The signs $\sgn_m(\sigma,w)$ are computed using the labels in $X$ of the children of every node. If $\sigma(w)=w$, the permutation $\pi^{(m)}_{\sigma,w}$ has the same labeling at its source and its target, so $\sgn_m(\sigma,w)$ does not depend on the labeling. If $\sigma(w)\neq w$, it does, because relabeling the children of $\sigma(w)$ by an odd permutation changes the sign of $\pi_{\sigma,w}$. Relabeling $T$ replaces $G$ by a conjugate in $\Aut(T)$.

Everything we use about elements of $H_n$ is unaffected by this. For $\theta\in H_n$ and $w\in T_{n-1}$ we have $\theta(w)=w$, so $\sgn_m(\theta,w)$ and $\chi_n(\theta)$ do not depend on the labeling. Neither do the hypotheses (1)--(3) of Theorem~\ref{thm:main_group}, because membership in $A_{d^n}$ does not involve the labels.

By contrast, the subgroup $[A_d]^n\leq\Aut(T_n)$ of automorphisms all of whose local permutations are even \emph{does} depend on the labeling: its relabelings are exactly its conjugates. The subgroup $A_d^{L_{n-1}}\subseteq\cS_n$ is normal in $\Aut(T_n)$ by Lemma~\ref{lem:coord_conj}, so it does not depend on the labeling.
\end{remark}

\section{Sign conditions and large fractal groups}\label{sec:sign_conditions}

In this section we prove Theorem~\ref{thm:main_group}. Throughout this section $d\geq3$ and $G\leq\Aut(T)$; most results assume that $G$ is fractal, and we state the hypotheses explicitly. We use the notation and terminology of \S\ref{sec:preliminaries}.

The proof has two parts. If $A_d^{L_{n-1}}\subseteq H_n$ (condition $(\mathrm A_n)$, Definition~\ref{def:An}), then $|H_n|=|A_d|^{d^{n-1}}|V_n|$, so the order of $G_n$ is determined by $V_n$. In the first part, \S\ref{sec:realizing} and \S\ref{sec:dichotomy}, we assume $(\mathrm A_n)$ and study $V_n$. We construct elements of $H_n$ whose sign vector has exactly two nonzero coordinates, and we use them to show that at a level $n$ with $G_{n-1}=\Aut(T_{n-1})$, $V_n$ is either all of $\bF_2^{L_{n-1}}$ or the subspace of vectors of even weight. In the second part, \S\ref{sec:automatic}, we show that $(\mathrm A_n)$ holds automatically for fractal $G$ with $G_1=S_d$ once hypothesis (2) of Theorem~\ref{thm:main_group} holds at $n=2$. This is where $d=3$, $d=4$ and $d\geq5$ need different arguments, because $A_3$ is abelian, $A_4$ has the normal Klein four-subgroup, and $A_d$ is simple for $d\geq5$. In \S\ref{sec:main_theorem} we combine the two parts and propagate the parity condition to higher levels to prove Theorem~\ref{thm:main_group}.

\subsection{Realizing sign vectors in $H_n$}\label{sec:realizing}

The next three lemmas construct elements of $H_n$
whose sign vector $\chi_n$ has exactly two nonzero coordinates. The arguments follow the
constructions of Benedetto, DeGroot, Ni, Seid, Wei, and Winton \cite{BDNSWW24}, whose results are
stated for $d=3$ and a specific family of subgroups of $\Aut(T)$, but whose proofs we recast in
terms of the sign vectors $\chi_n$. Lemma~\ref{lem:shrinking_tree_distance} follows
\cite[Lemma~4.2, Step~1]{BDNSWW24}, and the proof of Lemma~\ref{lem:lifting_double_odds} is based on 
\cite[Theorem~4.3, Steps~2--4]{BDNSWW24}. The hypothesis of
Lemma~\ref{lem:doubleoddgenerators} that $H_n$ contains an element whose signs over two letters
differ plays the role of the assumption in \cite[Theorem~4.3]{BDNSWW24} that $G$ is not contained
in any of the subgroups $H_{\ell,i}$ when $n=\ell$, which is used in Step~5 there.

\begin{lemma}\label{lem:shrinking_tree_distance}
  Let $G\leq\Aut(T)$ and $n\geq2$, and suppose $G_{n-1}$ is arboreally doubly transitive. Let
  $1\leq m\leq n-1$. Suppose there are $z,z'\in L_{n-1}$ with $\dist_T(z,z')=m$ and
  $\mathbf e_{z}+\mathbf e_{z'}\in V_n$. Then $\mathbf e_{x}+\mathbf e_{x'}\in V_n$ for every pair
  of distinct nodes $x,x'\in L_{n-1}$ with $\dist_T(x,x')\leq m$. Equivalently, if some element of $H_n$ is odd
  exactly at $z$ and $z'$, then for every such pair $x,x'$ some element of $H_n$ is odd exactly at $x$ and $x'$.
\end{lemma}

\begin{proof}
  Write $z_0:=z$, $z_1:=z'$, $x_0:=x$ and $x_1:=x'$. Let $w\in L_{n-1-m}$ be the ancestor of $x_0$; it is also an ancestor of $x_1$,
  since $\dist_T(x_0,x_1)\leq m$. Since $d\geq3$, there is a letter $c\in X$ such that $wc$ is an
  ancestor of neither $x_0$ nor $x_1$. Let $x_2\in L_{n-1}$ be a descendant of $wc$. Then $w$ is the
  last common ancestor of $x_0$ and $x_2$, and of $x_1$ and $x_2$, so
  $\dist_T(x_0,x_2)=\dist_T(x_1,x_2)=m=\dist_T(z_0,z_1)$. Since $G_{n-1}$ is arboreally doubly
  transitive, there are $\tau_0,\tau_1\in G_{n-1}$ with $\tau_0(z_0,z_1)=(x_0,x_2)$ and
  $\tau_1(z_0,z_1)=(x_1,x_2)$.

  Since $V_n$ is $G_{n-1}$-invariant and $\tau\cdot\mathbf e_z=\mathbf e_{\tau(z)}$,
  \[\mathbf e_{x_0}+\mathbf e_{x_2}=\tau_0\cdot(\mathbf e_{z_0}+\mathbf e_{z_1})\in V_n\quad\text{and}\quad
  \mathbf e_{x_1}+\mathbf e_{x_2}=\tau_1\cdot(\mathbf e_{z_0}+\mathbf e_{z_1})\in V_n.\]
  Since $V_n$ is a subgroup, $\mathbf e_{x_0}+\mathbf e_{x_1}=(\mathbf e_{x_0}+\mathbf e_{x_2})+
  (\mathbf e_{x_1}+\mathbf e_{x_2})\in V_n$.
\end{proof}

\begin{lemma}\label{lem:lifting_double_odds}
  Let $G\leq\Aut(T)$ be fractal, let $n\geq3$ and $1\leq m\leq n-2$, and suppose $G_{n-1}$ is
  arboreally doubly transitive. Suppose that
  \begin{enumerate}
  \item $G_{n-1}$ contains a rigid $3$-cycle (Definition~\ref{def:rigid3}), of any order, at some node $w\in L_{n-m-1}$, and
  \item $\mathbf e_{y}+\mathbf e_{y'}\in V_{n-1}$ for some $y,y'\in L_{n-2}$ with $\dist_T(y,y')\geq m$.
  \end{enumerate}
  Then there are $z,z'\in L_{n-1}$ with $\dist_T(z,z')=m$ and $\mathbf e_{z}+\mathbf e_{z'}\in V_n$.
  Equivalently, if $G_{n-1}$ contains a rigid $3$-cycle at some node of $L_{n-m-1}$ and some element of $H_{n-1}$ is odd
  exactly at two nodes of $L_{n-2}$ at tree distance at least $m$, then some element of $H_n$ is odd exactly at two
  nodes of $L_{n-1}$ at tree distance $m$.
\end{lemma}

\begin{proof}
  \emph{Step 1: The rigid $3$-cycle and the nodes $z_i$.} By hypothesis~(1), fix a node $w\in L_{n-m-1}$ and a rigid $3$-cycle $\tilde\tau\in G_{n-1}$ at $w$. Let $a\in X$ be the first letter of $w$ (note $|w|=n-m-1\geq1$). Write $T_{n-2}(a)$ for the subtree of $T_{n-1}$ rooted at $a$, and $L_{n-2}(a)$ for the set of its nodes at level $n-1$ (the descendants of $a$ in $L_{n-1}$). Let $b_0,b_1,b_2\in X$ be the letters with $\tilde\tau(wb_i)=wb_{i+1}$, with indices mod $3$. The only properties of $\tilde\tau$ used below are: (a) $\tilde\tau$ fixes every node of $T_{n-1}$ outside the subtree $T_{n-2}(a)$, since all proper descendants of $w$ lie in it; and (b) $\tilde\tau$ maps the subtree rooted at $wb_i$ onto the subtree rooted at $wb_{i+1}$. Let
  $\tau\in G_n$ be a lift of $\tilde\tau$. Fix $z_0\in L_{m-1}(wb_0)$ and put $z_i:=\tilde\tau^{\,i}(z_0)$ for $i\geq0$. Then $z_i$ is a descendant of $wb_{i\bmod 3}$ and
  $\tau\cdot\mathbf e_{z_i}=\mathbf e_{z_{i+1}}$. Descendants of different children of $w$ have last common ancestor $w$, so $\dist_T(z_i,z_j)=m$ whenever $i\not\equiv j\pmod 3$. In particular $\dist_T(z_0,z_2)=\dist_T(z_0,z_4)=m$.

By (a) and (b), $\tilde\tau$ moves only nodes in $T_{n-2}(a)$ and preserves $T_{n-2}(a)$. The map $y\mapsto ay$ is a bijection $L_{n-2}\to L_{n-2}(a)$ that preserves tree distance, so we may write $z_i=a\,x_i$ with $x_i\in L_{n-2}$. In particular, $x_0,x_2$ are distinct with $\dist_T(x_0,x_2)=\dist_T(z_0,z_2)=m$.

  \emph{Step 2: Reduction to pairs at distance exactly $m$.} First we show $G_{n-2}$ is arboreally doubly transitive. Let $(u,u')$ and $(v,v')$ be pairs in $L_{n-2}$ at the same distance, and fix $c\in X$. The pairs $(uc,u'c)$ and $(vc,v'c)$ in $L_{n-1}$ are at the same distance, so some $g\in G_{n-1}$ carries one to the other, and its restriction to $T_{n-2}$ carries $(u,u')$ to $(v,v')$.

  Now put $m':=\dist_T(y,y')$, so $m\leq m'\leq n-2$ by hypothesis~(2). Since $n-1\geq2$, $G_{n-2}$ is arboreally doubly transitive, and $\mathbf e_{y}+\mathbf e_{y'}\in V_{n-1}$ with $\dist_T(y,y')=m'$, Lemma~\ref{lem:shrinking_tree_distance} (with $n-1$ in place of $n$ and $m'$ in place of $m$) gives
  \[\mathbf e_{x}+\mathbf e_{x'}\in V_{n-1}\qquad\text{for all distinct }x,x'\in L_{n-2}\text{ with }\dist_T(x,x')\leq m'.\]
  In particular this holds whenever $\dist_T(x,x')=m$, and since $V_{n-1}=\chi_{n-1}(H_{n-1})$, for every such pair there is $\tilde\sigma\in H_{n-1}$ with $\chi_{n-1}(\tilde\sigma)=\mathbf e_{x}+\mathbf e_{x'}$. This is the form in which hypothesis~(2) is used below.

  \emph{Step 3: Lifting an element of $H_{n-1}$.} By Step~2, applied to the pair $x_0,x_2$, there is $\tilde\sigma\in H_{n-1}$ with
  $\chi_{n-1}(\tilde\sigma)=\mathbf e_{x_0}+\mathbf e_{x_2}$. Choose $\sigma'\in G$ restricting to
  $\tilde\sigma$ on $T_{n-1}$, which is possible since $G_{n-1}=\Res_{\infty,n-1}(G)$. Since $G$ is fractal,
  there is $\hat\sigma\in\Stab_G(a)$ with $\hat\sigma|_a=\sigma'$. Let $\sigma\in G_n$ be the
  restriction of $\hat\sigma$ to $T_n$. Then $\sigma|_a=\tilde\sigma$ as automorphisms of $T_{n-1}$,
  so $\sigma(au)=a\,\tilde\sigma(u)$ for $|u|\leq n-1$. Since $\tilde\sigma$ is the identity on
  $T_{n-2}$, $\sigma$ fixes $T_{n-2}(a)$ pointwise. Moreover, for $y\in L_{n-2}$ the local
  permutation of $\sigma$ at $ay$ is that of $\tilde\sigma$ at $y$, because
  $\sigma|_{ay}=(\sigma|_a)|_y=\tilde\sigma|_y$, so $\sgn_1(\sigma,ay)=\sgn_1(\tilde\sigma,y)$. Writing
  $\mathbf s:=\mathbf e_{z_0}+\mathbf e_{z_2}$, this says
  \[\dlog\sgn_1(\sigma,z)=\mathbf s_z\qquad\text{for all } z\in L_{n-2}(a).\]

  \emph{Step 4: The first commutator.} Let $\rho:=\tau\sigma\tau^{-1}$ and
  $\lambda:=\sigma\rho^{-1}=\sigma\tau\sigma^{-1}\tau^{-1}$. Since $\sigma$ fixes $T_{n-2}(a)$ pointwise and $\tau$ preserves $T_{n-2}(a)$, the conjugate $\rho$ also fixes $T_{n-2}(a)$ pointwise. Also $\lambda\in H_n$: on $T_{n-1}$, $\sigma$ moves
  only nodes outside $T_{n-2}(a)$ and $\tilde\tau$ moves only nodes in $T_{n-2}(a)$, so they have
  disjoint supports and commute, hence $\lambda$ is the identity on $T_{n-1}$. Let $z\in L_{n-2}(a)$. Since $\sigma$ and $\rho$ fix $z$, Lemma~\ref{lem:sign_rules}(1) gives
  $\sgn_1(\lambda,z)=\sgn_1(\sigma,z)\sgn_1(\rho,z)$, using $\sgn_1(\rho^{-1},z)=\sgn_1(\rho,z)$.
  Since $\sigma$ fixes $\tau^{-1}(z)\in L_{n-2}(a)$, part~(2) of the same lemma gives
  $\sgn_1(\rho,z)=\sgn_1(\sigma,\tau^{-1}(z))$. Hence, with $\mathbf v:=\chi_n(\lambda)$,
  \[\mathbf v_z=\mathbf s_z+\mathbf s_{\tau^{-1}(z)}=(\mathbf s+\tau\cdot\mathbf s)_z
  \qquad\text{for } z\in L_{n-2}(a),\]
  while we make no claim about $\mathbf v_z$ for $z\notin L_{n-2}(a)$. 
  
  \emph{Step 5: The second commutator.} Let $\mu:=\lambda\tau\lambda^{-1}\tau^{-1}=\lambda(\tau\lambda\tau^{-1})^{-1}
  \in H_n$ (as $H_n$ is normal). Here $\lambda\in H_n$, so, since $\chi_n$ is a homomorphism, Equation~\eqref{eqn:chi_equivariance}
  applies and gives $\chi_n(\mu)=\mathbf v+\tau\cdot\mathbf v$. In coordinates, using $(\tau\cdot\mathbf v)_z=\mathbf v_{\tau^{-1}(z)}$,
  \[\chi_n(\mu)_z=\mathbf v_z+\mathbf v_{\tau^{-1}(z)}\qquad(z\in L_{n-1}).\]
  If $z\notin L_{n-2}(a)$, then $\tau^{-1}(z)=z$, since $\tilde\tau$ is the identity off $T_{n-2}(a)$, so $\chi_n(\mu)_z=0$ whatever $\mathbf v_z$ is. If $z\in L_{n-2}(a)$, then
  $\tau^{-1}(z)\in L_{n-2}(a)$, so $\chi_n(\mu)_z$ depends only on $\mathbf v$ restricted to
  $L_{n-2}(a)$, where $\mathbf v=(1+\tau)\mathbf s$. Since we are in characteristic $2$,
  $(1+\tau)^2=1+\tau^2$, so on $L_{n-2}(a)$
  \[\chi_n(\mu)=\mathbf s+\tau^2\cdot\mathbf s=(\mathbf e_{z_0}+\mathbf e_{z_2})+
  (\mathbf e_{z_2}+\mathbf e_{z_4})=\mathbf e_{z_0}+\mathbf e_{z_4},\]
  using $\tau^2\cdot\mathbf e_{z_0}=\mathbf e_{z_2}$ and $\tau^2\cdot\mathbf e_{z_2}=\mathbf e_{z_4}$.
  Hence $\chi_n(\mu)=\mathbf e_{z_0}+\mathbf e_{z_4}$ with $\dist_T(z_0,z_4)=m$, so
  $\mathbf e_{z_0}+\mathbf e_{z_4}\in V_n$. This proves the lemma, with $z:=z_0$ and $z':=z_4$.
\end{proof}

\begin{lemma}\label{lem:doubleoddgenerators}
  Let $G\leq\Aut(T)$ be fractal, let $n\geq2$, and suppose $G_{n-1}=\Aut(T_{n-1})$. Suppose there are
  $\sigma\in H_n$ and letters $a,b\in X$ with $\sgn_{n-1}(\sigma,a)=1$ and $\sgn_{n-1}(\sigma,b)=-1$.
  Then $\mathbf e_{x}+\mathbf e_{x'}\in V_n$ for all distinct $x,x'\in L_{n-1}$. Equivalently,
  for all such $x,x'$ there is $\psi\in H_n$ that is odd exactly at $x$ and $x'$.
\end{lemma}

\begin{proof}
  Since $G_{n-1}=\Aut(T_{n-1})$, the group $G_{n-1}$ is arboreally doubly transitive by
  Lemma~\ref{lem:aut_adt}, $G_{n-1}$ contains a rigid $3$-cycle (of order $3$) at every node $w$ with $1\leq|w|\leq n-2$, so hypothesis~(1) of Lemma~\ref{lem:lifting_double_odds} holds for every $m$, and $H_{n-1}=S_d^{L_{n-2}}$ consists of
  all automorphisms of $T_{n-1}$ that are trivial on $T_{n-2}$. Let $\mathbf s:=\Sigma_{n-1}\chi_n(\sigma)\in\bF_2^{X}$.
  By Equation~\eqref{eqn:sigma_chi}, $\mathbf s_c=\dlog\sgn_{n-1}(\sigma,c)$ for $c\in X$, so $\mathbf s_a=0$ and $\mathbf s_b=1$.

  \emph{Step 1: A commutator that is odd over exactly two letters.} Since $G_{n-1}=\Aut(T_{n-1})$ and $n\geq2$, we have $G_1=S_d$, so there is $\tau\in G_n$ whose
  action on the letters $X$ is the transposition $(a\,b)$. Put
  \[\lambda:=\sigma\tau\sigma^{-1}\tau^{-1}=\sigma(\tau\sigma\tau^{-1})^{-1}.\]
  Since $\sigma\in H_n$ and $H_n$ is normal in $G_n$, we have $\lambda\in H_n$. Let
  $\mathbf v:=\chi_n(\lambda)\in V_n$. Since $\chi_n$ is a homomorphism, Equation~\eqref{eqn:chi_equivariance}
  gives
  \[\mathbf v=\chi_n(\sigma)+\tau\cdot\chi_n(\sigma).\]
  Since $\Sigma_{n-1}$ is equivariant, $\Sigma_{n-1}\mathbf v=\mathbf s+\tau\cdot\mathbf s$, that is,
  $(\Sigma_{n-1}\mathbf v)_c=\mathbf s_c+\mathbf s_{\tau^{-1}(c)}$ for $c\in X$. Now $\tau$ swaps $a$ and $b$ and fixes every other
  letter, so
  \[\Sigma_{n-1}\mathbf v=\mathbf e_a+\mathbf e_b.\]
  Let $O\subseteq L_{n-1}$ be the support of $\mathbf v$. Then $|O\cap L_{n-2}(c)|$ is odd for
  $c\in\{a,b\}$ and even for every other $c\in X$. Choose $z_0\in O\cap L_{n-2}(a)$ and
  $z_1\in O\cap L_{n-2}(b)$. The remaining elements of $O$ descended from each letter are even in number, so
  we can enumerate them as $z_2,\dots,z_{2r+1}$ in such a way that each pair $\{z_{2i},z_{2i+1}\}$
  ($1\leq i\leq r$) descends from a single letter. Then $\dist_T(z_{2i},z_{2i+1})\leq n-2$ and
  \[\mathbf v=\mathbf e_{z_0}+\mathbf e_{z_1}+\sum_{i=1}^r(\mathbf e_{z_{2i}}+\mathbf e_{z_{2i+1}}).\]
  For $n=2$ we have $L_{0}(c)=\{c\}$, so $O=\{a,b\}$ and $r=0$.

  \emph{Step 2: Pairs at distance at most $n-2$.} We claim that $\mathbf e_x+\mathbf e_{x'}\in V_n$ for all distinct $x,x'\in L_{n-1}$
  with $\dist_T(x,x')\leq n-2$. If $n=2$ there are no such pairs. Suppose $n\geq3$. Take distinct
  $y,y'\in L_{n-2}$ with $\dist_T(y,y')=n-2$. The element of $H_{n-1}=S_d^{L_{n-2}}$ that
  transposes two children of $y$, transposes two children of $y'$, and is trivial elsewhere has $\chi_{n-1}$
  equal to $\mathbf e_{y}+\mathbf e_{y'}$. So hypothesis~(2) of Lemma~\ref{lem:lifting_double_odds}
  holds with $m=n-2$, and that lemma gives $z,z'\in L_{n-1}$ with $\dist_T(z,z')=n-2$ and
  $\mathbf e_{z}+\mathbf e_{z'}\in V_n$. Lemma~\ref{lem:shrinking_tree_distance} with $m=n-2$ then
  gives the claim.

  \emph{Step 3: Pairs at distance $n-1$.} The nodes $z_0$ and $z_1$ descend from different letters, so $\dist_T(z_0,z_1)=n-1$. By Steps 1 and 2 and since $V_n$ is a subgroup,
  \[\mathbf e_{z_0}+\mathbf e_{z_1}=\mathbf v+\sum_{i=1}^r(\mathbf e_{z_{2i}}+\mathbf e_{z_{2i+1}})\in V_n.\]
  Lemma~\ref{lem:shrinking_tree_distance} with $m=n-1$ therefore gives $\mathbf e_{x}+\mathbf e_{x'}\in V_n$
  for every pair of distinct $x,x'\in L_{n-1}$, since all such pairs have $\dist_T\leq n-1$.
\end{proof}

\subsection{Groups with $A_d^{L_{n-1}}\subseteq H_n$}\label{sec:dichotomy}

Recall that $H_n=G_n\cap\cS_n$, and that $\chi_n$ extends to $\cS_n$ with kernel $A_d^{L_{n-1}}$ (\S\ref{ssec:chi}). Not every result in this subsection requires $G$ to be fractal; we add this hypothesis where it is needed. The following condition is what we need from the group, beyond fractality and $G_1=S_d$. In \S\ref{sec:automatic} we show that it is automatic.

\begin{definition}\label{def:An}
For $n\geq2$ we say $G$ satisfies $(\mathrm A_n)$ if $A_d^{L_{n-1}}\subseteq H_n$.
\end{definition}

\begin{remark}\label{rem:conj_implies_A}
If $G_n$ contains a conjugate $h[A_d]^nh^{-1}$ of $[A_d]^n$, then $(\mathrm A_n)$ holds: since $\cS_n$ and $A_d^{L_{n-1}}$ are normal in $\Aut(T_n)$ (Lemma~\ref{lem:coord_conj}), $\cS_n\cap h[A_d]^nh^{-1}=h(\cS_n\cap[A_d]^n)h^{-1}=hA_d^{L_{n-1}}h^{-1}=A_d^{L_{n-1}}$. Thus $(\mathrm A_n)$ is implied by the condition that $G_n$ contain $[A_d]^n$ up to relabeling (Remark~\ref{rem:labeling}).

Compare \cite{KNR24}. Theorem~1.1 of~\cite{KNR24} says that if $f=f_1\circ\cdots\circ f_r$ with $f_i\in\bQ[x]$ of degree $d_i\geq5$ and $\mathrm{Mon}(f_i)\in\{A_{d_i},S_{d_i}\}$ for $i=1,\dots,r$, then $\mathrm{Mon}(f)$ contains a subgroup isomorphic to $A_{d_r}\wr\cdots\wr A_{d_1}$. Here $\mathrm{Mon}(g)=\Gal(\bQ(g^{-1}(t))/\bQ(t))$ is the Galois group of the splitting field of $g(x)-t$ over $\bQ(t)$, so $\mathrm{Mon}(f^n)=\Garith_n$. Taking $f_1=\cdots=f_n=f$ of degree $d\geq5$ with $\mathrm{Mon}(f)\in\{A_d,S_d\}$ gives a subgroup of $\Garith_n$ isomorphic to $[A_d]^n$. We do not use this, since Proposition~\ref{prop:automatic} proves $(\mathrm A_n)$ directly from the sign conditions.
\end{remark}

If $(\mathrm A_n)$ holds then $H_n=\chi_n^{-1}(V_n)$ and
\begin{equation}\label{eqn:H_from_V}
|H_n|=|A_d|^{d^{n-1}}\,|V_n|.
\end{equation}

\begin{lemma}\label{lem:Gn_adt}
Let $n\geq2$ and let $G$ be fractal with $G_1=S_d$. If $G_{n-1}$ is arboreally doubly transitive and $(\mathrm A_n)$ holds, then $G_n$ is arboreally doubly transitive.
\end{lemma}
\begin{proof}
Let $x_1,x_1',x_2,x_2'\in L_n$ with $\dist_T(x_1,x_1')=\dist_T(x_2,x_2')=j$, $0\leq j\leq n$. Write $\bar x$ for the parent of $x\in L_n$ in $L_{n-1}$. Recall that automorphisms preserve tree distance. By Remark~\ref{rem:fractal_basics}, for $z\in L_{n-1}$ the local permutations at $z$ of elements of $\Stab_{G_n}(z)$ are all of $G_1=S_d$.

\emph{$j\leq1$.} Here $x_i=x_i'$ if $j=0$, and $x_i,x_i'$ are distinct children of $\bar x_i$ if $j=1$. Since $G_{n-1}$ is transitive on $L_{n-1}$, there is $\sigma\in G_n$ with $\sigma(\bar x_1)=\bar x_2$. Then $\sigma(x_1),\sigma(x_1')$ are children of $\bar x_2$, equal if $j=0$ and distinct if $j=1$. Since $S_d$ is $2$-transitive, there is $\tau\in\Stab_{G_n}(\bar x_2)$ whose local permutation at $\bar x_2$ sends $(\sigma(x_1),\sigma(x_1'))$ to $(x_2,x_2')$. Then $\tau\sigma$ sends $(x_1,x_1')$ to $(x_2,x_2')$.

\emph{$j\geq2$.} Then $\bar x_i\neq\bar x_i'$ and $\dist_T(\bar x_i,\bar x_i')=j-1$ for $i=1,2$. By arboreal double transitivity of $G_{n-1}$ there is $\sigma\in G_n$ whose image in $G_{n-1}$ sends $\bar x_1\mapsto\bar x_2$ and $\bar x_1'\mapsto\bar x_2'$. Replacing $x_1,x_1'$ by $\sigma(x_1),\sigma(x_1')$ we may assume $\bar x_1=\bar x_2=:y$ and $\bar x_1'=\bar x_2'=:y'$ with $y\neq y'$. By $(\mathrm A_n)$ the group $H_n$ contains, for each $\pi\in A_d$, the element with local permutation $\pi$ at $y$ and trivial local permutation at every other node of $L_{n-1}$, and similarly at $y'$. Since $A_d$ is transitive on the $d\geq3$ children of a node, we can choose independent elements at $y$ and $y'$ moving $x_1\mapsto x_2$ and $x_1'\mapsto x_2'$.
\end{proof}

\begin{proposition}\label{prop:imagecontainsH}
Let $n\geq2$, let $G$ be fractal with $G_{n-1}=\Aut(T_{n-1})$, suppose $(\mathrm A_n)$ holds, and suppose there are $\sigma\in H_n$ and
$a,b\in X$ with $\sgn_{n-1}(\sigma,a)=1$ and $\sgn_{n-1}(\sigma,b)=-1$. Then $\mathcal V_{n,n}\subseteq V_n$.
Moreover:
\begin{enumerate}
\item if $H_n$ contains an element acting as an odd permutation of $L_n$, then $V_n=\bF_2^{L_{n-1}}$,
  $H_n=\cS_n$, and $G_n=\Aut(T_n)$;
\item otherwise $V_n=\mathcal V_{n,n}$, $[\cS_n:H_n]=2$, and $[\Aut(T_n):G_n]=2$.
\end{enumerate}
\end{proposition}
\begin{proof}
Lemma~\ref{lem:doubleoddgenerators} gives $\mathbf e_x+\mathbf e_{x'}\in V_n$ for all distinct $x,x'$, and these
span $\mathcal V_{n,n}$ by Lemma~\ref{lem:pairs_span}. In part (1), Lemma~\ref{lem:parity} gives $\theta\in H_n$
with $\chi_n(\theta)$ of odd weight, and $\mathcal V_{n,n}$ together with $\chi_n(\theta)$ spans $\bF_2^{L_{n-1}}$.
In part (2), Lemma~\ref{lem:parity} gives $V_n\subseteq\mathcal V_{n,n}$. In both cases
Equation~\eqref{eqn:H_from_V} determines $H_n$, and since $G_n\to G_{n-1}$ is onto with kernel $H_n$,
\[|G_n|=|G_{n-1}|\,|H_n|,\qquad |\Aut(T_n)|=|\Aut(T_{n-1})|\,|\cS_n|,\]
so $[\Aut(T_n):G_n]=[\cS_n:H_n]$.
\end{proof}

\begin{lemma}[Passing rigid $3$-cycles up a level]\label{lem:rigid_up}
Let $G\leq\Aut(T)$, let $n\geq2$, and suppose $(\mathrm R_{n-1})$ (Definition~\ref{def:rtc}) and $(\mathrm A_n)$ hold. Then $(\mathrm R_n)$ holds.
\end{lemma}
\begin{proof}
Let $w\in T_n$ with $1\leq|w|\leq n-1$.

\emph{Case $|w|=n-1$.} By $(\mathrm A_n)$, $H_n$ contains $A_d^{L_{n-1}}$, in particular the $3$-cycle at $w$ with trivial local permutation at every other node of $L_{n-1}$. It is supported in the subtree of $w$ and has order $3$.

\emph{Case $1\leq|w|\leq n-2$.} By $(\mathrm R_{n-1})$ there is $\tilde\tau\in G_{n-1}$ of odd order $r$, supported in the subtree of $w$, acting as a $3$-cycle on the children of $w$. Let $\tau'\in G_n$ be a lift and let $2^k$ be the largest power of $2$ dividing $\mathrm{ord}(\tau')$. Choose $s$ with $s\equiv1\pmod r$ and $s\equiv0\pmod{2^k}$. Then $\tau:=\tau'^{\,s}$ is a lift of $\tilde\tau$ of odd order. Let $Z\subseteq L_{n-1}$ be the set of nodes that are not descendants of $w$. Each $z\in Z$ is fixed by $\tilde\tau$, hence by $\tau$, and the local permutation $\rho_z\in S_d$ of $\tau$ at $z$ is the image of $\tau$ under the homomorphism $\Stab_{G_n}(z)\to S_d$ given by the action on the children of $z$. So $\rho_z$ has odd order, hence all its cycles have odd length, hence $\rho_z$ is even. Let $h\in\cS_n$ be the element with $p_z(h)=\rho_z$ for $z\in Z$ and $p_z(h)=1$ for $z\in L_{n-1}\setminus Z$. Then $h\in A_d^{L_{n-1}}\subseteq H_n$ by $(\mathrm A_n)$, and $h^{-1}\tau\in G_n$ still lifts $\tilde\tau$ and has trivial local permutation at every $z\in Z$. Since $\tilde\tau$ fixes every node of $T_{n-1}$ that is not a proper descendant of $w$, the element $h^{-1}\tau$ fixes every node of $T_n$ that is not a proper descendant of $w$; it is supported in the subtree of $w$ and acts as a $3$-cycle on the children of $w$. Finally replace $h^{-1}\tau$ by a power, chosen as above, that has odd order and still lifts $\tilde\tau$; powers stay supported in the subtree of $w$.
\end{proof}

\subsection{The condition $(\mathrm A_n)$ is automatic}\label{sec:automatic}

In this subsection we show that $(\mathrm A_n)$, and with it $(\mathrm R_n)$ and arboreal double transitivity, follow from fractality, $G_1=S_d$, and the existence of a single element of $H_2$ whose sign vector is not constant. The proof is an induction on $n$ whose inductive step has two parts: the sign vectors $V_n$ are first shown to contain $\mathcal{V}_{2,n}$ (using the lifting lemma), and then Lemma~\ref{lem:separating_gives_A} shows that this forces $A_d^{L_{n-1}}\subseteq H_n$.

We say that $V_n$ \emph{isolates points of $L_{n-1}$} if for every pair of distinct $z,w\in L_{n-1}$ there is $\mathbf v\in V_n$ with $\mathbf v_z=1$ and $\mathbf v_w=0$. Equivalently, for every $z\neq w$ there is $h\in H_n$ whose local permutation at $z$ is odd and whose local permutation at $w$ is even.

\begin{remark}\label{rem:separating}
If $\mathcal V_{2,n}\subseteq V_n$ then $V_n$ isolates points. Indeed, let $z\neq w$ in $L_{n-1}$. Since $d\geq3$, we can choose a sibling $z''\neq z$ of $z$ with $z''\neq w$. Then $\mathbf e_z+\mathbf e_{z''}\in\mathcal V_{2,n}$ has $z$-coordinate $1$ and $w$-coordinate $0$.
\end{remark}

\begin{lemma}\label{lem:separating_gives_A}
Let $d\geq3$, let $G\leq\Aut(T)$ be fractal with $G_1=S_d$, and let $n\geq2$. If $V_n$ isolates points of $L_{n-1}$, then $(\mathrm A_n)$ holds, i.e.\ $A_d^{L_{n-1}}\subseteq H_n$.
\end{lemma}

\begin{proof}
\emph{Step 1: Notation and setup.} Put $L:=L_{n-1}$ and
\[K:=H_n\cap A_d^{L}=\ker\big(\chi_n|_{H_n}\big),\]
the set of elements of $H_n$ all of whose local permutations are even. Since $\chi_n|_{H_n}$ is a homomorphism to the abelian group $\bF_2^{L}$, $K$ is a normal subgroup of $H_n$ and $H_n/K\cong V_n$ is abelian; in particular $[H_n,H_n]\subseteq K$. Since $p_z$ is a homomorphism on $\cS_n$ and $H_n\subseteq\cS_n$, commutators in $H_n$ are computed coordinatewise: $p_z([\sigma,\tau])=[p_z(\sigma),p_z(\tau)]$, where $[x,y]=xyx^{-1}y^{-1}$. We say $\sigma\in\cS_n$ is \emph{supported at $z$} if $p_w(\sigma)=1$ for all $w\in L$ with $w\neq z$. For $z\in L$ let
\[N_z:=\{\beta\in A_d:\ \text{some element of $K$ is supported at $z$ and has $p_z=\beta$}\}.\]
Because $K$ is a subgroup and elements supported at $z$ multiply coordinatewise, $N_z$ is a subgroup of $A_d$.

\emph{Step 2: $p_z(K)=A_d$ for every $z\in L$.} Fix $z\in L$ and let $\gamma\in\Stab_{G_n}(z)$. By Remark~\ref{rem:fractal_basics}, the local permutation $\pi_{\gamma,z}$ ranges over all of $G_1=S_d$ as $\gamma$ ranges over $\Stab_{G_n}(z)$. For $\theta\in H_n$, Lemma~\ref{lem:coord_conj} (with $\gamma(z)=z$) gives
\[p_z(\gamma\theta\gamma^{-1})=\pi_{\gamma,z}\,p_z(\theta)\,\pi_{\gamma,z}^{-1},\]
and $\gamma\theta\gamma^{-1}\in H_n$ because $H_n\trianglelefteq G_n$. Hence $p_z(H_n)$ is a normal subgroup of $S_d$. Since $V_n$ isolates points (and $|L|\geq2$), there is $\theta\in H_n$ whose local permutation at $z$ is odd, so $p_z(H_n)\not\subseteq A_d$. The normal subgroups of $S_d$ are $1,A_d,S_d$ for $d\neq4$, and $1,V,A_4,S_4$ for $d=4$ (where $V$ is the Klein four-group); the only one not contained in $A_d$ is $S_d$. So $p_z(H_n)=S_d$. Since $p_z:H_n\to S_d$ is a surjective homomorphism, it maps $[H_n,H_n]$ onto $[S_d,S_d]=A_d$. As $[H_n,H_n]\subseteq K\subseteq H_n$, we get $p_z(K)=A_d$.

\emph{Step 3: $N_z\trianglelefteq A_d$.} Let $\beta\in N_z$, with $\zeta\in K$ supported at $z$ and $p_z(\zeta)=\beta$, and let $x\in A_d$. By Step~2 there is $\kappa\in K$ with $p_z(\kappa)=x$. Then $\kappa\zeta\kappa^{-1}\in K$, and its coordinates are $p_w(\kappa\zeta\kappa^{-1})=p_w(\kappa)\,p_w(\zeta)\,p_w(\kappa)^{-1}=1$ for $w\neq z$ and $p_z(\kappa\zeta\kappa^{-1})=x\beta x^{-1}$. So $\kappa\zeta\kappa^{-1}$ is supported at $z$ and $x\beta x^{-1}\in N_z$.

\emph{Step 4: $N_z\neq1$ for every $z\in L$.} Fix $z$ and list the other nodes of $L$ as $w_1,\dots,w_m$ ($m=|L|-1$). The strategy is to start from an element of $K$ that is nontrivial at $z$ and kill its coordinates at $w_1,w_2,\dots$ one at a time with commutators, keeping the coordinate at $z$ nontrivial and not disturbing the coordinates already killed. The latter is automatic: if $p_w(\sigma)=1$ then $p_w([\tau,\sigma])=[p_w(\tau),1]=1$ for any $\tau$. By Step~2 there is $\kappa_0\in K$ with $p_z(\kappa_0)\neq1$; when $d=4$ we choose $\kappa_0$ with $p_z(\kappa_0)\notin V$, which is possible since $p_z(K)=A_4$.

\emph{Case $d=3$.} Here $A_3=C_3$, and an odd element of $S_3$ inverts every element of $A_3$ under conjugation, while an even element commutes with every element of $A_3$. For $i=1,\dots,m$ choose $\theta_i\in H_n$ with $\chi_n(\theta_i)_z=1$ and $\chi_n(\theta_i)_{w_i}=0$, which is possible by the isolation hypothesis, and put $\kappa_i:=[\theta_i,\kappa_{i-1}]\in K$. We claim that $p_{w_j}(\kappa_i)=1$ for all $j\leq i$ and $p_z(\kappa_i)=p_z(\kappa_{0})$. Indeed, $p_{w_i}(\kappa_i)=[p_{w_i}(\theta_i),p_{w_i}(\kappa_{i-1})]=1$ since $p_{w_i}(\theta_i)$ is even and hence commutes with $p_{w_i}(\kappa_{i-1})\in A_3$; the coordinates $w_j$ with $j<i$ stay trivial as noted above; and at $z$, writing $c:=p_z(\kappa_{i-1})\in A_3$, we get $p_z(\kappa_i)=p_z(\theta_i)\,c\,p_z(\theta_i)^{-1}c^{-1}=c^{-1}c^{-1}=c^{-2}=c$ since $p_z(\theta_i)$ is odd and $c^3=1$. So $\kappa_m$ is supported at $z$ with $p_z(\kappa_m)=p_z(\kappa_0)\neq1$, and $N_z\neq1$.

\emph{Case $d=4$.} Let $V\trianglelefteq A_4$ be the Klein four-group and $q:A_4\to A_4/V\cong C_3$ the quotient map. Recall that $S_4/V\cong S_3$ acts on $A_4/V$ by conjugation, with odd elements inverting and even elements fixing every element of $A_4/V$. Choose $\theta_i\in H_n$ as in the case $d=3$ and again put $\kappa_i:=[\theta_i,\kappa_{i-1}]$. Instead of $p_{w_j}(\kappa_i)=1$ we now prove, by induction on $i$, the following two statements:
\begin{itemize}
\item[(a)] $p_{w_j}(\kappa_i)\in V$ for all $j\leq i$;
\item[(b)] $q(p_z(\kappa_i))=q(p_z(\kappa_0))\neq1$, where $q$ is the quotient map $A_4\to A_4/V$.
\end{itemize}
For (a): $p_{w_i}(\kappa_i)=[p_{w_i}(\theta_i),p_{w_i}(\kappa_{i-1})]$ lies in $V$, because $p_{w_i}(\theta_i)$ is even and the commutator of two elements of $A_4$ lies in $[A_4,A_4]=V$; and if $p_{w_j}(\kappa_{i-1})\in V$ then $p_{w_j}(\kappa_i)=[p_{w_j}(\theta_i),p_{w_j}(\kappa_{i-1})]\in V$ because $V$ is normal in $S_4$. For (b): since $p_z(\theta_i)$ is odd, $q\big([p_z(\theta_i),c]\big)=q(c)^{-1}q(c)^{-1}=q(c)$ for $c=p_z(\kappa_{i-1})$, because $q(c)^3=1$. Now consider $\zeta:=\kappa_m^{\,2}\in K$. For $j\leq m$ the coordinate $p_{w_j}(\kappa_m)$ lies in $V$, which has exponent $2$, so $p_{w_j}(\zeta)=p_{w_j}(\kappa_m)^2=1$. So $\zeta$ is supported at $z$. Finally $\beta:=p_z(\kappa_m)\in A_4$ has $q(\beta)\neq1$, so $\beta\notin V$ is a $3$-cycle, and $p_z(\zeta)=\beta^2$ is again a $3$-cycle, in particular nontrivial. So $N_z\neq1$.

\emph{Case $d\geq5$.} We first show that for $z\neq w$ in $L$, every $\beta\in A_d$ is the $z$-coordinate of some element of $K$ with trivial $w$-coordinate:
\begin{equation}\label{eqn:graph_claim}
\{\beta\in A_d:\ \exists \kappa\in K,\ p_z(\kappa)=\beta,\ p_w(\kappa)=1\}=A_d.\tag{$\ast$}
\end{equation}
Let $P:=\{(p_z(\kappa),p_w(\kappa)):\kappa\in K\}\leq A_d\times A_d$ and $\Lambda:=\{\beta\in A_d:(\beta,1)\in P\}$, so $(\ast)$ says that $\Lambda=A_d$. By Step~2 both projections of $P$ onto $A_d$ are surjective. Now $\Lambda\times\{1\}$ is the kernel of the second projection, so it is normal in $P$, and therefore $\Lambda$, its image under the (onto) first projection, is normal in $A_d$. Since $A_d$ is simple, $\Lambda=1$ or $\Lambda=A_d$.

Suppose for contradiction that $\Lambda=1$. Then the second projection $P\to A_d$ is an isomorphism, and $\alpha:=(\text{first projection})\circ(\text{second projection})^{-1}$ is a surjective endomorphism of the finite group $A_d$, hence $\alpha\in\Aut(A_d)$ and $P=\{(\alpha(b),b):b\in A_d\}$. Let $\theta\in H_n$ and write $s:=p_z(\theta)$, $s':=p_w(\theta)$. For $\kappa\in K$ with $p_w(\kappa)=b$ we have $p_z(\kappa)=\alpha(b)$, and $\theta\kappa\theta^{-1}\in K$ has coordinates $s\alpha(b)s^{-1}$ and $s'bs'^{-1}$, so that $s\alpha(b)s^{-1}=\alpha(s'bs'^{-1})$ for every $b\in A_d$. Writing $c_x$ for conjugation by $x$, this says $c_s=\alpha\,c_{s'}\,\alpha^{-1}$ as automorphisms of $A_d$. Now $\mathrm{Out}(A_d)=\Aut(A_d)/\mathrm{Inn}(A_d)$ is abelian, being $C_2$ for $d\neq6$ and $C_2\times C_2$ for $d=6$, so $c_s$ and $c_{s'}$ have the same image in $\mathrm{Out}(A_d)$. But $c_x$ is inner if and only if $x\in A_d$, because the centralizer of $A_d$ in $S_d$ is trivial, so $c_x=c_\beta$ with $\beta\in A_d$ forces $x=\beta$. So $s$ and $s'$ have the same parity. This holds for every $\theta\in H_n$, i.e.\ $\chi_n(\theta)_z=\chi_n(\theta)_w$ for all $\theta\in H_n$, which contradicts the fact that $V_n$ isolates points. This proves $(\ast)$.

Now we isolate $z$. As above, list the other nodes of $L$ as $w_1,\dots,w_m$ and let $\zeta_0:=\kappa_0\in K$, with $g_0:=p_z(\zeta_0)\neq1$. Inductively, for $i=1,\dots,m$, suppose we have $\zeta_{i-1}\in K$ with $p_{w_j}(\zeta_{i-1})=1$ for $j<i$ and $g_{i-1}:=p_z(\zeta_{i-1})\neq1$. Since $A_d$ ($d\geq5$) has trivial center, there is $b_i\in A_d$ with $[g_{i-1},b_i]\neq1$. By~\eqref{eqn:graph_claim} (applied to the pair $z,w_i$) there is $\kappa'_i\in K$ with $p_z(\kappa'_i)=b_i$ and $p_{w_i}(\kappa'_i)=1$. Put $\zeta_i:=[\zeta_{i-1},\kappa'_i]\in K$. Then $p_{w_i}(\zeta_i)=[p_{w_i}(\zeta_{i-1}),1]=1$, for $j<i$ we have $p_{w_j}(\zeta_i)=[1,p_{w_j}(\kappa'_i)]=1$, and $g_i:=p_z(\zeta_i)=[g_{i-1},b_i]\neq1$. After $m$ steps, $\zeta_m\in K$ is supported at $z$ and $p_z(\zeta_m)=g_m\neq1$, so $N_z\neq1$.

\emph{Step 5: conclusion.} Fix $z\in L$. By Steps~3 and~4, $N_z$ is a nontrivial normal subgroup of $A_d$. If $d=3$, $|A_3|=3$, so $N_z=A_3$. If $d\geq5$, $A_d$ is simple, so $N_z=A_d$. If $d=4$, the normal subgroups of $A_4$ are $1,V,A_4$, and by Step~4 (case $d=4$) $N_z$ contains a $3$-cycle, which is not in $V$, so $N_z=A_4$. Thus for every $z\in L$ and every $\beta\in A_d$ the element of $\cS_n$ with $z$-coordinate $\beta$ and all other coordinates trivial lies in $K\subseteq H_n$. These elements generate $A_d^{L}$, so $A_d^{L}\subseteq H_n$, which is $(\mathrm A_n)$.
\end{proof}

\begin{proposition}\label{prop:automatic}
Let $d\geq3$, let $G\leq\Aut(T)$ be fractal with $G_1=S_d$, and suppose there is $\sigma\in H_2$ with $\chi_2(\sigma)$ non-constant \textup{(equivalently, $\sgn_1(\sigma,a)\neq\sgn_1(\sigma,b)$ for some $a,b\in X$)}. Then for every $n\geq2$:
\begin{enumerate}
\item $\mathcal V_{2,n}\subseteq V_n$;
\item $(\mathrm A_n)$ holds, i.e.\ $A_d^{L_{n-1}}\subseteq H_n$;
\item $(\mathrm R_n)$ holds;
\item $G_n$ is arboreally doubly transitive.
\end{enumerate}
\end{proposition}
\begin{proof}
We induct on $n$. First consider $n=2$. The space $V_2\subseteq\bF_2^{X}$ is invariant under the permutation action of $G_1=S_d$ on the coordinates, and it contains a non-constant vector. Let $\mathbf v\in V_2$ be non-constant, so some coordinate $i$ has $\mathbf v_i=1$ and some $j$ has $\mathbf v_j=0$. Applying the transposition $(i\,j)\in S_d$ gives $\mathbf v'\in V_2$ with $\mathbf v+\mathbf v'=\mathbf e_i+\mathbf e_j$, and applying $S_d$ shows that $V_2$ contains all $\mathbf e_x+\mathbf e_{x'}$, hence $\mathcal V_{2,2}\subseteq V_2$. This is part (1) for $n=2$. By Remark~\ref{rem:separating} and Lemma~\ref{lem:separating_gives_A}, $(\mathrm A_2)$ holds. Lemma~\ref{lem:rigid_up} with $n=2$ (where $(\mathrm R_1)$ is empty) and $(\mathrm A_2)$ give $(\mathrm R_2)$. Finally $G_1=S_d$ is arboreally doubly transitive (it is $2$-transitive), so (4) follows from Lemma~\ref{lem:Gn_adt}.

Now let $n\geq3$. Assume parts (1)--(4) for $n-1$. By part (1) for $n-1$, $\mathbf e_y+\mathbf e_{y'}\in V_{n-1}$ for every pair of siblings $y,y'\in L_{n-2}$. By $(\mathrm R_{n-1})$ there is a rigid $3$-cycle in $G_{n-1}$ at a node $w\in L_{n-2}$ (here $|w|=n-2\geq1$), and $G_{n-1}$ is arboreally doubly transitive by part (4) for $n-1$. So Lemma~\ref{lem:lifting_double_odds} applies with $m=1$ and gives siblings $z,z'\in L_{n-1}$ with $\mathbf e_{z}+\mathbf e_{z'}\in V_n$. Since $G_{n-1}$ is arboreally doubly transitive by part (4) for $n-1$, it is transitive on ordered pairs of siblings in $L_{n-1}$, and $V_n$ is invariant under $G_{n-1}$, so $\mathbf e_x+\mathbf e_{x'}\in V_n$ for all siblings $x,x'\in L_{n-1}$. These vectors span $\mathcal V_{2,n}$ by Lemma~\ref{lem:pairs_span}. This is part (1) for $n$. Remark~\ref{rem:separating} and Lemma~\ref{lem:separating_gives_A} give part (2) for $n$. Lemma~\ref{lem:rigid_up} (using $(\mathrm R_{n-1})$ and $(\mathrm A_n)$) gives part (3), and Lemma~\ref{lem:Gn_adt} (using part (4) for $n-1$ and $(\mathrm A_n)$) gives part (4).
\end{proof}

\subsection{Proof of the main theorem}\label{sec:main_theorem}

In this subsection we prove Theorem~\ref{thm:main_group}, which is stated in the introduction, together with the following refinement, which identifies the set $V_n$ of parity vectors of $H_n$. It is used in \S\ref{sec:arboreal_parity}.

\begin{theorem}\label{thm:main_group_V}
Under the hypotheses of Theorem~\ref{thm:main_group} with $\ell<\infty$, we have $V_n=\mathcal V_{\ell,n}$ for all $n\geq\ell$. Equivalently, since $A_d^{L_{n-1}}\subseteq H_n$, an element $\sigma$ of $\Aut(T_n)$ fixing $T_{n-1}$ lies in $H_n$ if and only if $\sgn_\ell(\sigma,w)=1$ for every node $w$ of level $n-\ell$.
\end{theorem}

\begin{proof}[Proof of Theorems~\ref{thm:main_group} and~\ref{thm:main_group_V}]
Since $\ell\geq2$, hypothesis (2) for $n=2$ is the hypothesis of Proposition~\ref{prop:automatic}, so $(\mathrm A_n)$, $(\mathrm R_n)$ and arboreal double transitivity of $G_n$ hold for all $n\geq2$.

\emph{Levels $n<\ell$.} We induct on $n$; $G_1=\Aut(T_1)$ by hypothesis~(1). If $2\leq n<\ell$ and $G_{n-1}=\Aut(T_{n-1})$,
then $(\mathrm A_n)$ and hypotheses (2) and (3) give the hypotheses of Proposition~\ref{prop:imagecontainsH} and the odd-element case, so
$G_n=\Aut(T_n)$.

\emph{Level $n=\ell$.} Now $G_{\ell-1}=\Aut(T_{\ell-1})$, and hypothesis~(3) excludes the odd case of
Proposition~\ref{prop:imagecontainsH}, so $V_\ell=\mathcal V_{\ell,\ell}$.

\emph{Levels $n>\ell$.} Suppose $V_{n-1}=\mathcal V_{\ell,n-1}$; by Lemma~\ref{lem:pairs_span} it contains
$\mathbf e_y+\mathbf e_{y'}$ for $y\neq y'\in L_{n-2}$ with $\dist_T(y,y')=\ell-1$. Since $n\geq3$,
$1\leq\ell-1\leq n-2$, and $(\mathrm R_{n-1})$ gives a rigid $3$-cycle in $G_{n-1}$ at a node of $L_{n-\ell}$ (note $1\leq n-\ell\leq n-2$),
Lemma~\ref{lem:lifting_double_odds} with $m=\ell-1$ gives $z,z'\in L_{n-1}$ with $\dist_T(z,z')=\ell-1$ and
$\mathbf e_{z}+\mathbf e_{z'}\in V_n$. As $G_{n-1}$ is arboreally doubly transitive,
Lemma~\ref{lem:shrinking_tree_distance} (with $m=\ell-1\leq n-1$) gives
$\mathbf e_x+\mathbf e_{x'}\in V_n$ whenever $\dist_T(x,x')\leq\ell-1$. By Lemma~\ref{lem:pairs_span},
$\mathcal V_{\ell,n}\subseteq V_n$, and Lemma~\ref{lem:unionofhyperplanes} gives equality.

\emph{Orders.} Since $\dim\mathcal V_{\ell,n}=d^{n-1}-d^{n-\ell}$, Equation~\eqref{eqn:H_from_V} gives
$|H_n|=(d!/2)^{d^{n-1}}2^{d^{n-1}-d^{n-\ell}}$. Finally, $[\Aut(T_n):G_n]=\prod_{k\leq n}[\cS_k:H_k]$, which is
$1$ for $k<\ell$ and $2^{d^{k-\ell}}$ for $k\geq\ell$. Hence $[\Aut(T_n):G_n]=\prod_{k=\ell}^{n}2^{d^{k-\ell}}=2^{1+d+\cdots+d^{n-\ell}}$ for $n\geq\ell$.
\end{proof}

\begin{corollary}\label{cor:hdim}
Let $G\leq\Aut(T)$ be as in Theorem~\ref{thm:main_group} with $\ell<\infty$. Then the Hausdorff dimension of $G$ in $\Aut(T)$ is
\[\operatorname{hdim}_{\Aut(T)}(G)=\liminf_{n\to\infty}\frac{\log|G_n|}{\log|\Aut(T_n)|}=1-\frac{\log2}{d^{\ell-1}\log(d!)}.\]
\end{corollary}
\begin{proof}
We have $|\Aut(T_n)|=(d!)^{(d^n-1)/(d-1)}$ and, by Theorem~\ref{thm:main_group}, $[\Aut(T_n):G_n]=2^{(d^{n-\ell+1}-1)/(d-1)}$ for $n\geq\ell$. Hence
\[\frac{\log|G_n|}{\log|\Aut(T_n)|}=1-\frac{(d^{n-\ell+1}-1)\log2}{(d^n-1)\log(d!)}\longrightarrow1-\frac{\log2}{d^{\ell-1}\log(d!)}.\qedhere\]
\end{proof}
The same formula holds for any closed subgroup of $\Aut(T)$ containing $G$ with index at most $2$, in particular for $\Garith$ when $\Ggeom=G$. For the definition of Hausdorff dimension in this setting see \cite{BS97}.

\section{Parity-matching groups}\label{sec:parity_groups}

Theorems~\ref{thm:main_group} and~\ref{thm:main_group_V} determine the order of $G_n$ and the kernel $H_n$ of each level, but not the group as a subgroup of $\Aut(T)$. In this section we define explicit closed subgroups of $\Aut(T)$ by \emph{parity matching}: conditions relating the signs of the action on the descendants of each node at several depths. These groups are defined using the labeling of $T$. Choosing a different labeling conjugates all of them by an element of $\Aut(T)$ (Remark~\ref{rem:labeling}). The definitions and the lemma below are purely group-theoretic; \S\ref{sec:arboreal_parity} shows that these groups are the geometric and arithmetic monodromy groups when $\Ggeom$ satisfies the hypotheses of Theorem~\ref{thm:main_group} with $\ell<\infty$. Throughout, $d\geq3$ and $\ell\geq2$.

\begin{definition}\label{def:MI}
Let $d\geq3$ and $\ell\geq2$, and let $I\subseteq\{1,\dots,\ell\}$ be a set of levels with $\ell\in I$. For $\sigma\in\Aut(T)$ and a node $y$ define
\[\xi^{I}_\sigma(y):=\prod_{i\in I}\sgn_i(\sigma,y)\in\{\pm1\}.\]
For $n\geq\ell$ let
\[M^{I}_{\ell,n}:=\{\sigma\in\Aut(T_n): \xi^{I}_\sigma(y)=\xi^{I}_\sigma(\varnothing)\text{ for all nodes $y$ with }|y|\leq n-\ell\},\]
\[B^{I}_{\ell,n}:=\{\sigma\in M^{I}_{\ell,n}:\xi^{I}_\sigma(\varnothing)=1\}.\]
These conditions only involve levels $\leq n$. Let $M^{I}_{\ell,\infty}$ and $B^{I}_{\ell,\infty}$ be the subsets of $\Aut(T)$ defined by the same conditions for all nodes $y$. Lemma~\ref{lem:MI}(4) shows that these are the inverse limits of the finite groups $M^{I}_{\ell,n}$ and $B^{I}_{\ell,n}$.
\end{definition}

By Equation~\eqref{eqn:sign_mult_property},
\begin{equation}\label{eqn:Pc_mult}
\xi^{I}_{\sigma\tau}(y)=\xi^{I}_\sigma(\tau y)\,\xi^{I}_\tau(y).
\end{equation}

\begin{lemma}\label{lem:MI}
Let $d\geq3$ and $\ell\geq2$, and let $I\subseteq\{1,\dots,\ell\}$ with $\ell\in I$. Write $B_n=B^{I}_{\ell,n}$ and $M_n=M^{I}_{\ell,n}$ for $\ell\leq n\leq\infty$, where $n$ is finite in parts (2) and (3).
\begin{enumerate}
\item $M_n$ and $B_n$ are subgroups of $\Aut(T_n)$, and $\psi:\sigma\mapsto \xi^{I}_\sigma(\varnothing)$ is a homomorphism $M_n\to\{\pm1\}$ with kernel $B_n$. The same holds for $n=\infty$. Also $M_\ell=\Aut(T_\ell)$.
\item For $n>\ell$ the restriction maps $M_n\to M_{n-1}$ and $B_n\to B_{n-1}$ are surjective, with kernel $\{\theta\in\cS_n:\Sigma_\ell\chi_n(\theta)=0\}$ in both cases. The map $\psi$ is onto $\{\pm1\}$ for every $n\geq\ell$.
\item $[\Aut(T_n):M_n]=2^{d+d^2+\cdots+d^{n-\ell}}$ and $[\Aut(T_n):B_n]=2^{1+d+\cdots+d^{n-\ell}}$ (the first index is $1$ for $n=\ell$).
\item $B_\infty=\varprojlim B_n$ and $M_\infty=\varprojlim M_n$ (with the restriction maps as transition maps); they are closed subgroups of $\Aut(T)$ with $[M_\infty:B_\infty]=2$, they surject onto $M_n$, $B_n$ respectively, and they act transitively on every level of $T$.
\end{enumerate}
\end{lemma}

\begin{proof}
Write $\xi=\xi^{I}$.

\emph{Part (1).} Let $\sigma,\tau\in M_n$ and $|y|\leq n-\ell$. By Equation~\eqref{eqn:Pc_mult} and the definition of $M_n$, $\xi_{\sigma\tau}(y)=\xi_\sigma(\tau y)\xi_\tau(y)=\xi_\sigma(\varnothing)\xi_\tau(\varnothing)=\xi_{\sigma\tau}(\varnothing)$. So $M_n$ is closed under products and $\psi$ is multiplicative. The same equation with $\tau=\sigma^{-1}$ shows that $M_n$ is closed under inverses. The case $n=\infty$ is the same. For $n=\ell$ there is no condition so $M_\ell = \Aut(T_\ell)$.

\emph{Part (2).} Let $n>\ell$ and let $\theta\in\cS_n$. For $|y|\leq n-\ell$ and $1\leq i\leq\ell-1$ the nodes of $L_i(y)$ lie in $T_{n-1}$, so $\sgn_i(\theta,y)=1$; also $\sgn_\ell(\theta,y)=1$ unless $|y|=n-\ell$, in which case $\sgn_\ell(\theta,y)=(-1)^{(\Sigma_\ell\chi_n(\theta))_y}$ by Equation~\eqref{eqn:sigma_chi} applied to $\cS_n$. In particular $\xi_\theta(\varnothing)=1$. Hence $\theta\in M_n$ if and only if $\Sigma_\ell\chi_n(\theta)=0$, and then $\theta\in B_n$ as well. This identifies the kernels.

For surjectivity let $\bar\sigma\in M_{n-1}$, let $\sigma\in\Aut(T_n)$ be any lift, and put $\varepsilon:=\xi_{\bar\sigma}(\varnothing)$. Since $\bar\sigma\in M_{n-1}$, $\xi_\sigma(\varnothing)=\varepsilon$ and $\xi_\sigma(y)=\varepsilon$ for nodes $y$ with $|y|<n-\ell$. We correct $\sigma$ by an element $\theta\in\cS_n$ so that $\xi_{\sigma\theta}(y)=\varepsilon$. Note that for $\theta\in\cS_n$ and $|y|=n-\ell$ we have $\theta y=y$ and
\begin{gather*}
\sgn_\ell(\sigma\theta,y)=\sgn_\ell(\sigma,\theta y)\sgn_\ell(\theta,y)=\sgn_\ell(\sigma,y)\sgn_\ell(\theta,y),\\
\sgn_i(\sigma\theta,y)=\sgn_i(\sigma,y)\quad\text{for } i<\ell.
\end{gather*}
Since $\theta\in \cS_n$ fixes $T_{n-1}$, it does not change $\xi_\sigma(y)$ for $|y|< n-\ell$.
Choose $\theta\in\cS_n$ to be a product of transpositions, one descended from each $y$ with $|y|=n-\ell$ at which $\xi_\sigma(y)\neq\varepsilon$, where the transposition swaps two children of some node of $L_{n-1}$ descended from $y$. Then $\sgn_\ell(\theta,y)=-1$ exactly at those $y$. Hence $\sigma\theta\in M_n$ lifts $\bar\sigma$. The same argument works for $B_n$: if $\bar\sigma\in B_n$, then $\varepsilon=1$, so $\sigma\theta\in B_n$.

Finally, $\psi$ is onto for $n=\ell$: a transposition $\sigma$ of two siblings of $L_\ell$ has $\sgn_\ell(\sigma,\varnothing)=-1$ and $\sgn_i(\sigma,\varnothing)=1$ for $i<\ell$, so $\psi(\sigma)=-1$. Since $\psi$ depends only on the action on $T_\ell$, and the restriction maps are onto, $\psi$ is onto for all $n$.

\emph{Part (3).} Since $\chi_n:\cS_n\to\bF_2^{L_{n-1}}$ is onto and $\Sigma_\ell:\bF_2^{L_{n-1}}\to\bF_2^{L_{n-\ell}}$ is onto, the kernel $K_n:=\{\theta\in\cS_n:\Sigma_\ell\chi_n(\theta)=0\}$ has index $2^{d^{n-\ell}}$ in $\cS_n$. As $|\Aut(T_n)|=|\Aut(T_{n-1})||\cS_n|$ and, by part (2), $|M_n|=|M_{n-1}||K_n|$, we get $[\Aut(T_n):M_n]=[\Aut(T_{n-1}):M_{n-1}]\,2^{d^{n-\ell}}$ for $n>\ell$, and the base case $n=\ell$ gives index $1$. By parts (1) and (2), $[M_n:B_n]=2$.

\emph{Part (4).} We first show that the groups of Definition~\ref{def:MI} defined by conditions at all nodes are the inverse limits. For $\sigma\in\Aut(T)$ let $\sigma_n$ be its image in $\Aut(T_n)$. The sign $\sgn_i(\sigma,y)$ with $i\leq\ell$ depends only on the action of $\sigma$ on the subtree of depth $i$ rooted at $y$, which lies in $T_n$ when $|y|\leq n-\ell$; hence $\xi_{\sigma_n}(y)=\xi_\sigma(y)$ for all $|y|\leq n-\ell$. If $\sigma\in M_\infty$ it follows that $\sigma_n\in M_n$ for every $n\geq\ell$. Conversely, if $\sigma_n\in M_n$ for every $n\geq\ell$ and $y$ is any node, take $n\geq|y|+\ell$: then $\xi_\sigma(y)=\xi_{\sigma_n}(y)=\xi_{\sigma_n}(\varnothing)=\xi_\sigma(\varnothing)$, so $\sigma\in M_\infty$. Thus $M_\infty=\{\sigma\in\Aut(T):\sigma_n\in M_n\ \forall n\geq\ell\}=\varprojlim M_n$, using $\Aut(T)=\varprojlim\Aut(T_n)$. The same argument with $\xi_\sigma(\varnothing)=1$ gives $B_\infty=\varprojlim B_n$. These are closed since each $M_n$, $B_n$ is finite. The transition maps are surjective by part (2), so $M_\infty$ and $B_\infty$ surject onto each $M_n$, $B_n$; the index is $2$ by parts (1) and (2). 

Finally, we prove transitivity. Since $B_\infty\subseteq M_\infty$ and $B_\infty\to B_n$ is onto for $n\geq\ell$, it suffices to show that $B_n$ is transitive on $L_n$ for every $n\geq\ell$. This also gives transitivity on $L_m$ for $m<\ell$, since every node of $L_m$ is the level-$m$ ancestor of a node of $L_\ell$. For $n=\ell$, the map $B_\ell\to\Aut(T_{\ell-1})$ is onto by the same correction as in part (2), so $B_\ell$ is transitive on $L_{\ell-1}$. Note that $A_d^{L_{\ell-1}}\subseteq B_\ell$ (its elements fix $T_{\ell-1}$ and are even at every node of $L_{\ell-1}$, so $\xi^{I}(\varnothing)=1$), and $A_d^{L_{\ell-1}}$ acts transitively on the children of each node of $L_{\ell-1}$ since $d\geq3$. So $B_\ell$ is transitive on $L_\ell$. For $n>\ell$, the map $B_n\to B_{n-1}$ is onto, and its kernel contains $A_d^{L_{n-1}}$, which acts transitively on the children of each node of $L_{n-1}$. So transitivity on $L_{n-1}$ gives transitivity on $L_n$.
\end{proof}

\begin{lemma}\label{lem:sgn_basis}
Let $m\geq1$. The homomorphisms $\sgn_i(\cdot,\varnothing)\colon\Aut(T_m)\to\{\pm1\}$, $1\leq i\leq m$, form a basis of the $\bF_2$-vector space of homomorphisms $\Aut(T_m)\to\{\pm1\}$. In particular, every such homomorphism is $\xi^{J}_{\,\cdot}(\varnothing)=\prod_{i\in J}\sgn_i(\cdot,\varnothing)$ for a unique $J\subseteq\{1,\dots,m\}$.
\end{lemma}
\begin{proof}
Write $\Aut(T_m)=S_d\wr_{L_{m-1}}\Aut(T_{m-1})$. Since $\Aut(T_{m-1})$ is transitive on $L_{m-1}$, the abelianization of this wreath product is $S_d^{\mathrm{ab}}\times\Aut(T_{m-1})^{\mathrm{ab}}$, and induction gives $\Aut(T_m)^{\mathrm{ab}}\cong\bF_2^{m}$. So the homomorphisms $\Aut(T_m)\to\{\pm1\}$ form an $\bF_2$-vector space of dimension $m$. The homomorphisms $\sgn_i(\cdot,\varnothing)$, $1\leq i\leq m$, are independent. Indeed, let $\tau_i\in\Aut(T_m)$ swap two children of one node of $L_{i-1}$ and fix everything else. Then $\sgn_j(\tau_i,\varnothing)=1$ for $j<i$ and $\sgn_i(\tau_i,\varnothing)=-1$. So they form a basis.
\end{proof}

\begin{remark}[Same indices, different groups]\label{rem:E_Q_not_conjugate}
By Lemma~\ref{lem:MI}(2),(3), the groups $B^{I}_{\ell,\infty}$ for different sets $I$ have the same index in $\Aut(T_n)$ and the same kernel $\ker(B_n\to B_{n-1})$ for every $n$. Nevertheless, \emph{$B^{I}_{\ell,\infty}$ and $B^{I'}_{\ell,\infty}$ are not conjugate in $\Aut(T)$ for $I\neq I'$.} Indeed, if $g\in\Aut(T)$ conjugated one to the other, then its restriction to $T_\ell$ would conjugate the restrictions, which by Lemma~\ref{lem:MI}(2),(4) are $\ker\prod_{i\in I}\sgn_i(\cdot,\varnothing)$ and $\ker\prod_{i\in I'}\sgn_i(\cdot,\varnothing)$. These are kernels of homomorphisms $\Aut(T_\ell)\to\{\pm1\}$, hence normal subgroups, so they would be equal. Then the two homomorphisms would be equal, and $I=I'$ by Lemma~\ref{lem:sgn_basis}.

For $\ell=2$ these groups can be described explicitly. Write $S(\sigma,y)=\prod_{a\in X}\sgn_1(\sigma,ya)$.
The sign of the permutation of $L_2(y)$ is the product of the signs of the local permutations at the children of $y$ and the $d$-th power of the sign of the induced permutation of the children. So $\sgn_2(\sigma,y)=\sgn_1(\sigma,y)^d\,S(\sigma,y)$, as in the proof of \cite[Lemma~2.1.3(2)]{BEK21}. That is, $\sgn_2(\sigma,y)=\sgn_1(\sigma,y)S(\sigma,y)$ if $d$ is odd, and $\sgn_2(\sigma,y)=S(\sigma,y)$ if $d$ is even. The product $\sgn_1 \cdot S$ is the wreath sign of \cite[Def.~2.1.1]{BEK21} for every $d$, and it agrees with $\sgn_2$ exactly when $d$ is odd.
Hence the two groups $B^{\{2\}}_{2,\infty}$ and $B^{\{1,2\}}_{2,\infty}$ are
\[\Gamma_{\sgn_1}:=\{\sigma:S(\sigma,y)=\sgn_1(\sigma,y)\ \forall y\}\quad\text{and}\quad \Gamma_1:=\{\sigma:S(\sigma,y)=1\ \forall y\},\]
with $(B^{\{2\}}_{2,\infty},B^{\{1,2\}}_{2,\infty})=(\Gamma_{\sgn_1},\Gamma_1)$ if $d$ is odd and $(\Gamma_1,\Gamma_{\sgn_1})$ if $d$ is even. Since signs are multiplicative, $\Gamma_{\sgn_1}$ is also the set of $\sigma$ whose wreath sign $\sgn_1(\sigma,y)S(\sigma,y)$ is $1$ for every $y$.

In particular $\Gamma_{\sgn_1}$ and $\Gamma_1$ are not conjugate in $\Aut(T)$. For $d$ odd, $\Gamma_{\sgn_1}$ and $\Gamma_1$ are the geometric monodromy groups of dynamical Belyi maps (Theorem~\ref{thm:belyi}) and of polynomials with colliding critical points and $\ell=2$ (Theorem~\ref{thm:parity}), respectively. For $d$ even, $\Gamma_{\sgn_1}$ is the geometric monodromy group of Belyi maps.
\end{remark}

A self-similar, level-transitive group $G\leq\Aut(T)$ is \emph{regular branch over} a subgroup $K\leq G$ of finite index if $K^{\times d}:=\{\sigma\in\Stab(X):\sigma|_a\in K\ \forall a\in X\}$ is contained in $K$ with finite index (see \cite{BGS03} for this and the general notion of branch groups). Here $\Stab(X)\leq\Aut(T)$ denotes the subgroup of elements that fix every element of $X$, that is, with trivial root permutation. The groups $B^{I}_{\ell,\infty}$ have this structure.

\begin{proposition}\label{prop:branch}
For every $d\geq3$, $\ell\geq2$ and $I\subseteq\{1,\dots,\ell\}$ with $\ell\in I$, the group $B=B^{I}_{\ell,\infty}$ is regular branch over
\[K:=\{\sigma\in B:\ \sgn_m(\sigma,\varnothing)=1\text{ for }1\leq m\leq\ell-1\}.\]
Any closed self-similar subgroup of $\Aut(T)$ containing $B$ with finite index is also regular branch over $K$.
\end{proposition}

\begin{proof}
We first show $[B:K]<\infty$. Each $\sgn_m(\cdot,\varnothing)$ is a homomorphism on $\Aut(T)$, so $K$ is the intersection of $B$ with the kernels of $\ell-1$ homomorphisms to $\{\pm1\}$, and $[B:K]\leq2^{\ell-1}$.

For $\sigma\in\Stab(X)$, $a\in X$, $m\geq1$ and any node $y$ we have $\sigma(ay)=a\,\sigma|_a(y)$, hence
\begin{equation}\label{eqn:sgn_sections}
\sgn_m(\sigma,\varnothing)=\prod_{a\in X}\sgn_{m-1}(\sigma|_a,\varnothing),\qquad\sgn_m(\sigma,ay)=\sgn_m(\sigma|_a,y),
\end{equation}
(with $\sgn_0=1$), and therefore $\xi^{I}_\sigma(ay)=\xi^{I}_{\sigma|_a}(y)$.

Next we show $K^{\times d}\subseteq K$. $K^{\times d}$ is generated by the elements $\rho$ with $\rho|_a=k\in K$ for one letter $a$ and trivial sections at the other letters. By~\eqref{eqn:sgn_sections}, $\sgn_m(\rho,\varnothing)=\sgn_{m-1}(k,\varnothing)=1$ for $1\leq m\leq\ell$, so $\xi^{I}_\rho(\varnothing)=1$. For nodes $ay$, $\xi^{I}_\rho(ay)=\xi^{I}_k(y)=1$ as $k\in B$. For nodes $cy$ with $c\in X$, $c\neq a$, we have $\xi^{I}_\rho(cy)=1$ since $\rho|_c = 1$. So $\rho\in B$, and $\rho\in K$ since $\sgn_m(\rho,\varnothing)=1$ for $m\leq\ell-1$.

Finally we show $[K:K^{\times d}]<\infty$. If $\sigma\in K\cap\Stab(X)$ then $\xi^{I}_{\sigma|_a}(y)=\xi^{I}_\sigma(ay)=1$ for all $y$, so $\sigma|_a\in B$. Thus $K^{\times d}\subseteq K\cap\Stab(X)\subseteq B^{\times d}$, and
\[[K:K^{\times d}]\leq[K:K\cap\Stab(X)]\,[B^{\times d}:K^{\times d}]\leq d!\,[B:K]^d\leq d!\,2^{(\ell-1)d}.\]
$B$ is self-similar by the formula for $\xi_\sigma(ay)$ and level transitive by Lemma~\ref{lem:MI}(4). If $B\leq G$ has finite index then $[G:K]<\infty$, and the arguments above are unchanged.
\end{proof}

We now prove Theorem~\ref{thm:intro_classification} which shows that the groups $B^{I}_{\ell,\infty}$ are the only groups that satisfy the hypotheses of Theorem~\ref{thm:main_group} with $\ell<\infty$.

\begin{proof}[Proof of Theorem~\ref{thm:intro_classification}]
By Theorem~\ref{thm:main_group}, $G_{\ell-1}=\Aut(T_{\ell-1})$ and $[\Aut(T_\ell):G_\ell]=2$. Hence $G_\ell$ is the kernel of a nontrivial homomorphism $\Aut(T_\ell)\to\{\pm1\}$. By Lemma~\ref{lem:sgn_basis}, this homomorphism is $\xi^{J}_{\,\cdot}(\varnothing)=\prod_{i\in J}\sgn_i(\cdot,\varnothing)$ for a unique nonempty $J\subseteq\{1,\dots,\ell\}$.

Suppose $\ell\notin J$. Then $\xi^{J}_{\,\cdot}(\varnothing)$ depends only on the action on $T_{\ell-1}$, so it is a nontrivial homomorphism on $\Aut(T_{\ell-1})$. The image of $G_\ell=\ker\xi^{J}_{\,\cdot}(\varnothing)$ in $\Aut(T_{\ell-1})$ lies in the kernel of this homomorphism, which is a proper subgroup, contradicting $G_{\ell-1}=\Aut(T_{\ell-1})$. So $\ell\in J$. Put $I:=J$, so that $G_\ell=B^{I}_{\ell,\ell}$ and $\xi^{I}_g(\varnothing)=1$ for every $g\in G$.

Now let $g\in G$ and let $y$ be a node. Since $G$ is self-similar, $g|_y\in G$, and
\[\xi^{I}_g(y)=\xi^{I}_{g|_y}(\varnothing)=1.\]
So for $n\geq\ell$ the image $g_n$ of $g$ in $\Aut(T_n)$ satisfies $\xi^{I}_{g_n}(y)=1$ for all $|y|\leq n-\ell$, that is, $G_n\subseteq B^{I}_{\ell,n}$. By Theorem~\ref{thm:main_group} and Lemma~\ref{lem:MI}(3), both groups have index $2^{1+d+\cdots+d^{n-\ell}}$ in $\Aut(T_n)$. So $G_n=B^{I}_{\ell,n}$ for every $n\geq\ell$, and the closure of $G$, which is $\varprojlim G_n$, is $B^{I}_{\ell,\infty}$ by Lemma~\ref{lem:MI}(4).

For uniqueness, if the closure of $G$ is also $B^{I'}_{\ell,\infty}$, then $\ker\xi^{I}_{\,\cdot}(\varnothing)=G_\ell=\ker\xi^{I'}_{\,\cdot}(\varnothing)$ on $\Aut(T_\ell)$, so the two homomorphisms agree and $I=I'$ by independence. If $G$ is closed, then $G=B^{I}_{\ell,\infty}$ is regular branch by Proposition~\ref{prop:branch}.
\end{proof}

\section{Geometric and arithmetic iterated monodromy groups}\label{sec:img}

The previous sections are purely group theoretic. In this section we connect them to arithmetic dynamics: we label the tree of preimages of $t$, show that $\Garith$ and $\Ggeom$ are fractal, and show that they are parity-matching groups when $\Ggeom$ satisfies the hypotheses of Theorem~\ref{thm:main_group} with $\ell<\infty$. Only separability of $f$ is assumed in \S\ref{sec:arboreal_groups}--\S\ref{sec:arboreal_parity}, and in \S\ref{ssec:arboreal} we also assume that $\operatorname{char}k\neq2$. We assume that $f$ is tamely ramified only in \S\ref{sec:inertia} and in the examples of \S\ref{sec:examples}.

\subsection{Arboreal groups and constant fields}\label{sec:arboreal_groups}

Let $k$ be a field, $f\in k(x)$ of degree $d\geq3$, and $t$ transcendental over $k$. Let $K_n:=k\bigl(f^{-n}(t)\bigr)$ be the field generated by the roots of $f^n(x)=t$, let $K_\infty:=\bigcup_{n\geq0}K_n$, and let
\[k_n:=K_n\cap\bar k,\qquad k_\infty:=K_\infty\cap\bar k\]
be the fields of constants. We assume that each $K_n/k(t)$ is separable. This holds if $\operatorname{char}k=0$. If $\operatorname{char}k=p>0$ it holds if and only if $f\notin k(x^{p})$: the numerator of $f^n(x)-t$ is irreducible over $k(t)$ since it is linear in $t$, so it is separable if and only if $(f^n)'\neq0$, and $(f^n)'=\prod_{j<n}f'\circ f^j$ is nonzero if and only if $f'\neq0$.

\emph{The tree of preimages.} Let $T_f$ be the rooted tree whose nodes at level $m$ are the roots in $K_\infty$ of $f^m(x)=t$, with the roots of $f(x)=\alpha$ as the children of $\alpha$. Since $f$ has coefficients in $k$, $\Garith$ acts on $T_f$ by tree automorphisms. To view $\Garith$ as a subgroup of $\Aut(T)$ we need a labeling of $T_f$ (\S\ref{sec:fractalgroups}), that is, an isomorphism $T\to T_f$, $w\mapsto\alpha_w$. We construct a labeling for which $\Garith$ and $\Ggeom$ are self-similar, together with maps $\iota_w$ that define the sections in \S\ref{sec:sections}.

For a node $\alpha$ of $T_f$, let $K_\infty^{(\alpha)}:=k(\alpha)\big(f^{-j}(\alpha):j\geq0\big)$ be the field generated by $\alpha$ and its descendants. We label $T_f$ using isomorphisms from $K_\infty$ to these fields, and we require the isomorphisms to fix $k_\infty$.

Choose a bijection $c\mapsto\alpha_c$ from $X$ to the children of the root, and let $c\in X$. Since $\alpha_c$ is transcendental over $k_\infty$, there is a $k_\infty$-isomorphism $k_\infty(t)\to k_\infty(\alpha_c)$ with $t\mapsto\alpha_c$. Since $f$ has coefficients in $k$, it sends the numerator of $f^n(x)-t$ to the numerator of $f^n(x)-\alpha_c$ for every $n$, so it extends to an isomorphism from $K_\infty$, the field generated over $k_\infty(t)$ by the roots of the former, onto the field generated over $k_\infty(\alpha_c)$ by the roots of the latter. Fix such an extension $\iota_c$. It commutes with $f$, so it carries $T_f$ onto the subtree rooted at $\alpha_c$, and since $K_\infty$ is generated over $k$ by the nodes of $T_f$, its image is $K_\infty^{(\alpha_c)}$. Thus
\[\iota_c:K_\infty\to K_\infty^{(\alpha_c)},\qquad\iota_c(t)=\alpha_c,\qquad\iota_c|_{k_\infty}=\mathrm{id},\]
and in particular $k_\infty\subseteq K_\infty^{(\alpha_c)}$. For longer words define $\alpha_w$ and $\iota_w$ by induction on $|w|$: put $\alpha_\varnothing=t$ and $\iota_\varnothing=\mathrm{id}$, and for $w=cw'$ with $c\in X$ put
\[\alpha_{cw'}:=\iota_c(\alpha_{w'}),\qquad\iota_{cw'}:=\iota_c\circ\iota_{w'}.\]
Then $\iota_w$ is an isomorphism $K_\infty\to K_\infty^{(\alpha_w)}$ that sends $t$ to $\alpha_w$ and fixes $k_\infty$, and by induction on $|w|$ the children of $\alpha_w$ are the $\alpha_{wa}$, $a\in X$. So $w\mapsto\alpha_w$ is a labeling. We identify $T_f$ with $T$ through it and write $K_\infty^{(w)}:=K_\infty^{(\alpha_w)}$. The maps $\iota_c$ are not canonical. We fix one choice and call the resulting labeling the labeling of \S\ref{sec:arboreal_groups}; Remark~\ref{rem:two_labelings} compares it with other ways of choosing a labeling.

\emph{The groups.} The Galois action on the preimages of $t$, together with the labeling, gives the arboreal Galois representation $\Gal(k(t)^{\rm sep}/k(t))\to\Aut(T)$ of $f$. Its image is
\[\Garith:=\Gal(K_\infty/k(t)),\]
the arboreal Galois group of the pair $(f,t)$ over $k(t)$, which we also call the profinite iterated monodromy group of $f$ over $k$. The geometric profinite iterated monodromy group of $f$ is
\[\Ggeom:=\Gal(K_\infty\bar k/\bar k(t)),\]
which is isomorphic to the subgroup of $\Garith$ fixing $K_\infty\cap\bar k$. If $k$ is algebraically closed then $\Garith=\Ggeom$, and for $k=\mathbb C$ this is the closure in $\Aut(T)$ of Nekrashevych's iterated monodromy group \cite{Nek05}.

\emph{Constant fields.} Put $\Gamma:=\Gal(k_\infty/k)$, and let $\operatorname{const}\colon\Garith\to\Gamma$ be restriction to $k_\infty$. Since $K_\infty/k(t)$ is Galois, $k_\infty/k$ is a (possibly infinite) Galois extension, and likewise each $k_n/k$. We have $\ker\operatorname{const}=\Ggeom$ once we regard $\Ggeom$ as a subgroup of $\Garith$, as we now explain. First, $K_n\cap\bar k(t)=k_n(t)$. Indeed, $k_n$ is algebraically closed in $K_n$ and $K_n/k_n(t)$ is separable, so $K_n/k_n$ is regular and hence linearly disjoint from $\bar k$ over $k_n$ \cite[\S2.6]{FJ08}. It follows that $K_n$ and $\bar k(t)=k_n(t)\bar k$ are linearly disjoint over $k_n(t)$, so $K_n\cap\bar k(t)=k_n(t)$. Every element of $K_\infty\cap\bar k(t)$ lies in some $K_n$, so $K_\infty\cap\bar k(t)=k_\infty(t)$.

Because $K_\infty/k(t)$ is Galois, restriction to $K_\infty$ is an isomorphism
\[\Gal(K_\infty\bar k/\bar k(t))\ \xrightarrow{\ \sim\ }\ \Gal(K_\infty/k_\infty(t))=\ker(\operatorname{const}).\]
It is compatible with the actions on $T$, since the nodes of $T$ lie in $K_\infty$. So $\Ggeom$ acts on $T$ as the subgroup $\ker(\operatorname{const})$ of $\Garith$, which is what we mean when we regard $\Ggeom$ as a subgroup of $\Garith$. For $n\geq0$, $\Ggeom_n$ denotes the image of $\Ggeom$ in $\Aut(T_n)$. It is the image of $\ker(\operatorname{const})$ under $\Garith\to\Garith_n$, so
\[\Ggeom_n=\Gal(K_n/K_n\cap k_\infty(t))=\Gal(K_n/k_n(t))=\ker\bigl(\Garith_n\to\Gal(k_n/k)\bigr).\]
Equivalently, $\Gal(K_n\bar k/\bar k(t))\to\Ggeom_n$ is an isomorphism.

\emph{Topology.} Both $\Garith$ and $\Ggeom$ are closed subgroups of $\Aut(T)$. Indeed, $\Garith=\Gal(K_\infty/k(t))$ is profinite and acts continuously and faithfully on $T$, since $K_\infty$ is generated over $k(t)$ by the nodes of $T$, so its image is compact and hence closed. Then $\Ggeom=\ker(\operatorname{const})$ is closed in $\Garith$. In particular, $\Garith$ and $\Ggeom$ are the inverse limits of their images $\Garith_n$ and $\Ggeom_n$ in $\Aut(T_n)$.

\subsection{Sections and constants}\label{sec:sections}

With the labeling of \S\ref{sec:arboreal_groups}, for $\sigma\in\Garith$ and $w\in T$ put
\[\sigma|_w:=\iota_{\sigma(w)}^{-1}\,\sigma\,\iota_w.\]
Since $\sigma$ maps $K_\infty^{(w)}$ onto $K_\infty^{(\sigma(w))}$ and $\sigma(\alpha_w)=\alpha_{\sigma(w)}$, this is a $k$-automorphism of $K_\infty$ fixing $t$, that is, an element of $\Garith$. Its action on $T$ is the section of $\sigma$ at $w$ of \S\ref{sec:fractalgroups}, because $\sigma(\alpha_{wu})=\sigma(\iota_w(\alpha_u))=\iota_{\sigma(w)}\big(\sigma|_w(\alpha_u)\big)=\alpha_{\sigma(w)\,\sigma|_w(u)}$. This construction is due to Adams and Hyde \cite[\S3.3]{AH25}, and it is also used in \cite[Thm.~7]{Adams25} and \cite[\S5.1]{FR26}. If $\sigma(w)=w$, then $\sigma$ preserves $K_\infty^{(w)}$ and $\sigma|_w=\iota_w^{-1}\sigma\iota_w$.

\begin{lemma}\label{lem:sections_constants}
For all $\sigma\in\Garith$ and $w\in T$ we have $\operatorname{const}(\sigma|_w)=\operatorname{const}(\sigma)$.
\end{lemma}
\begin{proof}
The maps $\iota_w$ and $\iota_{\sigma(w)}$ fix $k_\infty$, and $\sigma$ maps $k_\infty$ to itself. So $\sigma|_w=\iota_{\sigma(w)}^{-1}\sigma\iota_w$ agrees with $\sigma$ on $k_\infty$.
\end{proof}

Compare the proof of \cite[Prop.~3.2]{FA26}, which shows that the sections of an element at any two vertices agree on the constant field.

The results of \S\ref{sec:sign_conditions}--\S\ref{sec:parity_groups} are about fractal subgroups of $\Aut(T)$, so we need to know that $\Garith$ and $\Ggeom$ are fractal. This is shown in \cite[\S3.3]{AH25} and \cite[Prop.~3.1]{FA26}. We include a proof to show how it depends on the labeling.

\begin{proposition}\label{prop:fractal}
With the labeling of \S\ref{sec:arboreal_groups}, $\Garith$ and $\Ggeom$ are fractal subgroups of $\Aut(T)$.
\end{proposition}
\begin{proof}
We saw above that $\sigma|_w\in\Garith$ for all $\sigma\in\Garith$ and $w\in T$. If $\sigma\in\Ggeom$, that is, $\operatorname{const}(\sigma)=1$, then $\operatorname{const}(\sigma|_w)=1$ by Lemma~\ref{lem:sections_constants}, so $\sigma|_w\in\Ggeom$. Hence both groups are self-similar.

The numerator of $f(x)-t$ is irreducible over $\bar k(t)$, so $\Ggeom$ is transitive on $L_1$, and so is $\Garith$.

It remains to show that $\phi_w$ is onto for both groups and every $w\in T$. Let $\tau\in\Garith$. Then $\iota_w\tau\iota_w^{-1}$ is an automorphism of $K_\infty^{(w)}$ that fixes $k(\alpha_w)$. Since $K_\infty$ and $K_\infty^{(w)}$ are Galois over $k(\alpha_w)$, it extends to some $\sigma\in\Gal(K_\infty/k(\alpha_w))$. As $t=f^{|w|}(\alpha_w)\in k(\alpha_w)$, we have $\sigma\in\Garith$, and by construction $\sigma(w)=w$ and $\sigma|_w=\tau$. If $\tau\in\Ggeom$, then $\sigma\in\Ggeom$ by Lemma~\ref{lem:sections_constants}.
\end{proof}

\begin{remark}[Two ways to choose a labeling]\label{rem:two_labelings}
Self-similarity is a property of a subgroup of $\Aut(T)$ and depends on the labeling: relabeling replaces $G$ by a conjugate in $\Aut(T)$ (Remark~\ref{rem:labeling}), and a conjugate of a self-similar group need not be self-similar. So to describe an arboreal Galois group as an explicit subgroup of $\Aut(T)$, one has to choose the labeling well. There are two approaches in the literature.

\emph{Labelings from field isomorphisms.} This is our approach, as in \cite{AH25}. One chooses a field isomorphism $\iota_c$ for each child of the root, and compositions of the $\iota_c$ label the whole tree. The group is then self-similar by construction, so a parity condition that holds at the root for every element of the group holds at every node (see the proof of Theorem~\ref{thm:comparison}). The $\iota_c$ must be compatible with the constants: here they fix $k_\infty$, in \cite[\S3.3]{AH25} they are isomorphisms over the separable closure of the base field, and they are the ``paths'' of \cite[\S3.2]{FA26}. If the $\iota_c$ were arbitrary $k$-isomorphisms, then $\Garith$ would still be self-similar but $\Ggeom$ might not be: for $\sigma\in\Ggeom$ and $a\in X$ with $\sigma(a)=b$, the section $\sigma|_a$ acts on $k_\infty$ as $(\iota_b|_{k_\infty})^{-1}\circ\iota_a|_{k_\infty}$, which can be nontrivial.

\emph{Relabeling.} Benedetto et al.\ start with an arbitrary labeling and correct it level by level. In the proof of \cite[Thm.~1.2]{BDNSWW24}, labels are transposed until a sign function is trivial at every node. In \cite{BGJT-periodic,BGJT-preperiodic}, the labels are chosen so that certain expressions in the preimages equal prescribed roots of unity at every node (see for example \cite[Lemma~3.2]{BGJT-periodic}). This approach does not use self-similarity, so it applies to the preimages of any $x_0\in k$ for which they form a complete $d$-ary tree. Our approach is not available for such $x_0$ in general, because it needs $t$ and its preimages $\alpha_c$ to be transcendental over $k$, so that there are isomorphisms taking $t$ to $\alpha_c$.
\end{remark}

\subsection{Arboreal groups are parity-matching groups}\label{sec:arboreal_parity}

\begin{theorem}\label{thm:comparison}
Let $\ell\in\{2,3,\dots\}\cup\{\infty\}$ and assume that $\Ggeom$ satisfies hypotheses (1)--(3) of Theorem~\ref{thm:main_group} with this $\ell$. Then $\Garith_n=\Ggeom_n=\Aut(T_n)$ for $n<\ell$ and $[k_\infty:k]\leq2$, and exactly one of the following holds.
\begin{enumerate}
\item $k_\infty=k$. Then $\Garith=\Ggeom$.
\item $\ell<\infty$ and $[k_\infty:k]=2$, and then $k_\infty=k_\ell$. Moreover $\Garith_\ell=\Aut(T_\ell)$ and
  $\Harith_n=\Hgeom_n$ for all $n>\ell$. Consequently $[\Garith_n:\Ggeom_n]=2$ for
  $n\geq\ell$ and $[\Aut(T_n):\Garith_n]=2^{d+d^2+\cdots+d^{n-\ell}}$ (which is $1$ for $n=\ell$).
\end{enumerate}
In particular $[\Garith:\Ggeom]=[k_\infty:k]\leq2$, and if $\ell<\infty$ this index is $2$ if and only if
$\Harith_\ell\not\subseteq A_{d^\ell}$.

If $\ell<\infty$, then with the labeling of \S\ref{sec:arboreal_groups} there is a unique set $I\subseteq\{1,\dots,\ell\}$ with $\ell\in I$ such that $\Ggeom=B^{I}_{\ell,\infty}$. Moreover, $\Garith=B^{I}_{\ell,\infty}$ in case (1) and $\Garith=M^{I}_{\ell,\infty}$ in case (2). For any other labeling, $\Ggeom$ is conjugate in $\Aut(T)$ to $B^{I}_{\ell,\infty}$.
\end{theorem}

\begin{proof}
The groups $\Ggeom$ and $\Garith$ are fractal by Proposition~\ref{prop:fractal}. Recall from \S\ref{sec:arboreal_groups} that $[\Garith_n:\Ggeom_n]=[k_n:k]$ for every $n$, and that $\Garith=\Ggeom$ if and only if $k_\infty=k$. For $n<\ell$ we have $\Aut(T_n)=\Ggeom_n\subseteq\Garith_n$, so $\Garith_n=\Aut(T_n)$. If $\ell=\infty$, then $\Ggeom=\Aut(T)$ (it is closed and surjects onto every $\Aut(T_n)$), so $\Garith=\Ggeom$ and there is nothing more to prove. Let $\ell<\infty$. Since $\Garith_{\ell-1}=\Ggeom_{\ell-1}$ and $\Hgeom_\ell\subseteq\Harith_\ell$, and $\Hgeom_\ell$ has index $2$ in $\cS_\ell=S_d^{L_{\ell-1}}$ (Theorem~\ref{thm:main_group_V} with $n=\ell$), either $\Harith_\ell=\Hgeom_\ell$ or $\Harith_\ell=\cS_\ell$.

\emph{Case 1: $\Harith_\ell=\Hgeom_\ell$.} Since $\Ggeom_n\subseteq\Garith_n$, we have $\Hgeom_n\subseteq\Harith_n$ for all $n$, so hypotheses (1)--(3) pass from $\Ggeom$ to $\Garith$. For the last condition of (3), $\Harith_\ell=\Hgeom_\ell\subseteq A_{d^\ell}$. Hence Theorem~\ref{thm:main_group} applies to $\Garith$ with the same $d$ and $\ell$, and it gives $|\Garith_n|=|\Ggeom_n|$ for every $n$. Since $\Ggeom_n\subseteq\Garith_n$, we get $\Garith_n=\Ggeom_n$ for all $n$, and as both groups are closed, $\Garith=\Ggeom$ and $k_\infty=k$.

\emph{Case 2: $\Harith_\ell=\cS_\ell$, so $\Harith_\ell\not\subseteq A_{d^\ell}$.} Then $\Garith_\ell=\Aut(T_\ell)$ and $[\Garith_\ell:\Ggeom_\ell]=2$. We show that $\Harith_n=\Hgeom_n$ for $n>\ell$. Let $\theta\in\Harith_n$, let $w\in L_{n-\ell}$, and let $\theta'\in\Garith$ restrict to $\theta$ on $T_n$. Then $\theta'$ fixes $T_{n-1}\supseteq T_\ell$, so it acts trivially on $K_\ell\supseteq k_\ell$, and $\theta'(w)=w$. By Lemma~\ref{lem:sections_constants}, $\theta'|_w$ also acts trivially on $k_\ell$, so its restriction to $T_\ell$, which is $\theta|_w$, lies in $\Gal(K_\ell/k_\ell(t))=\Ggeom_\ell$. Since $\theta|_w$ is trivial on $T_{\ell-1}$,
\[\theta|_w\in\Ggeom_\ell\cap\cS_\ell=\Hgeom_\ell\subseteq A_{d^\ell}.\]
Hence $\sgn_\ell(\theta,w)=1$ for all $w\in L_{n-\ell}$, that is, $\chi_n(\theta)\in\mathcal V_{\ell,n}=\Vgeom_n$ (Theorem~\ref{thm:main_group_V}). Choose $\theta_0\in\Hgeom_n$ with $\chi_n(\theta_0)=\chi_n(\theta)$. Then
\[\theta\theta_0^{-1}\in\Harith_n\cap\ker\chi_n\subseteq A_d^{L_{n-1}}\subseteq\Hgeom_n,\]
where the last inclusion is Proposition~\ref{prop:automatic} applied to $\Ggeom$. So $\theta\in\Hgeom_n$, and $\Harith_n=\Hgeom_n$ for $n>\ell$.

It follows inductively that $[\Garith_n:\Ggeom_n]=2$ for all $n\geq\ell$, and the index formula follows from Theorem~\ref{thm:main_group}, since $[\Aut(T_n):\Garith_n]=\tfrac12[\Aut(T_n):\Ggeom_n]$. Also $[k_n:k]=2$ for all $n\geq\ell$, so $k_n=k_\ell$ and $k_\infty=k_\ell$ has degree $2$ over $k$.

\emph{The parity group.} Since $\Ggeom$ is fractal and closed (\S\ref{sec:arboreal_groups}), Theorem~\ref{thm:intro_classification} gives a unique $I$ with $\Ggeom=B^{I}_{\ell,\infty}$ in the labeling of \S\ref{sec:arboreal_groups}. For any other labeling, $\Ggeom$ is replaced by a conjugate in $\Aut(T)$ (Remark~\ref{rem:labeling}). We claim that $\Garith\subseteq M^{I}_{\ell,\infty}$. Let $\sigma\in\Garith$ and $v\in T$. Then $\sigma|_v\in\Garith$ by Proposition~\ref{prop:fractal}, and $\operatorname{const}(\sigma|_v)=\operatorname{const}(\sigma)$ by Lemma~\ref{lem:sections_constants}, so $h:=\sigma|_v\,\sigma^{-1}\in\ker(\operatorname{const})=\Ggeom=B^{I}_{\ell,\infty}$. By Equation~\eqref{eqn:Pc_mult} and $\sigma^{-1}(\varnothing)=\varnothing$,
\[1=\xi^{I}_h(\varnothing)=\xi^{I}_{\sigma|_v}(\varnothing)\,\xi^{I}_{\sigma^{-1}}(\varnothing)=\xi^{I}_\sigma(v)\,\xi^{I}_\sigma(\varnothing).\]
So $\xi^{I}_\sigma(v)=\xi^{I}_\sigma(\varnothing)$ for every node $v$, that is, $\sigma\in M^{I}_{\ell,\infty}$. In Case 1, $\Garith=\Ggeom=B^{I}_{\ell,\infty}$. In Case 2, $B^{I}_{\ell,\infty}=\Ggeom\subsetneq\Garith\subseteq M^{I}_{\ell,\infty}$ and $[M^{I}_{\ell,\infty}:B^{I}_{\ell,\infty}]=2$ by Lemma~\ref{lem:MI}(4), so $\Garith=M^{I}_{\ell,\infty}$.
\end{proof}

\begin{remark}
In case (2) of Theorem~\ref{thm:comparison}, $\Garith$ satisfies hypotheses (1) and (2) of Theorem~\ref{thm:main_group} for $n\leq\ell$. It also satisfies hypothesis~(3) with $\ell+1$ in place of $\ell$. Indeed, $\Harith_\ell=\cS_\ell\not\subseteq A_{d^\ell}$, and $\Harith_{\ell+1}=\Hgeom_{\ell+1}\subseteq A_{d^{\ell+1}}$ because $\Vgeom_{\ell+1}=\mathcal V_{\ell,\ell+1}$ (Theorem~\ref{thm:main_group_V}) consists of vectors of even weight. However, hypothesis~(2) fails at $n=\ell+1$. Here $\Varith_{\ell+1}=\ker\Sigma_\ell$, so $\sgn_\ell(\theta,a)=1$ for all $\theta$ and all letters $a$. So Theorem~\ref{thm:main_group} does not apply to $\Garith$ directly, and its order is determined through Theorem~\ref{thm:comparison} instead.
\end{remark}

\begin{corollary}\label{cor:arboreal_branch}
Under the hypotheses of Theorem~\ref{thm:comparison} with $\ell<\infty$, and with the labeling of \S\ref{sec:arboreal_groups}, $\Ggeom$ and $\Garith$ are regular branch groups.
\end{corollary}
\begin{proof}
By Theorem~\ref{thm:comparison}, $\Ggeom=B^{I}_{\ell,\infty}$, so $\Ggeom$ is regular branch by Proposition~\ref{prop:branch}. Also by Theorem~\ref{thm:comparison}, $\Garith$ is $B^{I}_{\ell,\infty}$ or $M^{I}_{\ell,\infty}\supseteq B^{I}_{\ell,\infty}$ with index $2$, and it is self-similar by Proposition~\ref{prop:fractal}. So $\Garith$ is regular branch by the second statement of Proposition~\ref{prop:branch}.
\end{proof}

As Fari\~na-Asategui shows \cite[Thm.~2]{FA26}, if $\Ggeom$ is branch, then $k_\infty/k$ is finite and $k_\infty=k_D$, the field of constants of $K_D$, where $D$ is the depth of $\Ggeom$ as a group of finite type. Here $\Ggeom=B^{I}_{\ell,\infty}$ has depth $\ell$, because $\sigma\in B^{I}_{\ell,\infty}$ is decided by the restrictions of the sections $\sigma|_y$ to $T_\ell$, and no smaller depth is possible since $\Ggeom_{\ell-1}=\Aut(T_{\ell-1})$. This is the statement $k_\infty=k_\ell$ of Theorem~\ref{thm:comparison}.

\subsection{Discriminants and the constant field}\label{ssec:arboreal}

Throughout this subsection, $k$ is a field of characteristic $\neq2$, so that quadratic extensions are generated by square roots. Characteristic $2$ would require Artin--Schreier theory, which we do not treat. Let $f\in k(x)$ have degree $d\geq3$. Let $D_n\in k[t]$ be the discriminant, as a polynomial in $x$, of the numerator of $f^n(x)-t$. For $t$ transcendental this numerator has degree $d^n$ in $x$, and its leading coefficient $\lambda_n(t)\in k[t]$ is a constant if $f$ is a polynomial. We use the labeling $w\mapsto\alpha_w$ of \S\ref{sec:arboreal_groups}, so the roots of $f^m(x)=t$ are the $\alpha_u$ with $u\in X^m$. We order $X^m$ lexicographically using the order $1<\dots<d$ on $X$.

\begin{theorem}\label{thm:arboreal_MI}
Suppose $\Ggeom$ satisfies hypotheses (1)--(3) of Theorem~\ref{thm:main_group} with $\ell<\infty$, and let $I$ be the set of Theorem~\ref{thm:comparison} with $\Ggeom=B^{I}_{\ell,\infty}$. Then:
\begin{enumerate}
\item $I$ is the unique set $I'\subseteq\{1,\dots,\ell\}$ with $\ell\in I'$ such that
\begin{equation}\label{eqn:kummer_rel}
\prod_{i\in I'}D_i\in(\bar k(t)^\times)^2.
\end{equation}
Moreover, there is $\mu\in k^\times$, unique modulo $(k^\times)^2$, such that $\prod_{i\in I}D_i\in\mu\,(k(t)^\times)^2$.
\item Fix $\sqrt\mu\in\bar k$. Then $\sqrt\mu\in k_\infty$, and $\xi^{I}_\sigma(y)=\sigma(\sqrt\mu)/\sqrt\mu$ for every $\sigma\in\Garith$ and every node $y$.
\item $k_\infty=k(\sqrt\mu)$. Hence $\Garith=M^{I}_{\ell,\infty}$ if $\mu\notin(k^\times)^2$, and $\Garith=B^{I}_{\ell,\infty}$ if $\mu\in(k^\times)^2$.
\end{enumerate}
\end{theorem}

\begin{proof}
For $m\geq1$ put
\begin{equation}\label{eqn:delta}
\delta_m:=\lambda_m^{\,d^m-1}\prod_{\substack{u,u'\in X^m\\u<u'}}(\alpha_u-\alpha_{u'})\in K_m,\qquad\delta_m^2=D_m.
\end{equation}
Let $\sigma\in\Garith$. Then $\sigma$ fixes $\lambda_m$ and permutes the $\alpha_u$ for $u\in X^m$ with sign $\sgn_m(\sigma,\varnothing)$, so $\sigma(\delta_m)=\sgn_m(\sigma,\varnothing)\,\delta_m$. Hence for every $J\subseteq\{1,\dots,\ell\}$,
\begin{equation}\label{eqn:delta_action}
\sigma\Big(\prod_{i\in J}\delta_i\Big)=\xi^{J}_\sigma(\varnothing)\prod_{i\in J}\delta_i.
\end{equation}

\emph{Step 1: the relation~\eqref{eqn:kummer_rel}.} Let $\delta:=\prod_{i\in I}\delta_i\in K_\ell$. For $\sigma\in\Ggeom=B^{I}_{\ell,\infty}$ we have $\xi^{I}_\sigma(\varnothing)=1$, so $\sigma(\delta)=\delta$ by~\eqref{eqn:delta_action}. The fixed field of $\Ggeom=\Gal(K_\infty/k_\infty(t))$ is $k_\infty(t)$, so $\delta\in k_\infty(t)\subseteq\bar k(t)$ and $\prod_{i\in I}D_i=\delta^2$ is a square in $\bar k(t)$.

Now let $I'\neq I$ be another subset of $\{1,\dots,\ell\}$ containing $\ell$, and suppose that $\prod_{i\in I'}D_i$ is a square in $\bar k(t)$. Let $J:=I\triangle I'$, which is a nonempty subset of $\{1,\dots,\ell-1\}$. Then $D_J:=\prod_{i\in J}D_i$ is a square in $\bar k(t)$, so $\delta_J:=\prod_{i\in J}\delta_i$, which satisfies $\delta_J^2=D_J$, lies in $\bar k(t)$. It also lies in $K_{\ell-1}$, so $\delta_J\in K_\infty\cap\bar k(t)=k_\infty(t)$ (\S\ref{sec:arboreal_groups}), and hence $\delta_J$ is fixed by $\Ggeom$. By~\eqref{eqn:delta_action}, $\xi^{J}_\sigma(\varnothing)=1$ for all $\sigma\in\Ggeom$. But $\xi^{J}_\cdot(\varnothing)$ depends only on the action on $T_{\ell-1}$, and $\Ggeom_{\ell-1}=\Aut(T_{\ell-1})$ by Theorem~\ref{thm:main_group}. The homomorphisms $\sgn_i(\cdot,\varnothing)$, $1\leq i\leq\ell-1$, are independent on $\Aut(T_{\ell-1})$ by Lemma~\ref{lem:sgn_basis}, so $\xi^{J}_\cdot(\varnothing)$ is nontrivial on $\Aut(T_{\ell-1})$. This contradiction proves the uniqueness of $I$.

\emph{Step 2: descent to $k$.} Let $D:=\prod_{i\in I}D_i\in k(t)^\times$, so $D=\delta^2$ with $\delta\in K_\ell\cap k_\infty(t)$. Since $K_\ell\cap\bar k(t)=k_\ell(t)$ (\S\ref{sec:arboreal_groups}), $k(t)(\delta)$ is a subfield of $k_\ell(t)$ containing $k(t)$, and hence has the form $k'(t)$ with $k\subseteq k'\subseteq k_\ell$. This holds because $k_\ell/k$ is finite Galois, so the fields between $k(t)$ and $k_\ell(t)$ correspond to the subgroups of $\Gal(k_\ell(t)/k(t))=\Gal(k_\ell/k)$. Then $[k':k]=[k'(t):k(t)]\leq2$. If $k'=k$, then $D$ is a square in $k(t)$ and we put $\mu=1$. Otherwise $k'=k(\sqrt\mu)$ for some $\mu\in k^\times$, since $\operatorname{char}k\neq2$, and $\mu$ is not a square in $k(t)$. Then $k(t)(\delta)=k'(t)=k(t)(\sqrt\mu)$, so $D\in\mu\,(k(t)^\times)^2$ by Kummer theory. A constant is a square in $k(t)$ if and only if it is a square in $k$, so $\mu$ is unique modulo $(k^\times)^2$. This proves part~(1).

\emph{Step 3: the sign at every node.} Write $D=\mu\,g^2$ with $g\in k(t)^\times$. Then $\delta=\pm\sqrt\mu\,g$, so $\sqrt\mu\in K_\ell\cap\bar k\subseteq k_\infty$. Let $\sigma\in\Garith$. It fixes $g$, so applying $\sigma$ to $\delta=\pm\sqrt\mu\,g$ and using~\eqref{eqn:delta_action} with $J=I$ gives
\begin{equation}\label{eqn:xi_root}
\xi^{I}_\sigma(\varnothing)=\frac{\sigma(\sqrt\mu)}{\sqrt\mu}.
\end{equation}
By Theorem~\ref{thm:comparison}, $\Garith\subseteq M^{I}_{\ell,\infty}$, so $\xi^{I}_\sigma(y)=\xi^{I}_\sigma(\varnothing)$ for every node $y$. This proves part~(2).

\emph{Step 4: the constant field.} By Theorem~\ref{thm:comparison}, $\Garith$ is $B^{I}_{\ell,\infty}$ or $M^{I}_{\ell,\infty}$, and $\sigma\in M^{I}_{\ell,\infty}$ lies in $B^{I}_{\ell,\infty}$ if and only if $\xi^{I}_\sigma(\varnothing)=1$. By~\eqref{eqn:xi_root}, this holds for all $\sigma\in\Garith$ if and only if every $\sigma\in\Garith$ fixes $\sqrt\mu$, that is, if and only if $\sqrt\mu\in k$. Hence $\Garith=B^{I}_{\ell,\infty}$ if $\mu\in(k^\times)^2$ and $\Garith=M^{I}_{\ell,\infty}$ otherwise. Since $[\Garith:\Ggeom]=[k_\infty:k]$ and $\sqrt\mu\in k_\infty$, we get $k_\infty=k(\sqrt\mu)$.
\end{proof}

\subsection{Inertia generators}\label{sec:inertia}

In this subsection we describe $\Ggeom$ by inertia generators, together with the consequences for cycle types and local permutations that we use in \S\ref{sec:examples} to verify the hypotheses of Theorem~\ref{thm:main_group} for specific families of maps. The argument is that of Grothendieck and Pink, and versions of the statements appear in \cite[(1.7.13), (1.7.14)]{Pin13b} for $d=2$ and in \cite[Lemma~3.11]{AH25} (for postcritically finite $f$) and \cite[Prop.~5.1(i)]{FR26}. We give complete proofs in the generality we need: a tamely ramified rational function of any degree $d\geq3$ over any field, with possibly infinite postcritical set and the characteristic possibly positive (Lemma~\ref{lem:tame_gen}).

Throughout this subsection we assume that $f$ is tamely ramified, that is, $\operatorname{char}k$ does not divide the ramification index $e_f(x)$ of $f$ at any $x\in\mathbb P^1(\bar k)$. This holds if $\operatorname{char}k=0$ or $\operatorname{char}k>d$. For $\operatorname{char}k\leq d$ it holds, for example, for the polynomials of \S\ref{ssec:colliding} when $\operatorname{char}k\nmid2d$.

Write $\mathrm{Crit}(f)\subseteq\mathbb P^1(\bar k)$ for the set of ramification points of $f:\mathbb P^1\to\mathbb P^1$ (for a polynomial this includes $\infty$). The \emph{postcritical set} is
\[P_f:=\bigcup_{j\geq1}f^j(\mathrm{Crit}(f))\subseteq\mathbb P^1(\bar k).\]
The critical values of $f^n:\mathbb P^1\to\mathbb P^1$ are the points $f^j(c)$ with $1\leq j\leq n$ and $c\in\mathrm{Crit}(f)$; in particular they lie in $P_f$, and $K_\infty\bar k/\bar k(t)$ is unramified outside $P_f$. For $q\in\mathbb P^1(\bar k)$ let $e_{f^n}(q)$ denote the ramification index of $f^n$ at $q$.

Fix a place $\mathfrak P$ of $K_\infty\bar k$ over each $p\in P_f$ and let $I_p\leq\Ggeom$ be its inertia group. By Proposition~\ref{prop:inertia}(1) below, $I_p$ is procyclic; let $g_p\in I_p$ be a topological generator. Each node $v\in L_n$ is a root $\alpha_v\in K_n\bar k$ of $f^n(x)=t$. The residue field of $\mathfrak P$ is $\bar k$, so we can evaluate $\alpha_v$ at $\mathfrak P$ to get a point $\alpha_v(\mathfrak P)\in\mathbb P^1(\bar k)$, which is $\infty$ if $\alpha_v$ has a pole at $\mathfrak P$. We say that $v$ \emph{specializes to} $q\in\mathbb P^1(\bar k)$ if $\alpha_v(\mathfrak P)=q$. This depends on the choice of $\mathfrak P$, but none of the statements below do. Since $f^n(\alpha_v)=t$ and $t(\mathfrak P)=p$, we have $f^n(q)=p$.

\begin{lemma}\label{lem:tame_gen}
Let $\kappa$ be an algebraically closed field, $S=\{s_1,\dots,s_m\}\subset\mathbb P^1(\kappa)$ a finite nonempty set listed in any order, and $L/\kappa(t)$ a finite Galois extension that is unramified outside $S$ and tamely ramified over $S$. Then all inertia groups of $L/\kappa(t)$ are cyclic, and there are places $\mathfrak P_i$ of $L$ over $s_i$ and generators $\tau_i$ of the inertia groups $I(\mathfrak P_i)$ $(1\leq i\leq m)$ such that $\mathrm{Gal}(L/\kappa(t))=\langle\tau_1,\dots,\tau_m\rangle$ and $\tau_1\tau_2\cdots\tau_m=1$.
\end{lemma}
\begin{proof}
Since $\kappa$ is algebraically closed, the inertia group at a place has order equal to the ramification index, which is prime to $\mathrm{char}\,\kappa$ by tameness, so it is cyclic \cite[Facts~4.1.3(4), Cor.~4.1.7]{Sza09}. Put $U=\mathbb P^1\setminus S$. Since $L/\kappa(t)$ is unramified over $U$ \cite[Prop.~4.5.11, Cor.~4.5.12]{Sza09} and tamely ramified over $S$, $\mathrm{Gal}(L/\kappa(t))$ is a quotient of the tame fundamental group $\pi_1^t(U)$. By \cite[Exp.~XIII, Cor.~2.12]{SGA1} (with $g=0$), $\pi_1^t(U)$ is topologically generated by elements $\gamma_1,\dots,\gamma_m$ such that $\gamma_i$ generates an inertia group over $s_i$ and $\gamma_1\cdots\gamma_m=1$. Replacing $(\gamma_i,\gamma_{i+1})$ by $(\gamma_{i+1},\gamma_{i+1}^{-1}\gamma_i\gamma_{i+1})$ preserves the product, and the new second element generates an inertia group over $s_i$, so the points may be listed in any order. In characteristic $0$ this is the classical description of $\pi_1(U)$ \cite[Thm.~4.6.7, Rem.~4.6.8, Thm.~4.6.10]{Sza09}. In characteristic $p>0$ one needs SGA~1 here, because \cite[Thm.~4.9.1]{Sza09} only treats the maximal prime-to-$p$ quotient, and $\mathrm{Gal}(L/\kappa(t))$ can have order divisible by $p$. The images $\tau_i$ of the $\gamma_i$ in $\mathrm{Gal}(L/\kappa(t))$ have the required properties.
\end{proof}

\begin{proposition}[Inertia generators]\label{prop:inertia}
Let $f$ be tamely ramified and let $\mathfrak P$ and $g_p$, $p\in P_f$, be as above; parts (2) and (3) hold for every choice of them.
\begin{enumerate}
\item Each inertia group $I_p$ is procyclic. For suitable choices of the places $\mathfrak P$ and generators $g_p$, there is an enumeration $p_1,p_2,\dots$ of $P_f$ in which each set $P_n:=\bigcup_{j=1}^nf^j(\mathrm{Crit}(f))=\{p_1,\dots,p_{m_n}\}$ is an initial segment, such that $\Ggeom$ is topologically generated by $\{g_p\}_{p\in P_f}$, the image of $g_{p_i}$ in $\Ggeom_n$ is trivial for $i>m_n$, and $\bar g_{p_1}\bar g_{p_2}\cdots\bar g_{p_{m_n}}=1$ in $\Ggeom_n$ for every $n$ (bars denote images in $\Ggeom_n$). In particular the partial products $g_{p_1}\cdots g_{p_N}$ converge to $1$ as $N\to\infty$; this is a finite product if $f$ is postcritically finite.
\item Let $n\geq1$ and $p\in P_f$. For each $q\in f^{-n}(p)$ the set of nodes $v\in L_n$ specializing to $q$ has exactly $e_{f^n}(q)$ elements and is a single $\langle g_p\rangle$-orbit. Hence the cycle type of $g_p$ on $L_n$ is $\big(e_{f^n}(q)\big)_{q\in f^{-n}(p)}$. In particular $g_p$ acts trivially on $L_n$ if and only if $p\notin\bigcup_{j=1}^nf^j(\mathrm{Crit}(f))$.
\item Let $n\geq0$, let $v\in L_n$ specialize to $q\in f^{-n}(p)$ and put $e:=e_{f^n}(q)$. Then $g_p^{\,e}$ fixes $v$, and its section $g_p^{\,e}|_v\in\Ggeom$ is
  \begin{itemize}
  \item trivial if $q\notin P_f$;
  \item a topological generator of an inertia subgroup of $\Ggeom$ over $q$ if $q\in P_f$.
  \end{itemize}
\end{enumerate}
\end{proposition}

\begin{proof}

\emph{Preliminaries: tameness.} Let $p\in\mathbb P^1(\bar k)$, let $s$ be a uniformizer at $p$ ($s=t-p$, or $s=1/t$ if $p=\infty$), and let $F=\bar k((s))$ be the completion of $\bar k(t)$ at $p$. Fix $n\geq1$ and let $x$ be the coordinate on the source $\mathbb P^1$ of $f^n$, so that $\bar k(t)\subset\bar k(x)$ via $t=f^n(x)$. For $q\in f^{-n}(p)$ let $z_q$ be a uniformizer at $q$ (for example $z_q=x-q$, or $z_q=1/x$ if $q=\infty$). The place $q$ of $\bar k(x)$ lies over $p$ with ramification index $e_q:=e_{f^n}(q)=\prod_{i<n}e_f(f^i(q))$ (indeed $s\circ f^n=u\,z_q^{e_q}$ with $u$ a unit), which is prime to $\mathrm{char}\,k$ because $f$ is tame. So $\bar k(x)/\bar k(t)$ is tamely ramified. Every root of $f^n(x)=t$ generates a field isomorphic to $\bar k(x)$ over $\bar k(t)$, so these fields are tamely ramified over $\bar k(t)$, and $K_n\bar k$ is their compositum. A compositum of tamely ramified extensions is tamely ramified \cite[Cor.~3.9.3]{Sti09}, so $K_n\bar k/\bar k(t)$ is tamely ramified. It is unramified over $p$ if and only if all $e_q=1$, that is, unless $p$ is a critical value of $f^n$. The critical values of $f^n$ are the points of $P_n$ (chain rule), a finite nonempty set.

\emph{Preliminaries: the local description.} Completing $\bar k(x)$ at $q$ gives $\bar k((z_q))$, and $t=f^n(x)$ makes it an extension of $F$ of degree $e_q$. Since $\bar k(x)=\bar k(t)[x]/(f^n(x)-t)$, the standard description of the decomposition of a place in a finite separable extension (see \cite[Ch.~II, (8.3)]{Neu99}) gives $F[x]/(f^n(x)-t)\cong\prod_{r\in f^{-n}(p)}\bar k((z_r))$. Hence $f^n(x)-t$ factors over $F$ as $\prod_{r\in f^{-n}(p)}F_r$, where the roots of $F_r$ are the roots of $f^n(x)=t$ that specialize to $r$ (the $F$-embeddings of $\bar k((z_r))$ into $F^{\mathrm{sep}}$), and $F_r$ is irreducible of degree $e_r$. We call this the \emph{local description}. Now let $p\in P_f$, with $\mathfrak P$ and $I_p$ as above, and let $I_{p,n}$ be the image of $I_p$ in $\Ggeom_n$; it is the inertia group of the restriction of $\mathfrak P$ to $K_n\bar k$. Let $\hat K$ be the completion of $K_n\bar k$ at that place. It is Galois over $F$ and generated by the roots of $f^n(x)=t$, and since $\bar k$ is algebraically closed, $\mathrm{Gal}(\hat K/F)=I_{p,n}$. So the orbits of $I_{p,n}$ on the roots are the sets of roots of the irreducible factors $F_r$.

\emph{Part (1): Procyclicity.} Each $I_{p,n}$ is cyclic by Lemma~\ref{lem:tame_gen}, since $K_n\bar k/\bar k(t)$ is tamely ramified. The maps $I_p\to I_{p,n}$ are surjective and $I_p=\varprojlim I_{p,n}$, so $I_p$ is procyclic.

\emph{Part (1): Generators.} Fix $n\geq1$ and write $\Ggeom_n=\mathrm{Gal}(K_n\bar k/\bar k(t))$. Enumerate $P_f$ as $p_1,p_2,\dots$ so that $P_1$ comes first, then $P_2\setminus P_1$, and so on; then $P_n=\{p_1,\dots,p_{m_n}\}$.

Let $X_n$ be the set of tuples $(\tau_1,\dots,\tau_{m_n})\in(\Ggeom_n)^{m_n}$ together with places $\mathfrak P_i^{(n)}$ of $K_n\bar k$ over $p_i$, such that $\tau_i$ generates the inertia group $I(\mathfrak P_i^{(n)})$, the $\tau_i$ generate $\Ggeom_n$, and $\tau_1\cdots\tau_{m_n}=1$. By Lemma~\ref{lem:tame_gen} (with $\kappa=\bar k$, $L=K_n\bar k$, $S=P_n$ in this order) $X_n$ is a nonempty finite set. If $(\tau_1,\dots,\tau_{m_{n+1}})\in X_{n+1}$, then its image in $\Ggeom_n$ has trivial entries for $i>m_n$, since $K_n\bar k$ is unramified over $p_i\notin P_n$. For $i\leq m_n$, the image of $I(\mathfrak P_i^{(n+1)})$ in $\Ggeom_n$ is the inertia group of the restriction $\mathfrak P_i^{(n+1)}\cap K_n\bar k$, and $\tau_i$ maps to a generator of it. The images of the $\tau_i$ generate $\Ggeom_n$, and the product of the first $m_n$ of them is $1$. So forgetting the last $m_{n+1}-m_n$ entries and restricting the places gives maps $X_{n+1}\to X_n$. An inverse limit of nonempty finite sets is nonempty, so there are compatible choices. They define a place $\mathfrak P_i$ of $K_\infty\bar k$ over $p_i$ (the compatible system $\mathfrak P_i^{(n)}$) and $g_{p_i}\in\Ggeom=\varprojlim\Ggeom_n$ topologically generating $I(\mathfrak P_i)$. By construction $\bar g_{p_i}=1$ for $i>m_n$ and $\bar g_{p_1}\cdots\bar g_{p_{m_n}}=1$ in $\Ggeom_n$. The closed subgroup generated by the $g_{p_i}$ maps onto every $\Ggeom_n$, hence is $\Ggeom$. Finally, for $N\geq m_n$ the partial product $g_{p_1}\cdots g_{p_N}$ maps to $1$ in $\Ggeom_n$, so the partial products converge to $1$.

\emph{Part (2).} We use the notation of the local description. Fix $q\in f^{-n}(p)$ and let $e_q=e_{f^n}(q)$. The group $I_p$ is topologically generated by $g_p$ and acts on the roots through $I_{p,n}=\mathrm{Gal}(\hat K/F)$. The roots that specialize to $q$ are the roots of the irreducible factor $F_q$, so they form one $I_p$-orbit, of size $e_q$ (local description). A procyclic group acting transitively on a set of size $e_q$ acts through a cyclic transitive quotient, so $g_p$ acts on these roots as a single cycle of length $e_q$. As $q$ varies, these sets of roots partition the nodes of $L_n$, which gives the cycle type. Finally, $g_p$ acts trivially on $L_n$ if and only if all $e_{f^n}(q)=1$, that is, if and only if $p$ is not a critical value of $f^n$.

\emph{Part (3).} By (2), the stabilizer of $v$ in $I_p$ is $\langle g_p^{\,e}\rangle$, the inertia group of $\mathfrak P$ over the place $\alpha_v=q$ of $\bar k(\alpha_v)$. Let $\tilde\iota_v$ be an extension of $\iota_v$ (\S\ref{sec:sections}) to $K_\infty\bar k$ that is the identity on $\bar k$. It exists because $K_\infty$ and $\bar k$ are linearly disjoint over $k_\infty$ (\S\ref{sec:arboreal_groups}), and it carries $K_\infty\bar k/\bar k(t)$ onto $K_\infty^{(v)}\bar k/\bar k(\alpha_v)$, so the latter is Galois. The section $g_p^{\,e}|_v$ is the image of $g_p^{\,e}$ under
\[\mathrm{Gal}\big(K_\infty\bar k/\bar k(\alpha_v)\big)\xrightarrow{\ \mathrm{res}\ }\mathrm{Gal}\big(K_\infty^{(v)}\bar k/\bar k(\alpha_v)\big)\xrightarrow{\ \tau\mapsto\tilde\iota_v^{-1}\tau\tilde\iota_v\ }\mathrm{Gal}\big(K_\infty\bar k/\bar k(t)\big).\]
Restriction maps the inertia group of $\mathfrak P$ onto the inertia group of $\mathfrak P\cap K_\infty^{(v)}\bar k$. Since $\tilde\iota_v$ fixes $\bar k$ and sends $t$ to $\alpha_v$, the isomorphism $\tilde\iota_v^{-1}$ carries the place $\alpha_v=q$ of $\bar k(\alpha_v)$ to the place $t=q$ of $\bar k(t)$. So the second map takes that inertia group onto the inertia group of a place of $K_\infty\bar k$ over $q$. Hence $g_p^{\,e}|_v$ topologically generates an inertia group over $q$. This group is trivial if $q\notin P_f$, since $K_\infty\bar k/\bar k(t)$ is unramified at $q$.
\end{proof}

Parts (2) and (3) of Proposition~\ref{prop:inertia} and Corollary~\ref{cor:local_perm} below are stated for arbitrary ramification index $e$ (compare \cite[Prop.~5.1(ii),(iii), Rem.~5.2]{FR26}). The case $e=1$ suffices for the polynomials of \S\ref{ssec:colliding}, and the general case is used for Belyi maps in \S\ref{ssec:belyi}.

\begin{corollary}[Local permutations of inertia generators]\label{cor:local_perm}
Let $n\geq1$, $p\in P_f$, let $v\in L_{n-1}$ specialize to $q\in f^{-(n-1)}(p)$ and put $e:=e_{f^{n-1}}(q)$. Then the local permutation $\pi_{g_p^{e},v}\in S_d$ of $g_p^{\,e}$ at $v$ has cycle type $\big(e_f(r)\big)_{r\in f^{-1}(q)}$. In particular its parity is
\[\sum_{r\in f^{-1}(q)}\big(e_f(r)-1\big)\equiv d-\#f^{-1}(q)\pmod 2,\]
and it is trivial if $q$ is not a critical value of $f$.

If moreover $p\in f^n(\mathrm{Crit}(f))\setminus\bigcup_{1\leq j<n}f^j(\mathrm{Crit}(f))$, then $e_{f^{n-1}}(q)=1$ for all $q\in f^{-(n-1)}(p)$, so there is exactly one node of $L_{n-1}$ specializing to each such $q$, $g_p\in H^{\mathrm{geom}}_n$, and
\[\chi_n(g_p)_v\equiv d-\#f^{-1}(q)\pmod 2\qquad\text{for } v\in L_{n-1}\text{ specializing to }q.\]
\end{corollary}

\begin{proof}
By Proposition~\ref{prop:inertia}(3) the section $g_p^{\,e}|_v$ is either trivial, in which case $q$ is not a critical value of $f$ and the cycle type is $(1,\dots,1)=(e_f(r))_r$, or a topological generator of an inertia group over $q\in P_f$. In the latter case its root permutation is the action of that generator on $L_1$, which by Proposition~\ref{prop:inertia}(2) has cycle type $(e_f(r))_{r\in f^{-1}(q)}$. The parity of a permutation with cycles of lengths $e_r$ is $\sum(e_r-1)$, and $\sum_{r\in f^{-1}(q)}e_f(r)=d$. For the last assertion: if $p$ is not a critical value of $f^{n-1}$, then every $q\in f^{-(n-1)}(p)$ has $e_{f^{n-1}}(q)=1$, so $g_p$ acts trivially on $L_{n-1}$ by Proposition~\ref{prop:inertia}(2), hence lies in $H_n^{\mathrm{geom}}$, and its local permutation at $v$ is $\pi_{g_p,v}$.
\end{proof}

\begin{remark}\label{rem:inertia_use}
Corollary~\ref{cor:local_perm} computes sign vectors of inertia generators directly from the ramification of $f$. For $p\in f^n(\mathrm{Crit}(f))$ not a critical value of $f^{n-1}$, $\chi_n(g_p)$ is the indicator of those $v\in L_{n-1}$ specializing to points $q\in f^{-(n-1)}(p)$ for which $d-\#f^{-1}(q)$ is odd. For example, if $q$ is a critical value of $f$ with exactly one critical point in $f^{-1}(q)$, which is simple, then $\#f^{-1}(q)=d-1$ and the local permutation at $v$ is a single transposition. This is only a simple example. Corollary~\ref{cor:local_perm} gives the cycle type of the local permutation of $g_p^{\,e}$ at every node, which is much more than its parity, and this is how the hypotheses of Theorem~\ref{thm:main_group} are verified for specific critical-orbit portraits.

The same computation determines the set $I$ of Theorem~\ref{thm:intro_arboreal}. Suppose $\Ggeom$ satisfies hypotheses (1)--(3) of Theorem~\ref{thm:main_group} with $\ell<\infty$. Then $\Ggeom_\ell=B^{I}_{\ell,\ell}=\ker\xi^{I}_{\,\cdot}(\varnothing)$ has index $2$ in $\Aut(T_\ell)$, and it is topologically generated by the images of the $g_p$ by Proposition~\ref{prop:inertia}(1). So $\prod_{i\in I}\sgn_i(g_p,\varnothing)=1$ for every $p\in P_f$. Conversely, suppose a nonempty $J\subseteq\{1,\dots,\ell\}$ has $\prod_{i\in J}\sgn_i(g_p,\varnothing)=1$ for every $p\in P_f$, then $\xi^{J}_{\,\cdot}(\varnothing)$ is trivial on $\Ggeom_\ell$. By Lemma~\ref{lem:sgn_basis}, $\xi^{J}_{\,\cdot}(\varnothing)$ is a nontrivial homomorphism $\Aut(T_\ell)\to\{\pm1\}$ and the only nontrivial homomorphism that is trivial on a subgroup of index $2$ is the one with that kernel, so $J=I$. By Proposition~\ref{prop:inertia}(2), $\sgn_i(g_p,\varnothing)=\prod_{q\in f^{-i}(p)}(-1)^{e_{f^i}(q)-1}$, and it is trivial unless $p\in\bigcup_{j\leq i}f^j(\mathrm{Crit}(f))$. So $I$ is found by a finite computation from the critical orbit data.
\end{remark}

\section{Examples}\label{sec:examples}

By Theorems~\ref{thm:main_group}, \ref{thm:comparison} and~\ref{thm:arboreal_MI}, computing $\Ggeom$ and $\Garith$ reduces to verifying hypotheses (1)--(3) of Theorem~\ref{thm:main_group} and determining the set $I$ and the unit $\mu$ of Theorem~\ref{thm:arboreal_MI}. We illustrate this with polynomials with colliding critical points, which are postcritically infinite and include the cubic polynomials of \cite{BDNSWW24} (\S\ref{ssec:colliding}), and with the postcritically finite dynamical Belyi maps~\cite{BEK21} (\S\ref{ssec:belyi}).

\subsection{Postcritically infinite polynomials with colliding critical points}\label{ssec:colliding}

Throughout this subsection $k$ is a field of characteristic $\neq2$ and $f\in k[x]$ is a polynomial of
degree $d\geq3$ with $d-1$ distinct (simple) critical points $c_1,\dots,c_{d-1}\in\bar k$. Thus $\mathrm{Crit}(f)=\{c_1,\dots,c_{d-1},\infty\}$, and $\infty$ is totally ramified, with $e_f(\infty)=d$. Since $f'$ has $d-1$ distinct roots, $\mathrm{char}\,k\nmid d$, so $f$ is tamely ramified (with $e=2$ at each $c_i$ and $e=d$ at $\infty$) and the results of \S\ref{sec:img} apply in every characteristic $\neq2$.

\begin{definition}\label{def:portrait}
Let $\ell\geq2$. We say $f$ is \emph{postcritically infinite with critical points colliding exactly at level $\ell$} if
\begin{enumerate}
\item $f^\ell(c_1)=\cdots=f^\ell(c_{d-1})=:\omega$;
\item the points $f^m(c_i)$ with $0\leq m\leq\ell-1$ and $1\leq i\leq d-1$ are pairwise distinct;
\item the points $\omega,f(\omega),f^2(\omega),\dots$ are pairwise distinct, and distinct from the points in condition~(2).
\end{enumerate}
\end{definition}

In words, the critical points have disjoint orbits for $\ell-1$ steps, they all land on the single point $\omega$ at step $\ell$, and after that the common orbit of $\omega$ is infinite and never meets a critical point. In positive characteristic, condition~(3) forces $k$ not to be algebraic over $\mathbb F_p$, since otherwise every orbit of $f$ would be finite. Note that $\omega\in k$, since $\operatorname{Gal}(\bar k/k)$ permutes the $c_i$. The postcritical set is $P_f=\{\infty\}\cup\{f^m(c_i):m\geq1\}$, and by conditions (2) and (3) its finite points $f^m(c_i)$ for $1\le m\le\ell-1$ and $f^{j}(\omega)$ for $j\geq0$ are pairwise distinct. For $1\leq i\leq d-1$ and $1\leq m\leq\ell-1$ let
\[g_{m,i}:=g_{f^m(c_i)},\qquad\text{and for }m\geq\ell\text{ let }g_m:=g_{f^m(c_i)}\ \text{(any }i),\]
in the notation of \S\ref{sec:inertia}. Since $f^m(c_i)=f^{m-\ell}(\omega)$ for $m\geq\ell$, $g_m$ does not depend on $i$. 

\begin{lemma}[Inertia generators for colliding critical points]\label{lem:inertia}
Let $f$ be postcritically infinite with critical points colliding exactly at level $\ell\geq2$, and let $n\geq1$.
\begin{enumerate}
\item If $1\leq m\leq\min(n,\ell-1)$, then $g_{m,i}$ acts on $L_n$ as a product of exactly $d^{\,n-m}$ disjoint transpositions.
\item If $\ell\leq m\leq n$, then $g_m$ acts on $L_n$ as a product of exactly $(d-1)d^{\,n-m}$ disjoint transpositions.
\item Let $n\geq2$. If $n<\ell$, then $g_{n,i}\in H_n^{\mathrm{geom}}$ and $\chi_n(g_{n,i})=\mathbf e_z$ for a single node $z\in L_{n-1}$, so $g_{n,i}$ is a single transposition of two sibling nodes of $L_n$. If $n\geq\ell$, then $g_n\in H_n^{\mathrm{geom}}$ and $\chi_n(g_n)$ is the sum of $\mathbf e_{z}$ over $d-1$ distinct nodes $z\in L_{n-1}$, i.e.\ $g_n$ is a product of $d-1$ transpositions of siblings, with $d-1$ distinct parents. If $n=\ell$ these parents descend from $d-1$ distinct letters; if $n>\ell$ they all descend from the same letter.
\item If $m>n\geq1$, then $g_{m,i}$ (for $m<\ell$) and $g_m$ (for $m\geq\ell$) act trivially on $L_n$.
\end{enumerate}
\end{lemma}

\begin{proof}
First note that, since each finite critical point is simple, $e_f(c_i)=2$. By multiplicativity of ramification indices, for a finite $q\in\bar k$ we have $e_{f^n}(q)=2^{N(q)}$, where $N(q)$ is the number of $j\in\{0,\dots,n-1\}$ with $f^j(q)\in\{c_1,\dots,c_{d-1}\}$. By (2) and (3) of Definition~\ref{def:portrait}, no critical point $c_{i'}$ lies in the strict forward orbit $\{f^s(c_{i''}):s\geq1\}$ of a critical point. Hence $N(q)\leq1$. So $e_{f^n}(q)\in\{1,2\}$ for all finite $q$, and the points $q$ with $e_{f^n}(q)=2$ are exactly those with $f^j(q)=c_i$ for some $i$ and some $j\leq n-1$.

Let $p=f^m(c_i)$ with $1\leq m\leq n$, so that $g_p=g_{m,i}$ if $m<\ell$ and $g_p=g_m$ if $m\geq\ell$. By Proposition~\ref{prop:inertia}(2), the cycle type of $g_p$ on $L_n$ is $(e_{f^n}(q))_{q\in f^{-n}(p)}$, so $g_p$ is a product of $\#\{q\in f^{-n}(p):e_{f^n}(q)=2\}$ disjoint transpositions. From (2) and (3) of Definition~\ref{def:portrait}, $f^s(c_{i'})=f^m(c_i)=p$ if and only if $s=m$ and $i'=i$ when $m<\ell$, and $s=m$ with $i'$ arbitrary when $m\geq\ell$. If $e_{f^n}(q)=2$ and $f^n(q)=p$, then $f^j(q)=c_{i'}$ for some $j\leq n-1$ and $i'$, so $p=f^{n-j}(c_{i'})$, and hence $n-j=m$ and $i'$ is as above. So the points $q\in f^{-n}(p)$ with $e_{f^n}(q)=2$ are the points $q\in f^{-(n-m)}(c_{i'})$ with $i'$ as above. Since $c_{i'}$ is not in the strict forward orbit of any critical point, it is not a critical value of $f^{n-m}$, so $f^{-(n-m)}(c_{i'})$ has exactly $d^{\,n-m}$ elements. These sets are disjoint for different $i'$, because the $c_{i'}$ are distinct. Thus $g_p$ acts as a product of exactly $d^{\,n-m}$ disjoint transpositions if $m<\ell$ and as a product of exactly $(d-1)d^{\,n-m}$ disjoint transpositions if $m\geq\ell$, proving parts (1) and (2).

For part (4), let $p=f^m(c_i)$ with $m>n$. As above, $f^s(c_{i'})=p$ only for $s=m$, so $p$ is not in $\{f^s(c_{i'}):1\leq s\leq n\}\cup\{\infty\}$, the set of critical values of $f^n$. Hence $g_p$ acts trivially on $L_n$ by Proposition~\ref{prop:inertia}(2).

To prove part (3) we apply Corollary~\ref{cor:local_perm}. Let $p=f^n(c_i)$, so that $g_p=g_{n,i}$ if $n<\ell$ and $g_p=g_n$ if $n\geq\ell$. By the proof of parts (1) and (2) with $m=n$, $f^s(c_{i'})=p$ only for $s=n$, and $p$ is finite, so $p\notin\bigcup_{1\leq j<n}f^j(\mathrm{Crit}(f))$. So $g_p\in H^{\mathrm{geom}}_n$, and for $v\in L_{n-1}$ specializing to $q\in f^{-(n-1)}(p)$
\[\chi_n(g_p)_v\equiv d-\#f^{-1}(q)\pmod 2.\]
Since every critical point is simple, $d-\#f^{-1}(q)=\#\{i':f(c_{i'})=q\}$. If $f(c_{i'})=q$, then $f^n(c_{i'})=f^{n-1}(f(c_{i'}))=f^{n-1}(q)=p$, so $i'=i$ if $n<\ell$, and $i'$ is arbitrary if $n\geq\ell$. So for $n<\ell$ there is exactly one such $q$, namely $f(c_i)$, and $\chi_n(g_{n,i})=\mathbf e_z$ for the single node $z$ specializing to $f(c_i)$. For $n\geq\ell$ the $d-1$ points $f(c_{i'})$ are pairwise distinct by condition~(2) of Definition~\ref{def:portrait}, so $\chi_n(g_n)$ is the sum of $\mathbf e_z$ over the $d-1$ nodes $z$ specializing to the points $f(c_{i'})$.

It remains to find the letters from which these nodes $z$ descend. A node of $L_{n-1}$ specializing to a point $q$ has its level-$1$ ancestor specializing to $f^{n-2}(q)$, and the number of nodes of $L_1$ specializing to a point $r$ is $e_f(r)$. If $q=f(c_i)$ we have $r=f^{n-2}(q)=f^{n-1}(c_i)$, and $e_f(r)=1$ because $r=f^{n-1}(c_i)$ lies in the strict forward orbit of $c_i$, so it is not a critical point. So there is a unique node of $L_1$ specializing to $r$. Hence two nodes $z,z'\in L_{n-1}$ specializing to $q=f(c_i)$ and $q'=f(c_{i'})$, with $i\neq i'$, descend from the same letter if and only if $f^{n-1}(c_i)=f^{n-1}(c_{i'})$. For $n=\ell$ the points $f^{\ell-1}(c_i)$ are pairwise distinct by condition~(2), so these $d-1$ nodes descend from distinct letters. For $n>\ell$ the points $f^{n-1}(c_i)$ all equal $f^{n-1-\ell}(\omega)$, so these nodes all descend from the same letter.
\end{proof}

\begin{proposition}\label{prop:portrait}
Let $k$ be a field of characteristic $\neq2$, and let $f\in k[x]$ be a polynomial of degree $d\geq3$ that is postcritically infinite with critical points colliding exactly at level $\ell\geq2$.
Then $\Ggeom$ satisfies hypotheses (1), (2) and (3) of Theorem~\ref{thm:main_group} with
\[\ell_{\rm main}=\begin{cases}\ell&\text{if $d$ is odd},\\ \infty&\text{if $d$ is even}.\end{cases}\]
\end{proposition}

\begin{proof}
\emph{(1).} By Proposition~\ref{prop:inertia}(1), $\Ggeom$ is topologically generated by the $g_p$, $p\in P_f$, and $\bar g_{p_1}\cdots\bar g_{p_{m_1}}=1$ in $\Ggeom_1$ (here $P_1$ is the set of critical values of $f$). On $L_1$, $g_p$ is trivial unless $p$ is a critical value of $f$, i.e.\ $p=f(c_i)$ or $p=\infty$. By Lemma~\ref{lem:inertia}(1) (with $m=n=1<\ell$), $g_{1,i}$ acts on $L_1$ as a single transposition, and $g_\infty$ acts as a $d$-cycle. By the product relation, the action of $g_\infty$ on $L_1$ lies in the group generated by the $g_{1,i}$. Hence $\Ggeom_1$ is generated by the transpositions $g_{1,i}$ and contains a $d$-cycle, so it is transitive, and a transitive group generated by transpositions is $S_d$. So $\Ggeom_1=S_d$.

\emph{(2).} Let $2\leq n\leq\ell_{\rm main}$. If $n<\ell$, take $\sigma=g_{n,1}$. By Lemma~\ref{lem:inertia}(3), $\sigma\in H_n^{\mathrm{geom}}$ and $\chi_n(\sigma)=\mathbf e_z$ for one node $z$, so by Equation~\eqref{eqn:sigma_chi}, $\sgn_{n-1}(\sigma,a)=-1$ for the letter $a$ from which $z$ descends and $\sgn_{n-1}(\sigma,b)=1$ for $b\neq a$. If $n=\ell$, take $\sigma=g_\ell$: it has one transposition among the descendants of each of $d-1$ distinct letters and none among those of the remaining letter, so the signs are $-1$ and $1$. If $d$ is even and $n>\ell$, then $g_n$ has $d-1$ transpositions all descended from one letter, giving sign $(-1)^{d-1}=-1$ there and $+1$ at the other letters.

\emph{(3).} For $2\leq n<\ell$, $g_{n,1}\in H_n^{\mathrm{geom}}$ is a single transposition of $L_n$, so $H^{\mathrm{geom}}_n\not\subseteq A_{d^n}$. For $d$ even and $n\geq\ell$, $g_n\in H_n^{\mathrm{geom}}$ is a product of $d-1$ (an odd number of) transpositions, so again $H^{\mathrm{geom}}_n\not\subseteq A_{d^n}$. Hence for $d$ even, hypothesis~(3) holds with $\ell_{\rm main}=\infty$. Now let $d$ be odd and consider $\Ggeom_\ell$. On $L_\ell$, the generator $g_p$ is trivial unless $p$ is a critical value of $f^\ell$, i.e.\ $p\in\{f^m(c_i):1\leq m\leq\ell\}\cup\{\infty\}$, and by the product relation the action of $g_\infty$ lies in the group generated by the others. So $\Ggeom_\ell$ is generated by the actions of the $g_{m,i}$ ($m<\ell$) and $g_\ell$. By Lemma~\ref{lem:inertia}(1) and~(2),
\[\sgn_\ell(g_{m,i},\varnothing)=(-1)^{d^{\ell-m}}=-1,\quad \sgn_\ell(g_\ell,\varnothing)=(-1)^{d-1}=1,\]
and by Lemma~\ref{lem:inertia}(1) and~(4)
$\sgn_{\ell-1}(g_{m,i},\varnothing)=(-1)^{d^{\ell-1-m}}=-1$ and $\sgn_{\ell-1}(g_\ell,\varnothing)=1$.
So the homomorphisms $\sigma\mapsto\sgn_\ell(\sigma,\varnothing)$ and $\sigma\mapsto\sgn_{\ell-1}(\sigma,\varnothing)$ agree on a generating set of $\Ggeom_\ell$, and hence agree on $\Ggeom_\ell$. The second one is trivial on $H^{\mathrm{geom}}_\ell=\ker(\Ggeom_\ell\to\Ggeom_{\ell-1})$, so
$H^{\mathrm{geom}}_\ell\subseteq A_{d^\ell}$.
\end{proof}

\begin{lemma}\label{lem:disc}
Let $f\in k[x]$ have odd degree $d\geq3$ and $d-1$ distinct critical points $c_1,\dots,c_{d-1}$, let $d^*:=(-1)^{(d-1)/2}d$, and let $y$ be transcendental over $k$. Let $D_n(y)\in k(y)$ be the discriminant of $f^n(x)-y$ and
$\Phi_m(y):=\prod_{i=1}^{d-1}\bigl(f^m(c_i)-y\bigr)\in k[y]$. Then for every $n\geq1$
\[D_n(y)\in(d^*)^n\prod_{m=1}^{n}\Phi_m(y)\cdot\bigl(k(y)^\times\bigr)^2.\]
\end{lemma}

\begin{proof}
Let $a$ be the leading coefficient of $f$, $A_m=a^{1+d+\cdots+d^{m-1}}$ the leading coefficient of $f^m$, and $N=d^n$. For $g=f^n-y$ we have
$D_n=(-1)^{N(N-1)/2}A_n^{-1}\operatorname{Res}(g,g')=(-1)^{N(N-1)/2}A_n^{N-2}\prod_\alpha (f^n)'(\alpha)$, where $\alpha$ runs over the $N$ roots of $g$ in $\overline{k(y)}$. Since $(f^n)'=\prod_{j=0}^{n-1}f'\circ f^j$ and $\alpha\mapsto f^j(\alpha)$ maps the roots of $f^n-y$ onto the roots of $f^{n-j}-y$, $d^j$ to one,
\[\prod_\alpha(f^n)'(\alpha)=\prod_{m=1}^{n}\Bigl(\prod_{\beta:\,f^m(\beta)=y}f'(\beta)\Bigr)^{d^{\,n-m}}.\]
Now $f'(x)=da\prod_i(x-c_i)$ and $f^m(x)-y=A_m\prod_\beta(x-\beta)$, so
$\prod_\beta(\beta-c_i)=(-1)^{d^m}\bigl(f^m(c_i)-y\bigr)/A_m$, and, as $d$ is odd,
\[\prod_{\beta}f'(\beta)=(da)^{d^m}A_m^{-(d-1)}\,\Phi_m(y).\]
Working modulo squares in $k(y)^\times$, since the exponents $d^{n-m}$, $d^m$ and $N-2$ are odd and $d-1$ is even, we have
\[D_n\equiv(-1)^{N(N-1)/2}\,A_n\,(da)^n\prod_{m=1}^n\Phi_m.\]
The exponent of $a$ in $A_n$ is $1+d+\cdots+d^{n-1}\equiv n\pmod2$, so $A_n(da)^n\equiv d^n$. Finally, $N$ is odd, so $(-1)^{N(N-1)/2}=(-1)^{(d^n-1)/2}=(-1)^{n(d-1)/2}$, since $1+d+\cdots+d^{n-1}\equiv n\pmod 2$, and $(-1)^{N(N-1)/2}d^n=(d^*)^n$.
\end{proof}

\begin{theorem}\label{thm:parity}
Let $k$ be a field of characteristic $\neq2$, and let $f\in k[x]$ be a polynomial of degree $d\geq3$ that is postcritically infinite with critical points colliding exactly at level $\ell\geq2$.
\begin{enumerate}
\item If $d$ is even, then $\Garith=\Ggeom=\Aut(T)$.
\item If $d$ is odd, put $d^*:=(-1)^{(d-1)/2}d$ and $I:=\{\ell-1,\ell\}$. Then, with the labeling of \S\ref{sec:arboreal_groups}, $\Ggeom=B^{I}_{\ell,\infty}$, and $\Garith=M^{I}_{\ell,\infty}$ if $d^*\notin(k^\times)^2$ and $\Garith=B^{I}_{\ell,\infty}$ if $d^*\in(k^\times)^2$. In particular, $[\Garith:\Ggeom]=2$ if and only if $d^*\notin(k^\times)^2$.
\end{enumerate}
\end{theorem}

\begin{proof}
By Proposition~\ref{prop:fractal}, $\Ggeom$ is fractal, and by Proposition~\ref{prop:portrait} it satisfies hypotheses (1)--(3) of Theorem~\ref{thm:main_group} with $\ell_{\rm main}=\infty$ if $d$ is even and $\ell_{\rm main}=\ell$ if $d$ is odd. For $d$ even, Theorem~\ref{thm:main_group} gives $\Ggeom_n=\Aut(T_n)$ for all $n$, so $\Ggeom=\Aut(T)$, and then $\Garith=\Aut(T)$ as well. This proves part~(1). 

For $d$ odd, we apply Theorems~\ref{thm:comparison} and~\ref{thm:arboreal_MI}. By Lemma~\ref{lem:disc} with $y=t$, $D_n\in(d^*)^n\prod_{m=1}^n\Phi_m(t)\,(k(t)^\times)^2$. Since the critical points collide exactly at level $\ell$, $\Phi_\ell(t)=(\omega-t)^{d-1}$ is a square, so $D_\ell D_{\ell-1}\equiv(d^*)^{2\ell-1}\Phi_\ell\prod_{m<\ell}\Phi_m^2\equiv d^*$ modulo squares in $k(t)^\times$. That is, $D_\ell D_{\ell-1}=d^*R(t)^2$ with $R\in k(t)^\times$. Since $d^*$ is a square in $\bar k$, the relation~\eqref{eqn:kummer_rel} holds with $I=\{\ell-1,\ell\}$, which is therefore the set $I$ of Theorem~\ref{thm:comparison} by Theorem~\ref{thm:arboreal_MI}(1), and the constant there is $\mu=d^*$ modulo squares. Now Theorem~\ref{thm:comparison} gives $\Ggeom=B^{I}_{\ell,\infty}$, and Theorem~\ref{thm:arboreal_MI}(3) gives $\Garith=M^{I}_{\ell,\infty}$ if $d^*\notin(k^\times)^2$ and $\Garith=B^{I}_{\ell,\infty}$ otherwise, which proves part~(2).
\end{proof}

For $d=3$, Theorem~\ref{thm:parity} recovers the computation of the iterated monodromy groups in \cite[Thm.~1.2 and Thm.~1.3]{BDNSWW24} for $\ell\geq2$. With $I=\{\ell-1,\ell\}$, the groups $B^{I}_{\ell,\infty}\subseteq M^{I}_{\ell,\infty}$ are the groups denoted $Q_{\ell,\infty}\subseteq\widetilde Q_{\ell,\infty}$ there, and the index in part~(2) gives the dichotomy $-3\in(k^\times)^2$ versus $-3\notin(k^\times)^2$. Their results go further, also addressing arboreal Galois representations for specializations of the transcendental $t$ to $x_0\in k$, which we do not address here.

\begin{remark}\label{rem:existence}
We do not know of a general construction of polynomials with the critical
portrait of Definition~\ref{def:portrait}, and we do not address existence in this paper.
Examples with $d=3$ and $\ell=2$ are given in \cite[\S7]{BDNSWW24}.
\end{remark}

\subsection{Dynamical Belyi maps}\label{ssec:belyi}

A \emph{normalized Belyi map} of type $(d;e_1,e_2,e_3)$ is a rational map $f\in\mathbb Q(x)$ of degree $d\geq3$ with $f(0)=0$, $f(1)=1$ and $f(\infty)=\infty$ that is ramified exactly at $0$, $1$ and $\infty$, with $e_f(p_j)=e_j\geq2$, where $p_1,p_2,p_3$ denote $0,1,\infty$. Then $e_1+e_2+e_3=2d+1$, the critical points $p_j$ are fixed, and $P_f=\{0,1,\infty\}$. Since $f$ is defined over $\mathbb Q$, it is tamely ramified, and the results of \S\ref{sec:img} apply. By \cite[Lemma~1.1.5 and \S2.3]{BEK21}, $\Ggeom_1$ is $A_d$ if all the $e_j$ are odd and $S_d$ if some $e_j$ is even, except for type $(6;4,4,5)$, where $\Ggeom_1\cong S_5\subseteq S_6$ is transitive but not $S_6$.

\begin{proposition}\label{prop:belyi}
Let $f$ be a normalized Belyi map of type $(d;e_1,e_2,e_3)$ with some $e_j$ even, $(d;e_1,e_2,e_3)\neq(6;4,4,5)$. Then $\Ggeom$ satisfies hypotheses (1)--(3) of Theorem~\ref{thm:main_group} with $\ell=2$, for every $d\geq3$, even or odd.
\end{proposition}

\begin{proof}
By Proposition~\ref{prop:fractal}, $\Ggeom$ is fractal, and hypothesis (1) holds by the description of $\Ggeom_1$ above. Let $g_j:=g_{p_j}$. By Proposition~\ref{prop:inertia}(1), $\Ggeom$ is topologically generated by $g_1,g_2,g_3$.

The fiber $f^{-1}(p_j)$ consists of $p_j$ and $d-e_j$ points $q$ with $e_f(q)=1$. None of these points $q$ is one of the $p_{j'}$, since $f(p_{j'})=p_{j'}\neq p_j$ for $j'\neq j$. So each $q$ is neither a critical point nor a critical value, and $f^{-1}(q)$ consists of $d$ points with $e_f=1$.

\emph{Hypothesis (3) with $\ell=2$.} By Proposition~\ref{prop:inertia}(2), $g_j$ acts on $L_1$ as an $e_j$-cycle, and its cycle type on $L_2$ is $(e_{f^2}(q))_{q\in f^{-2}(p_j)}$. The points of $f^{-2}(p_j)$ are $p_j$, with $e_{f^2}(p_j)=e_j^2$, the $d-e_j$ points $q\in f^{-1}(p_j)$ other than $p_j$, with $e_{f^2}(q)=e_j$, and $d(d-e_j)$ further points with $e_{f^2}=1$. So $g_j$ acts on $L_2$ with one cycle of length $e_j^2$, $d-e_j$ cycles of length $e_j$, and fixed points, and
\[\sgn_2(g_j,\varnothing)=(-1)^{(e_j^2-1)+(d-e_j)(e_j-1)}=(-1)^{(e_j-1)(d+1)}=\sgn_1(g_j,\varnothing)^{d+1}.\]
Let $W(\sigma):=\sgn_2(\sigma,\varnothing)$ if $d$ is odd and $W(\sigma):=\sgn_1(\sigma,\varnothing)\sgn_2(\sigma,\varnothing)$ if $d$ is even. Then $W$ is a homomorphism on $\Aut(T_2)$ that is trivial on $g_1,g_2,g_3$, hence on $\Ggeom_2$. If $\theta\in H_2^{\mathrm{geom}}$, then $\sgn_1(\theta,\varnothing)=1$, so $W(\theta)=\sgn_2(\theta,\varnothing)=1$. Thus $H_2^{\mathrm{geom}}\subseteq A_{d^2}$, which is hypothesis~(3) with $\ell=2$.

\emph{Hypothesis (2) at $n=2$.} We can choose $s$ with $e_s$ even and $e_s<d$. Indeed, some $e_j$ is even, and if it equals $d$ then the other two add up to the odd number $d+1$, so one of them is even and less than $d$. Let $\sigma:=g_s^{\,e_s}$. It acts trivially on $L_1$, so $\sigma\in H_2^{\mathrm{geom}}$. The nodes of $L_1$ specializing to $p_s$ form the $e_s$-cycle of $g_s$. By Corollary~\ref{cor:local_perm} with $n=2$, the local permutation of $\sigma$ at each of these nodes has cycle type $(e_f(r))_{r\in f^{-1}(p_s)}$, which is one $e_s$-cycle and fixed points, so it is odd because $e_s$ is even. At every other node $v\in L_1$, which specializes to a point $q\neq p_s$ of $f^{-1}(p_s)$, $g_s$ fixes $v$ and by Corollary~\ref{cor:local_perm} its local permutation at $v$ is trivial because $q$ is not a critical value. So the local permutation of $\sigma$ at $v$ is trivial. Hence $\sgn_1(\sigma,a)=-1$ for the $e_s$ children $a$ specializing to $p_s$ and $\sgn_1(\sigma,b)=1$ for the other $d-e_s>0$ children $b$.
\end{proof}

\begin{theorem}\label{thm:belyi}
Let $f$ be a normalized Belyi map of type $(d;e_1,e_2,e_3)$ with some $e_j$ even, $(d;e_1,e_2,e_3)\neq(6;4,4,5)$, and put $I:=\{2\}$ if $d$ is odd and $I:=\{1,2\}$ if $d$ is even. Let $\mu\in\mathbb Q^\times$ be the constant of Theorem~\ref{thm:arboreal_MI} for $f$ over $\mathbb Q$, which is unique modulo squares. Let $k$ be a field of characteristic $0$ and regard $f$ as a map over $k$. Then, with the labeling of \S\ref{sec:arboreal_groups}, $\Ggeom=B^{I}_{2,\infty}$, and $\Garith=M^{I}_{2,\infty}$ if $\mu\notin(k^\times)^2$ and $\Garith=B^{I}_{2,\infty}$ if $\mu\in(k^\times)^2$. In particular, $[\Garith:\Ggeom]=2$ if and only if $\mu\notin(k^\times)^2$, that is, if and only if $\prod_{i\in I}D_i$ is not a square in $k(t)$.
\end{theorem}

\begin{proof}
By Proposition~\ref{prop:belyi}, $\Ggeom$ satisfies hypotheses (1)--(3) of Theorem~\ref{thm:main_group} with $\ell=2$. This does not depend on $k$, since $\bar k(t)$ is a constant field extension of $\bar{\mathbb Q}(t)$. So Theorems~\ref{thm:comparison} and~\ref{thm:arboreal_MI} apply over $k$. The character $W$ in the proof of Proposition~\ref{prop:belyi} is $\prod_{i\in I}\sgn_i(\cdot,\varnothing)$, and it is trivial on $\Ggeom_2=\Gal(K_2\bar{\mathbb Q}/\bar{\mathbb Q}(t))$. So $\prod_{i\in I}D_i$ is a square in $\bar{\mathbb Q}(t)$, and $I$ is the set of Theorem~\ref{thm:comparison} by Theorem~\ref{thm:arboreal_MI}(1). The polynomials $D_i$ lie in $\mathbb Q[t]$, so $\prod_{i\in I}D_i\in\mu\,(\mathbb Q(t)^\times)^2$, and the same relation holds over $k$, so $\mu$ is also the constant of Theorem~\ref{thm:arboreal_MI} for $k$. Theorem~\ref{thm:comparison} now gives $\Ggeom=B^{I}_{2,\infty}$ and $\Garith\in\{B^{I}_{2,\infty},M^{I}_{2,\infty}\}$, and Theorem~\ref{thm:arboreal_MI}(3) gives $\Garith=M^{I}_{2,\infty}$ if and only if $\mu\notin(k^\times)^2$. Since $\prod_{i\in I}D_i\in\mu\,(k(t)^\times)^2$, this holds if and only if $\prod_{i\in I}D_i$ is not a square in $k(t)$.
\end{proof}

By Remark~\ref{rem:E_Q_not_conjugate}, $B^{I}_{2,\infty}$ is the group $E_\infty$ of $\sigma\in\Aut(T)$ whose wreath sign $\sgn_1(\sigma,y)\prod_{a\in X}\sgn_1(\sigma,ya)$ is $1$ at every node $y$. So Theorem~\ref{thm:belyi} recovers \cite[Thm.~2.3.1(1)]{BEK21} (excluding $(6;4,4,5)$), with $\Ggeom_n=E_n$ of \cite[Def.~2.1.2]{BEK21}. 

\begin{remark}
We have defined normalized Belyi maps over $\mathbb Q$, since this is the setting of \cite{BEK21}, where normalized Belyi maps of each type exist and are unique and the groups $\Ggeom_1$ and the generating systems are taken from the classification over $\mathbb C$. Since the results of \S\ref{sec:img} apply to tamely ramified maps in any characteristic, the same conclusions should hold for tamely ramified dynamical Belyi maps of the same type over fields of characteristic $p$ with $p\nmid e_1e_2e_3$. Such a map should be the reduction of the characteristic-$0$ map of that type, with the same $\Ggeom_1$ and generating system. We have not checked the details.
\end{remark}

\section{Questions}\label{sec:questions}

We collect some questions suggested by the results above.

\begin{enumerate}
\item \emph{Existence.} Let $d\geq3$ and $\ell\geq2$. Over which number fields $k$ are there polynomials $f\in k[x]$ of degree $d$ with the critical portrait of Definition~\ref{def:portrait}, and for which of them is $[\Garith:\Ggeom]=2$?
\item \emph{Which parity data occur?} Which sets $I\subseteq\{1,\dots,\ell\}$ with $\ell\in I$ occur, with $\Ggeom=B^{I}_{\ell,\infty}$, for a tamely ramified rational function of degree $d$? Which occur for polynomials?
\item \emph{The case $\Ggeom_1\neq S_d$.} In Theorem~\ref{thm:main_group} the sign of the local permutation $\sigma|_w\in S_d$ is its image in the abelianization $S_d/A_d\cong\{\pm1\}$ of $S_d$. For a Belyi map with $\Ggeom_1\neq S_d$ one could instead use the image of the local permutation in the abelianization of $\Ggeom_1$. Computations for $n\leq3$ with $\Ggeom_1=A_4$ (type $(4;3,3,3)$) and $\Ggeom_1\cong S_5\subseteq S_6$ (type $(6;4,4,5)$) suggest that this is the right replacement. The code is included as an ancillary file with the arXiv submission. For $(4;3,3,3)$ the abelianization is $A_4/V_4\cong C_3$, which plays the role of $\mathbb F_2$, and the index of $\Ggeom_n$ in the iterated wreath product of $A_4$ is $3^{1+4+\cdots+4^{n-2}}$ for $n=2,3$. Is there an analogue of Theorem~\ref{thm:main_group} for fractal subgroups of the iterated wreath product of a transitive group $\Gamma\subseteq S_d$, with the sign replaced by the abelianization of $\Gamma$?
\item \emph{Failure of hypothesis (2).} For which $f$ with $\Ggeom_1=S_d$ does hypothesis (2) fail?
\item \emph{Condition $(\mathrm A_n)$.} Is $(\mathrm A_n)$ strictly weaker than containing a conjugate of $[A_d]^n$, for fractal groups (Remark~\ref{rem:conj_implies_A})?
\end{enumerate}

\section*{Use of AI}
I used Claude (Anthropic) throughout the later stages of this project. The theorems and hypotheses and the overall proof strategy are mine.

\emph{Mathematics.} Claude acted as a collaborator on the details of several arguments. In some places it suggested the key steps and I then rewrote and checked them: the cases $d=4$ and $d\geq5$ of Lemma~\ref{lem:separating_gives_A}, including the use of $\mathrm{Out}(A_d)$, where the strategy and the case $d=3$ are mine; the choice of the subgroup $K$ in Proposition~\ref{prop:branch}; the initial computation of $\sgn_2(g_j,\varnothing)$ in the proof of Proposition~\ref{prop:belyi}; and first versions of the extension of Theorem~\ref{thm:belyi} to arbitrary fields of characteristic $0$ and of the linear-disjointness argument in \S\ref{sec:arboreal_groups}. In other places the arguments are mine and Claude helped me simplify, reorganize and rewrite them, and pointed out steps that needed more justification. This applies in particular to the proofs in \S\ref{sec:inertia} and to the discriminant argument in the proof of Theorem~\ref{thm:arboreal_MI}. The work was iterative, and I did not keep a record of which individual steps began with Claude.

\emph{Code and figures.} Claude wrote the code for the computations mentioned in the paper (included as an ancillary file) and the TikZ code for Figure~\ref{fig:tree}. I checked the algorithm in the code line by line.

\emph{Exposition and checking.} Claude helped edit the wording throughout, reorganized parts of the exposition, and checked proofs and cited statements against their sources. I checked every reference in the paper myself.

I have read and verified every statement and proof in the paper, and I take responsibility for its content.

\bibliographystyle{amsalpha}
\bibliography{biblio}

\end{document}